\PassOptionsToPackage{unicode}{hyperref}
\PassOptionsToPackage{hyphens}{url}
\PassOptionsToPackage{dvipsnames,svgnames,x11names}{xcolor}
\documentclass[
  english,
]{bkaqmd}
\usepackage{xcolor}
\usepackage{amsmath,amssymb}
\usepackage{iftex}
\ifPDFTeX
  \usepackage[T1]{fontenc}
  \usepackage[utf8]{inputenc}
  \usepackage{textcomp} 
\else 
  \usepackage{unicode-math} 
  \defaultfontfeatures{Scale=MatchLowercase}
  \defaultfontfeatures[\rmfamily]{Ligatures=TeX,Scale=1}
\fi
\usepackage{lmodern}
\ifPDFTeX\else
\fi
\IfFileExists{upquote.sty}{\usepackage{upquote}}{}
\IfFileExists{microtype.sty}{
  \usepackage[]{microtype}
  \UseMicrotypeSet[protrusion]{basicmath} 
}{}
\makeatletter
\ifx\paragraph\undefined\else
  \let\oldparagraph\paragraph
  \renewcommand{\paragraph}{
    \@ifstar
      \xxxParagraphStar
      \xxxParagraphNoStar
  }
  \newcommand{\xxxParagraphStar}[1]{\oldparagraph*{#1}\mbox{}}
  \newcommand{\xxxParagraphNoStar}[1]{\oldparagraph{#1}\mbox{}}
\fi
\ifx\subparagraph\undefined\else
  \let\oldsubparagraph\subparagraph
  \renewcommand{\subparagraph}{
    \@ifstar
      \xxxSubParagraphStar
      \xxxSubParagraphNoStar
  }
  \newcommand{\xxxSubParagraphStar}[1]{\oldsubparagraph*{#1}\mbox{}}
  \newcommand{\xxxSubParagraphNoStar}[1]{\oldsubparagraph{#1}\mbox{}}
\fi
\makeatother

\usepackage{longtable,booktabs,array}
\usepackage{calc} 
\usepackage{etoolbox}
\makeatletter
\patchcmd\longtable{\par}{\if@noskipsec\mbox{}\fi\par}{}{}
\makeatother
\IfFileExists{footnotehyper.sty}{\usepackage{footnotehyper}}{\usepackage{footnote}}
\makesavenoteenv{longtable}
\usepackage{graphicx}
\makeatletter
\newsavebox\pandoc@box
\newcommand*\pandocbounded[1]{
  \sbox\pandoc@box{#1}%
  \Gscale@div\@tempa{\textheight}{\dimexpr\ht\pandoc@box+\dp\pandoc@box\relax}%
  \Gscale@div\@tempb{\linewidth}{\wd\pandoc@box}%
  \ifdim\@tempb\p@<\@tempa\p@\let\@tempa\@tempb\fi
  \ifdim\@tempa\p@<\p@\scalebox{\@tempa}{\usebox\pandoc@box}%
  \else\usebox{\pandoc@box}%
  \fi%
}
\def\fps@figure{htbp}
\makeatother

\ifLuaTeX
\usepackage[bidi=basic,shorthands=off]{babel}
\else
\usepackage[bidi=default,shorthands=off]{babel}
\fi
\ifLuaTeX
  \usepackage{selnolig} 
\fi

\usepackage{amsmath,amssymb,bm,booktabs,graphicx,float,needspace}
\usepackage{etoolbox}
\makeatletter
\newcommand{\nmcontinue}{\@afterindentfalse\@afterheading}
\AfterEndEnvironment{equation}{\nmcontinue}
\AfterEndEnvironment{equation*}{\nmcontinue}
\AfterEndEnvironment{displaymath}{\nmcontinue}
\AfterEndEnvironment{align}{\nmcontinue}
\AfterEndEnvironment{align*}{\nmcontinue}
\AfterEndEnvironment{gather}{\nmcontinue}
\AfterEndEnvironment{gather*}{\nmcontinue}
\AfterEndEnvironment{multline}{\nmcontinue}
\makeatother
\makeatletter
\@for\bka@env:=theorem,lemma,corollary,proposition,remark,refremark,definition,example,solution,refsolution\do{%
  \expandafter\let\csname\bka@env\endcsname\relax
  \expandafter\let\csname end\bka@env\endcsname\relax
  \expandafter\let\csname c@\bka@env\endcsname\relax}
\@ifpackageloaded{amsthm}{}{}
\makeatother
\makeatletter
\AtBeginDocument{%
  \@ifundefined{c@theorem}{}{%
    \@ifundefined{c@proposition}{}{\let\c@proposition\c@theorem}%
    \@ifundefined{c@corollary}{}{\let\c@corollary\c@theorem}%
    \@ifundefined{c@lemma}{}{\let\c@lemma\c@theorem}%
    \@ifundefined{c@refremark}{}{\let\c@refremark\c@theorem}}%
  \@ifundefined{c@theorem}{}{\counterwithout{theorem}{section}}%
  \@ifundefined{c@proposition}{}{\counterwithout{proposition}{section}}%
  \@ifundefined{c@corollary}{}{\counterwithout{corollary}{section}}%
  \@ifundefined{c@lemma}{}{\counterwithout{lemma}{section}}%
  \@ifundefined{c@refremark}{}{\counterwithout{refremark}{section}}}
\makeatother
\makeatletter
\definecolor{quarto-callout-color}{HTML}{909090}
\definecolor{quarto-callout-note-color}{HTML}{0758E5}
\definecolor{quarto-callout-important-color}{HTML}{CC1914}
\definecolor{quarto-callout-warning-color}{HTML}{EB9113}
\definecolor{quarto-callout-tip-color}{HTML}{00A047}
\definecolor{quarto-callout-caution-color}{HTML}{FC5300}
\definecolor{quarto-callout-color-frame}{HTML}{acacac}
\definecolor{quarto-callout-note-color-frame}{HTML}{4582ec}
\definecolor{quarto-callout-important-color-frame}{HTML}{d9534f}
\definecolor{quarto-callout-warning-color-frame}{HTML}{f0ad4e}
\definecolor{quarto-callout-tip-color-frame}{HTML}{02b875}
\definecolor{quarto-callout-caution-color-frame}{HTML}{fd7e14}
\makeatother
\makeatletter
\@ifpackageloaded{caption}{}{\usepackage{caption}}
\AtBeginDocument{%
\ifdefined\contentsname
  \renewcommand*\contentsname{Table of contents}
\else
  \newcommand\contentsname{Table of contents}
\fi
\ifdefined\listfigurename
  \renewcommand*\listfigurename{List of Figures}
\else
  \newcommand\listfigurename{List of Figures}
\fi
\ifdefined\listtablename
  \renewcommand*\listtablename{List of Tables}
\else
  \newcommand\listtablename{List of Tables}
\fi
\ifdefined\figurename
  \renewcommand*\figurename{Figure}
\else
  \newcommand\figurename{Figure}
\fi
\ifdefined\tablename
  \renewcommand*\tablename{Table}
\else
  \newcommand\tablename{Table}
\fi
}
\@ifpackageloaded{float}{}{\usepackage{float}}
\floatstyle{ruled}
\@ifundefined{c@chapter}{\newfloat{codelisting}{h}{lop}}{\newfloat{codelisting}{h}{lop}[chapter]}
\floatname{codelisting}{Listing}

\usepackage{amsthm}
\theoremstyle{plain}
\newtheorem{theorem}{Theorem}[section]
\theoremstyle{plain}
\newtheorem{corollary}{Corollary}[section]
\theoremstyle{plain}
\newtheorem{proposition}{Proposition}[section]
\theoremstyle{plain}
\newtheorem{lemma}{Lemma}[section]
\theoremstyle{remark}
\AtBeginDocument{}

\newtheorem{refremark}{Remark}[section]

\makeatother
\makeatletter
\@ifpackageloaded{caption}{}{\usepackage{caption}}
\@ifpackageloaded{subcaption}{}{\usepackage{subcaption}}
\makeatother
\usepackage{bookmark}
\IfFileExists{xurl.sty}{\usepackage{xurl}}{} 
\hypersetup{
  pdftitle={Robust Rao's score tests on correlation matrices under elliptical distributions},
  pdflang={en},
  pdfkeywords={correlation matrix, density power divergence, elliptical
distribution, kurtosis, Rao's score test, robustness},
  colorlinks=true,
  linkcolor={blue},
  filecolor={Maroon},
  citecolor={Blue},
  urlcolor={Blue},
  pdfcreator={LaTeX via pandoc}}

\title{Robust Rao's score tests on correlation matrices under elliptical
distributions}
\author{N. MART\'IN}\affil{Department of Statistics and Operations Research and Interdisciplinary Mathematics Institute,\\ Complutense University of Madrid, Plaza de Ciencias 3, 28040 Madrid, Spain \email{nimartin@ucm.es}\vspace{10pt}}\author{J. M. MAR\'IN}\affil{Department of Statistics, Universidad Carlos III de Madrid, Spain \email{jmmarin@est-econ.uc3m.es}}
\date{}
\begin{document}
\maketitle
\begin{abstract}
Rao's \(\beta\)-score tests on correlation matrices, built from
restricted minimum density power divergence estimators with tuning
parameter \(\beta\geq0\), were derived under the multivariate normal
model. Over the elliptical family their asymptotic theory is governed by
two scalars, which coincide in the likelihood case \(\beta=0\) and
differ in general for \(\beta>0\). The constant of Tyler (1983)
determines the efficiency of the tests, whereas the factor by which the
distribution of the test-statistic under the null hypothesis departs
from the chi-square distribution is the relative variance of the
off-diagonal part of the estimating function. Correcting by Tyler's
constant, the natural extension of the likelihood theory, does not
restore the nominal size. We give explicit expressions of both scalars
and estimate the correct factor by cross moments of the standardized
observations. Under regularity conditions, which involve no moments for
\(\beta>0\), the corrected tests keep the nominal asymptotic size at
every elliptical distribution and, when testing uncorrelatedness, also
for independent, identically distributed and symmetric components, which
need not be elliptical.
\end{abstract}


\section{Introduction}\label{sec-intro}

The minimum density power divergence estimators of Basu et al.~(1998)
depend on a tuning parameter \(\beta\geq0\) which balances robustness
and efficiency, the value \(\beta=0\) corresponding to maximum
likelihood. The Rao's \(\beta\)-score tests built from the restricted
estimators (Basu et al., 2022) have been obtained for hypotheses on the
correlation matrix of a multivariate normal distribution in Martín and
Almaraz (2026), including complete independence, a fixed correlation
matrix and equicorrelation with an unknown common correlation.

Those tests were derived under normality, and robustness against
outliers does not make them valid under other distributions with the
same correlation matrix. For inferences on the scatter matrix that are
invariant under a common change of scale, the passage from the normal
model to the elliptical family goes back to Muirhead and Waternaux
(1980) and Tyler (1983), and to Shapiro and Browne (1987) for covariance
structures which are invariant under changes of scale. Tyler showed that
the asymptotic variance-covariance matrix of any affine equivariant
M-estimator of scatter at an elliptical distribution depends on the
distribution only through two scalars, that only one of them,
\(\sigma_1\), matters for scale-invariant functionals, and that the
likelihood ratio statistic computed from an M-estimator and divided by
an estimate of \(\sigma_1\) recovers its chi-square distribution under
the null hypothesis. The constant \(\sigma_1\) of general shape
estimators was computed by Frahm (2009), and Lopuhaä (2025) showed that
a single scalar also governs the efficiency of estimators of structured
covariance matrices. Within the density power divergence approach,
Chakraborty, Basu and Ghosh (2026) proposed componentwise estimators of
location and scatter for elliptically symmetric models, with
consistency, asymptotic normality and influence functions, but without
tests or a correction for the radial density. Rank-based alternatives
that are valid without moment conditions are the signed-rank tests of
Hallin and Paindaveine (2006) for a specified shape and, for structured
correlation matrices such as equicorrelation, the tests based on
Kendall's rank correlations of Perreault, Nešlehová and Duchesne (2023).

The contributions of the paper are the following. The natural extension
of Tyler's correction to the Rao's \(\beta\)-score tests fails. Two
different scalars are involved, which coincide for \(\beta=0\) and
differ in general for \(\beta>0\). The constant \(\sigma_1(\beta,g)\) of
the minimum density power divergence estimator, of which we give an
explicit expression, determines the efficiency of the tests, whereas the
factor by which the distribution of the test-statistic under the null
hypothesis departs from the chi-square distribution is
\(\tau(\beta,g)\), the variance of the off-diagonal part of the
estimating function relative to its normal value. The statistic divided
by \(\sigma_1(\beta,g)/\sigma_1(\beta,\phi)\) has the chi-square
distribution as limit only when the derivative of the estimating
function is the same as under normality. For every elliptical
distribution with finite second moments and either positive kurtosis
parameter or infinite fourth moments, and in particular for the
multivariate \(t\) distributions with more than two degrees of freedom,
the correction by \(\sigma_1\) gives conservative tests for small
\(\beta\). For the \(t\) distributions, \(\tau(\beta,g)\) is larger than
one for small \(\beta\), so the uncorrected tests are then liberal; in
all the cases we computed, \(\tau(\beta,g)\) falls below one at a value
of \(\beta\) which depends mainly on the dimension, and the correction
by \(\sigma_1\) remains conservative. The distinction is due to the
redescending weights and does not appear in the likelihood framework,
where both scalars reduce to \(1+\kappa\) and the correction is the
classical one by the kurtosis parameter, so the contributions concern
\(\beta>0\).

We estimate \(\tau(\beta,g)\) by averaging cross moments of the
standardized observations over pairs of variables, which extends the
kurtosis estimator used for testing uncorrelatedness in high dimension
by Martín and Marín (2026) and, under regularity conditions which
involve no moments for \(\beta>0\), gives tests which keep the nominal
asymptotic size at every elliptical distribution; for uncorrelatedness
the size is also kept for independent, identically distributed and
symmetric components, which need not be elliptical, a case in which
estimators based on the squared radius fail. In a simulation with \(25\)
observations in dimension \(7\) the finite-sample bias of the estimator
compensated for the shrinkage of the test-statistic, and the estimated
factor kept the size close to the nominal level for \(\beta\leq0.4\);
for the heptathlon data the correction changes the conclusion of the
test for moderate values of \(\beta\). For equicorrelation, small values
of \(\beta\) are also slightly more efficient than the tests based on
Kendall's rank correlations under normal and moderately heavy-tailed
multivariate \(t\) distributions, and under a \(5\%\) non-elliptical
contamination the corrected test with \(\beta=0.3\) keeps the size,
whereas the normal theory test and the rank test do not.

\section{The minimum density power divergence functional under
elliptical distributions}\label{sec-fisher}

Let \(\boldsymbol{X}\) have an elliptical distribution with location
\(\boldsymbol{\mu}_{0}\), scatter matrix \(\boldsymbol{\Sigma}_{0}\) and
radial density \(g\), that is, with density
\(\det{}^{-1/2}(\boldsymbol{\Sigma}_{0})g((\boldsymbol{x}-\boldsymbol{\mu}_{0})^{\top}\boldsymbol{\Sigma}_{0}^{-1}(\boldsymbol{x}-\boldsymbol{\mu}_{0}))\),
and write
\(\boldsymbol{\Sigma}_{0}=\boldsymbol{\Lambda}_{0}^{1/2}\boldsymbol{R}_{0}\boldsymbol{\Lambda}_{0}^{1/2}\)
with \(\boldsymbol{\Lambda}_{0}\) diagonal and \(\boldsymbol{R}_{0}\)
the correlation matrix of \(\boldsymbol{\Sigma}_{0}\). The minimum
density power divergence functional of
\((\boldsymbol{\mu},\boldsymbol{\Sigma})\) for the multivariate normal
model is the minimizer of
\begin{equation}\protect\phantomsection\label{eq-Hbeta}{
H_{\beta}(\boldsymbol{\mu},\boldsymbol{\Sigma})=\frac{1}{(2\pi)^{\frac{\beta p}{2}}\det{}^{\frac{\beta}{2}}(\boldsymbol{\Sigma})}\left[(\beta+1)^{-\frac{p}{2}}-\left(1+\frac{1}{\beta}\right)\mathrm{E}\left[w_{\beta}(\boldsymbol{X};\boldsymbol{\mu},\boldsymbol{\Sigma})\right]\right],
}\end{equation} with
\(w_{\beta}(\boldsymbol{x};\boldsymbol{\mu},\boldsymbol{\Sigma})=e^{-\frac{\beta}{2}(\boldsymbol{x}-\boldsymbol{\mu})^{\top}\boldsymbol{\Sigma}^{-1}(\boldsymbol{x}-\boldsymbol{\mu})}\),
for \(\beta>0\), and of minus the expected log-likelihood for
\(\beta=0\).

\begin{proposition}[]\protect\hypertarget{prp-equiv}{}\label{prp-equiv}

The functional (\ref{eq-Hbeta}) is affine equivariant. At an elliptical
distribution for which its minimizer is unique, with finite second
moments if \(\beta=0\), the minimizer is
\begin{equation}\protect\phantomsection\label{eq-cbeta}{
(\boldsymbol{\mu}_{\beta}(g),\boldsymbol{\Sigma}_{\beta}(g))=(\boldsymbol{\mu}_{0},c_{\beta}(g)\boldsymbol{\Sigma}_{0}),
}\end{equation} for a scalar \(c_{\beta}(g)>0\). Consequently the
correlation matrix of \(\boldsymbol{\Sigma}_{\beta}(g)\) is
\(\boldsymbol{R}_{0}\) for every such radial density \(g\) and every
\(\beta\geq0\).

\end{proposition}

Proof. If \(\boldsymbol{L}\) is nonsingular and
\(\boldsymbol{b}\in\mathbb{R}^{p}\), the value of (\ref{eq-Hbeta}) at
the distribution of \(\boldsymbol{L}\boldsymbol{X}+\boldsymbol{b}\) and
at the parameter
\((\boldsymbol{L}\boldsymbol{\mu}+\boldsymbol{b},\boldsymbol{L}\boldsymbol{\Sigma}\boldsymbol{L}^{\top})\)
is, for \(\beta>0\),
\(\left\vert \det(\boldsymbol{L})\right\vert ^{-\beta}\) times its value
at the distribution of \(\boldsymbol{X}\) and at
\((\boldsymbol{\mu},\boldsymbol{\Sigma})\), because the quadratic form
is unchanged and
\(\det{}^{\beta/2}(\boldsymbol{L}\boldsymbol{\Sigma}\boldsymbol{L}^{\top})=\left\vert \det(\boldsymbol{L})\right\vert ^{\beta}\det{}^{\beta/2}(\boldsymbol{\Sigma})\);
for \(\beta=0\) the two values differ by the additive constant
\(\log\left\vert \det(\boldsymbol{L})\right\vert\). Since neither the
factor nor the constant depends on the parameter, the minimizers
correspond under the transformation. Taking
\(\boldsymbol{L}=\boldsymbol{\Sigma}_{0}^{-1/2}\) and
\(\boldsymbol{b}=-\boldsymbol{\Sigma}_{0}^{-1/2}\boldsymbol{\mu}_{0}\)
the distribution becomes spherical, and a spherical distribution is
invariant under every orthogonal transformation, so its minimizer, being
unique, is \((\boldsymbol{0}_{p},c\boldsymbol{I}_{p})\) for some
\(c>0\). Undoing the transformation gives (\ref{eq-cbeta}). The details
are given in the Supplementary Material.

Write
\(s=(\boldsymbol{X}-\boldsymbol{\mu}_{0})^{\top}\boldsymbol{\Sigma}_{0}^{-1}(\boldsymbol{X}-\boldsymbol{\mu}_{0})\)
for the squared radius and
\begin{equation}\protect\phantomsection\label{eq-moments}{
t=\frac{s}{c_{\beta}(g)},
\qquad
w(t)=e^{-\frac{\beta}{2}t},
\qquad
A_{k}=\mathrm{E}[w(t)t^{k}],\quad k=0,1,2,
\qquad
B=\mathrm{E}[w^{2}(t)t^{2}].
}\end{equation}

\begin{refremark}
Affine equivariance of the joint functional is what makes the
correlation matrix of \(\boldsymbol{\Sigma}_{\beta}(g)\) equal to
\(\boldsymbol{R}_{0}\) for every \(g\). Componentwise procedures do not
share this property in general. For instance, if the correlation of a
pair of variables is obtained from the bivariate normal fit with the
scales fixed at their univariate minimum density power divergence
values, as in Chakraborty, Basu and Ghosh (2026), the scales are
inflated by the univariate factor \(c_{\beta}^{(1)}(g)\) instead of the
bivariate one \(c_{\beta}^{(2)}(g)\), and the two differ outside the
normal family. For the bivariate \(t\) distribution with \(5\) degrees
of freedom and \(\beta=0.3\), \(c_{\beta}^{(1)}(g)=1.296\) and
\(c_{\beta}^{(2)}(g)=1.222\), and the resulting correlation functional
equals \(0.316\) when \(\rho_{0}=0.3\) and \(0.617\) when
\(\rho_{0}=0.6\), whereas the joint fit recovers \(\rho_{0}\).

\label{rem-componentwise}

\end{refremark}

\begin{refremark}
The scalar \(c_{\beta}(g)\) is the root, corresponding to the minimizer,
of \begin{equation}\protect\phantomsection\label{eq-scaleeq}{
\frac{1}{p}\mathrm{E}[w(t)t]=\mathrm{E}[w(t)]-\beta(\beta+1)^{-(\frac{p}{2}+1)},
}\end{equation} which is the estimating equation of the scatter matrix
of Martín and Almaraz (2026) written at the functional level in a
spherical frame. For \(\beta=0\) it reduces to \(\mathrm{E}[t]=p\), and
under normality \(c_{\beta}(\phi)=1\) for every \(\beta\geq0\), \(\phi\)
denoting the radial density of the multivariate normal distribution.

\label{rem-scale}

\end{refremark}

\section{Two scalars}\label{sec-scalars}

In the spherical frame of Proposition~\ref{prp-equiv}, with
\(\boldsymbol{Y}=\boldsymbol{\Sigma}_{\beta}^{-1/2}(g)(\boldsymbol{X}-\boldsymbol{\mu}_{0})\)
and \(t=\boldsymbol{Y}^{\top}\boldsymbol{Y}\), the off-diagonal elements
of the estimating function of the scatter matrix are \(w(t)Y_{i}Y_{j}\),
\(i\neq j\). Their variance and the derivative of their expectation with
respect to the corresponding element of the scatter matrix are
\begin{equation}\protect\phantomsection\label{eq-aKaJ}{
\begin{aligned}a_{K}(\beta,g)&=\mathrm{E}\left[w^{2}(t)Y_{1}^{2}Y_{2}^{2}\right]=\frac{B}{p(p+2)},\\ a_{J}(\beta,g)&=\mathrm{E}\left[w(t)\frac{Y_{1}^{2}+Y_{2}^{2}}{2}\right]-\beta\,\mathrm{E}\left[w(t)Y_{1}^{2}Y_{2}^{2}\right]=\frac{(p+2)A_{1}-\beta A_{2}}{p(p+2)},\end{aligned}
}\end{equation} the second equalities because
\(\boldsymbol{Y}/\sqrt{t}\) is uniform on the unit sphere and
independent of \(t\). The derivative of the estimating function has two
other constants, the one of the location part and the one of the scatter
part in the direction of \(\boldsymbol{I}_{p}\),
\begin{equation}\protect\phantomsection\label{eq-lambdas}{
\lambda_{\mathrm{loc}}(\beta,g)=A_{0}-\frac{\beta A_{1}}{p},
\qquad
\lambda_{\mathrm{sc}}(\beta,g)=\frac{(2+\beta p)A_{1}-\beta A_{2}}{2p},
}\end{equation} and \(\lambda_{\mathrm{sc}}(\beta,g)\neq0\) means that
\(c_{\beta}(g)\) is a simple root of (\ref{eq-scaleeq}). Under normality
\(\lambda_{\mathrm{loc}}(\beta,\phi)=(1+\beta)^{-(\frac{p}{2}+1)}\),
\(a_{J}(\beta,\phi)=(1+\beta)^{-(\frac{p}{2}+2)}\) and
\(\lambda_{\mathrm{sc}}(\beta,\phi)=(1+\beta)^{-(\frac{p}{2}+2)}(1+\beta^{2}p/2)\),
all of them positive.

\begin{theorem}[]\protect\hypertarget{thm-sigma1}{}\label{thm-sigma1}

Let \(\boldsymbol{X}_{1},\ldots,\boldsymbol{X}_{n}\) be independent and
identically distributed with the elliptical distribution above. Assume
that the minimizer of (\ref{eq-Hbeta}) is unique, that
\(a_{J}(\beta,g)\), \(\lambda_{\mathrm{loc}}(\beta,g)\) and
\(\lambda_{\mathrm{sc}}(\beta,g)\) are different from zero and, for
\(\beta=0\), that the fourth moments are finite. Then the asymptotic
variance-covariance matrix of the minimum density power divergence
estimator of the scatter matrix, defined as a consistent and affine
equivariant root of the estimating equations, has the form given in
Lemma 1 of Tyler (1983) with
\begin{equation}\protect\phantomsection\label{eq-sigma1}{
\sigma_{1}(\beta,g)=\frac{a_{K}(\beta,g)}{a_{J}^{2}(\beta,g)}=\frac{p(p+2)B}{\left[(p+2)A_{1}-\beta A_{2}\right]^{2}}.
}\end{equation}

\end{theorem}

\begin{theorem}[]\protect\hypertarget{thm-tau}{}\label{thm-tau}

Under the conditions of Theorem~\ref{thm-sigma1}, consider any of the
hypotheses on the correlation matrix of Martín and Almaraz (2026), with
\(r\) degrees of freedom, and assume that the restricted estimator is a
consistent root of the restricted estimating equations. Under the null
hypothesis, the Rao's \(\beta\)-score test-statistic satisfies
\begin{equation}\protect\phantomsection\label{eq-tau}{
\begin{gathered}\widetilde{R}_{\beta,n}\underset{n\rightarrow\infty}{\overset{\mathcal{L}}{\longrightarrow}}\tau(\beta,g)\,\chi_{r}^{2},\\ \tau(\beta,g)=\frac{a_{K}(\beta,g)}{a_{K}(\beta,\phi)}=(1+2\beta)^{\frac{p}{2}+2}\,\frac{B}{p(p+2)}.\end{gathered}
}\end{equation} If, in addition, the elliptical model with radial
density \(g\) is locally asymptotically normal, as under the conditions
of Hallin and Paindaveine (2006), then under the local alternatives
\(\boldsymbol{R}_{n}=\boldsymbol{R}_{0}+n^{-1/2}\boldsymbol{\Delta}\),
with \(\boldsymbol{R}_0\) satisfying the null hypothesis,
\(\widetilde{R}_{\beta,n}/\tau(\beta,g)\) converges in distribution, as
\(n\rightarrow\infty\), to a noncentral chi-square distribution with
\(r\) degrees of freedom and noncentrality parameter
\begin{equation}\protect\phantomsection\label{eq-ncp}{
\delta_{\beta}(g)=\frac{\delta_{0}(\phi)}{\sigma_{1}(\beta,g)},
}\end{equation} where \(\delta_{0}(\phi)\) is the noncentrality
parameter of the classical Rao's score test under normality.

\end{theorem}

Expression (\ref{eq-sigma1}) is the instance, for the minimum density
power divergence functional, of the general formula of the variance of
an off-diagonal element of an affine equivariant scatter functional at a
spherical distribution in terms of its influence function (Shevlyakov
and Oja, 2016, Section 7.3), and the asymptotic variance of the
corresponding correlation estimators is
\(\sigma_{1}(\beta,g)(1-\rho_{ij}^{2})^{2}\) (Shevlyakov and Oja, 2016,
Section 7.6.2).

The two scalars are related by \[
\frac{\sigma_{1}(\beta,g)}{\sigma_{1}(\beta,\phi)}=\tau(\beta,g)\left\{\frac{a_{J}(\beta,\phi)}{a_{J}(\beta,g)}\right\}^{2},
\] so they coincide only when the derivative \(a_{J}\) has the same
absolute value as under normality. The size of the test depends on the
variance of the score, whereas its power depends on the variance of the
estimator, which also involves the derivative.

\begin{corollary}[]\protect\hypertarget{cor-normal}{}\label{cor-normal}

Under normality \(A_{1}=p(1+\beta)^{-(\frac{p}{2}+1)}\),
\(A_{2}=p(p+2)(1+\beta)^{-(\frac{p}{2}+2)}\) and
\(B=p(p+2)(1+2\beta)^{-(\frac{p}{2}+2)}\), so that
\(\tau(\beta,\phi)=1\) and
\begin{equation}\protect\phantomsection\label{eq-signormal}{
\sigma_{1}(\beta,\phi)=\frac{(1+\beta)^{p+4}}{(1+2\beta)^{\frac{p}{2}+2}}=\frac{1}{\mathrm{ARE}(\beta,p)},
}\end{equation} the inverse of the asymptotic relative efficiency of the
Rao's \(\beta\)-score test with respect to the classical Rao's score
test obtained in Martín and Almaraz (2026).

\end{corollary}

\begin{corollary}[]\protect\hypertarget{cor-kurt}{}\label{cor-kurt}

For \(\beta=0\) and finite fourth moments, \(\mathrm{E}[t]=p\) and
\(\mathrm{E}[t^{2}]=p(p+2)(1+\kappa)\), with \(\kappa\) the kurtosis
parameter of the elliptical family, so that
\(\sigma_{1}(0,g)=\tau(0,g)=1+\kappa\) and Theorem~\ref{thm-tau} is the
classical correction (Muirhead and Waternaux, 1980). For \(\beta>0\)
both scalars are finite for every elliptical distribution, since
\(w(t)t^{k}\) is bounded, and they are different in general. For the
multivariate \(t\) distribution with \(\nu\) degrees of freedom, \(p=3\)
and \(\beta=0.3\), \(\tau(\beta,g)\) equals \(0.954\) for \(\nu=8\) and
\(0.922\) for \(\nu=5\), whereas
\(\sigma_{1}(\beta,g)/\sigma_{1}(\beta,\phi)\) equals \(1.114\) and
\(1.186\).

\end{corollary}

\begin{figure}[!htb]

\centering{

\includegraphics[width=1\linewidth,height=\textheight,keepaspectratio]{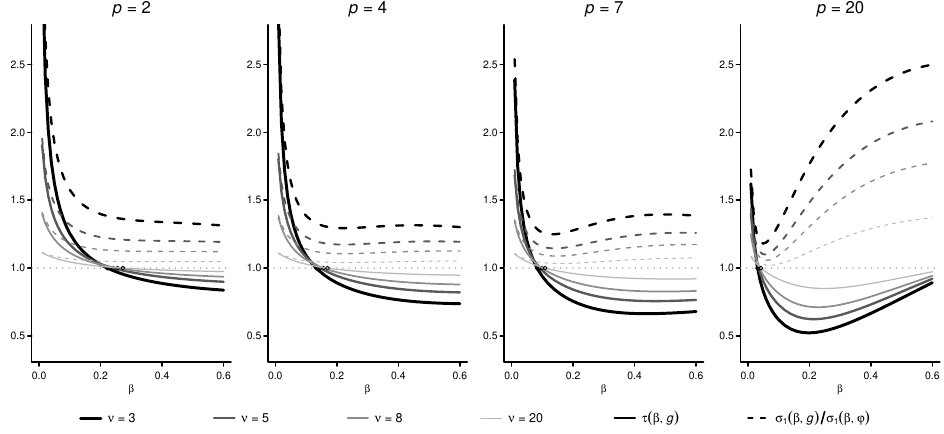}

}

\caption{\label{fig-taueta}The scalars \(\tau(\beta,g)\) (solid lines)
and \(\sigma_{1}(\beta,g)/\sigma_{1}(\beta,\phi)\) (dashed lines) for
the multivariate \(t\) distribution with \(\nu\) degrees of freedom, as
functions of \(\beta\), for \(p=2\), \(4\), \(7\) and \(20\). The dots
mark the values of \(\beta\) at which \(\tau(\beta,g)=1\), and the
dotted line is the value one. For \(\nu=3\) both scalars grow without
bound as \(\beta\) tends to zero and the curves leave the plotting
region. The computation is described in the Supplementary Material.}

\end{figure}

By Theorem~\ref{thm-tau} and the relation between the two scalars, the
statistic divided by a consistent estimator of
\(\sigma_{1}(\beta,g)/\sigma_{1}(\beta,\phi)\) converges in
distribution, as \(n\rightarrow\infty\), to
\(\{a_{J}(\beta,g)/a_{J}(\beta,\phi)\}^{2}\chi_{r}^{2}\) under the null
hypothesis. The correction by \(\sigma_{1}\) therefore gives a
conservative test when \(\vert a_{J}(\beta,g)\vert<a_{J}(\beta,\phi)\)
and a liberal one when \(\vert a_{J}(\beta,g)\vert>a_{J}(\beta,\phi)\),
whatever the value of \(\tau(\beta,g)\). For the multivariate \(t\)
distribution with \(\nu>4\) degrees of freedom, \(\tau(\beta,g)\) tends
to \(1+\kappa=1+2/(\nu-4)\) as \(\beta\) tends to zero, so it is larger
than one for small \(\beta\). Figure~\ref{fig-taueta} shows that it
equals one at a value of \(\beta\) which depends mainly on the
dimension, between \(0.22\) and \(0.27\) for \(p=2\), \(0.13\) and
\(0.17\) for \(p=4\), \(0.08\) and \(0.11\) for \(p=7\) and \(0.03\) and
\(0.04\) for \(p=20\), when \(\nu\) goes from \(3\) to \(20\), and that
it is smaller than one from that value up to \(\beta=0.6\), the largest
value of the figure. For \(\nu=5\) and \(p=3\) the value is
\(\beta=0.18\). In all the cases of the figure
\(0<a_{J}(\beta,g)<a_{J}(\beta,\phi)\), that is,
\(\sigma_{1}(\beta,g)/\sigma_{1}(\beta,\phi)>\tau(\beta,g)\); for
instance, the ratio of the two derivatives is \(0.88\) for \(\nu=5\),
\(p=3\) and \(\beta=0.3\). Hence, for these distributions and
\(\beta\leq0.6\), the uncorrected test is liberal for small \(\beta\)
and conservative for larger \(\beta\), and the correction by
\(\sigma_{1}\) gives a conservative test in both cases. For small
\(\beta\) the direction of the correction by \(\sigma_{1}\) is
established in the Supplementary Material for every elliptical
distribution with finite second moments; the test is conservative when
the kurtosis parameter is positive or the fourth moments are infinite,
and liberal when the kurtosis parameter is negative.

\section{Estimation of the correction}\label{sec-estimation}

Let \(\widetilde{\boldsymbol{\mu}}_{\beta}\) and
\(\widetilde{\boldsymbol{\Sigma}}_{\beta}=\widetilde{\boldsymbol{\Lambda}}_{\beta}^{1/2}\widetilde{\boldsymbol{P}}_{\beta}\widetilde{\boldsymbol{\Lambda}}_{\beta}^{1/2}\)
be the restricted minimum density power divergence estimators, with
\(\widetilde{\boldsymbol{\Lambda}}_{\beta}\) diagonal and
\(\widetilde{\boldsymbol{P}}_{\beta}\) a correlation matrix, and let
\(\widetilde{\boldsymbol{Z}}_{h}=\widetilde{\boldsymbol{P}}_{\beta}^{-1/2}\widetilde{\boldsymbol{\Lambda}}_{\beta}^{-1/2}(\boldsymbol{X}_{h}-\widetilde{\boldsymbol{\mu}}_{\beta})\),
with the symmetric square root of
\(\widetilde{\boldsymbol{P}}_{\beta}\),
\(\widetilde{t}_{h}=\widetilde{\boldsymbol{Z}}_{h}^{\top}\widetilde{\boldsymbol{Z}}_{h}\)
and \(\widetilde{w}_{h}=e^{-\frac{\beta}{2}\widetilde{t}_{h}}\),
\(h=1,\ldots,n\). Two estimators of \(\tau(\beta,g)\) follow from
(\ref{eq-aKaJ}), one based on the squared radius and one based on cross
moments, \begin{equation}\protect\phantomsection\label{eq-tauhat}{
\begin{aligned}\widehat{\tau}_{\mathrm{rad}}&=\frac{(1+2\beta)^{\frac{p}{2}+2}}{np(p+2)}\sum_{h=1}^{n}\widetilde{w}_{h}^{2}\widetilde{t}_{h}^{2},\\ \widehat{\tau}&=\frac{(1+2\beta)^{\frac{p}{2}+2}}{np(p-1)}\sum_{h=1}^{n}\sum_{i\neq j}\widetilde{w}_{h}^{2}\widetilde{Z}_{hi}^{2}\widetilde{Z}_{hj}^{2}.\end{aligned}
}\end{equation} With this standardization both estimators, and hence the
corrected test-statistic, are invariant under the changes of location,
scale, sign and order of the variables which leave the null hypothesis
invariant, and in particular they do not depend on the units of the
variables; with the symmetric square root of
\(\widetilde{\boldsymbol{\Sigma}}_{\beta}\) instead, the estimator
\(\widehat{\tau}\) would depend on them. For \(\beta=0\),
\(\widehat{\tau}_{\mathrm{rad}}\) is the estimator of \(1+\kappa\) of
Mardia type and \(\widehat{\tau}\) is the estimator based on cross
moments used in Martín and Marín (2026).

\begin{theorem}[]\protect\hypertarget{thm-corrected}{}\label{thm-corrected}

Under the conditions of Theorem~\ref{thm-tau}, both estimators in
(\ref{eq-tauhat}) are consistent for \(\tau(\beta,g)\), and
\begin{equation}\protect\phantomsection\label{eq-corrected}{
\widetilde{R}_{\beta,n}^{\ast}=\frac{\widetilde{R}_{\beta,n}}{\widehat{\tau}}
\underset{n\rightarrow\infty}{\overset{\mathcal{L}}{\longrightarrow}}\chi_{r}^{2}
}\end{equation} under the null hypothesis, for every elliptical
distribution; the same holds with \(\widehat{\tau}_{\mathrm{rad}}\).

\end{theorem}

The two estimators differ outside the elliptical family. The cross
moments \(\mathrm{E}[w^{2}Z_{i}^{2}Z_{j}^{2}]\), \(i\neq j\), are
exactly the variances of the off-diagonal elements of the estimating
function, which are what the test needs. The squared radius also
involves the fourth marginal moments, through
\(t^{2}=\sum_{i}Z_{i}^{4}+\sum_{i\neq j}Z_{i}^{2}Z_{j}^{2}\), and these
do not enter those variances. Under ellipticity the fourth marginal
moments are tied to the cross moments,
\(\mathrm{E}[Y_{1}^{4}]=3\mathrm{E}[Y_{1}^{2}Y_{2}^{2}]\), so the two
estimators have the same limit, whereas outside the elliptical family
they are not. For \(\beta=0\) and \(p=2\), dividing by the cross moment
is the studentization of the sample correlation that keeps the
asymptotic level for testing zero correlation under any bivariate
distribution with finite fourth moments (Lehmann and Romano, 2005,
Problem 11.64). Without this division the level is not kept outside the
normal family. Under zero correlation and an elliptical distribution,
\(\sqrt{n}\) times the sample correlation converges in distribution, as
\(n\to\infty\), to a normal distribution with mean zero and variance
\(\tau(0,g)=1+\kappa\), which equals one only when
\(\mathrm{E}[Y_{1}^{2}Y_{2}^{2}]=1\), as under normality; the limit with
unit variance is the one given in Shevlyakov and Oja (2016, p.~198).

\begin{refremark}
For the hypothesis of uncorrelatedness,
\(\boldsymbol{R}_{0}=\boldsymbol{I}_{p}\), the restricted estimator of
the scatter matrix is diagonal and \(\widetilde{\boldsymbol{Z}}_{h}\)
only involves a change of location and scale of each variable. If the
components of \(\boldsymbol{X}\) are independent, identically
distributed and symmetric, the off-diagonal elements of the estimating
function are uncorrelated by the symmetry and have common variance
\(\mathrm{E}[w^{2}Z_{1}^{2}Z_{2}^{2}]\), the derivative with respect to
the location and to the diagonal elements is zero, and the argument of
the proof of Theorem~\ref{thm-tau} gives the limit
\(\{(1+2\beta)^{\frac{p}{2}+2}\mathrm{E}[w^{2}Z_{1}^{2}Z_{2}^{2}]\}\chi_{r}^{2}\).
The estimator \(\widehat{\tau}\) is consistent for this factor and
\(\widehat{\tau}_{\mathrm{rad}}\) is not, so only
\(\widetilde{R}_{\beta,n}/\widehat{\tau}\) keeps the correct size in
this case (Section~\ref{sec-size}).

\label{rem-indep}

\end{refremark}

\section{Numerical results}\label{sec-numerical}

\subsection{Asymptotic size}\label{sec-size}

We consider the hypothesis of uncorrelatedness with \(p=4\), \(n=400\),
nominal level \(0.05\) and \(2000\) replicates, so that the Monte Carlo
standard error of a size of \(0.05\) is about \(0.005\), and compare the
uncorrected statistic \(\widetilde{R}_{\beta,n}\) with the statistic
divided by an estimate of
\(\sigma_{1}(\beta,g)/\sigma_{1}(\beta,\phi)\), by
\(\widehat{\tau}_{\mathrm{rad}}\) and by \(\widehat{\tau}\). The
constant \(\sigma_{1}(\beta,g)\) is estimated by (\ref{eq-sigma1}) with
sample moments, that is, with \(A_{1}\), \(A_{2}\) and \(B\) replaced by
the sample means of \(\widetilde{w}_{h}\widetilde{t}_{h}\),
\(\widetilde{w}_{h}\widetilde{t}_{h}^{2}\) and
\(\widetilde{w}_{h}^{2}\widetilde{t}_{h}^{2}\), and
\(\sigma_{1}(\beta,\phi)\) is given by (\ref{eq-signormal}). The
elliptical models are the normal, the multivariate \(t\) with \(5\) and
\(3\) degrees of freedom, the normal contaminated in scale (\(10\%\)
with standard deviation \(3\)) and the multivariate power exponential
distribution of Gómez, Gómez-Villegas and Marín (1998) with shape
parameter \(2\), whose tails are lighter than the normal ones; the two
non-elliptical models have independent components, Student with \(5\)
degrees of freedom and uniform. For \(\beta=0.1\) and \(0.3\) the five
elliptical models satisfy the conditions of Theorem~\ref{thm-sigma1}
other than the uniqueness of the minimizer, which is assumed, since
(\ref{eq-scaleeq}) has a single root and \(a_{J}(\beta,g)\),
\(\lambda_{\mathrm{loc}}(\beta,g)\) and
\(\lambda_{\mathrm{sc}}(\beta,g)\) are positive, and the two models with
independent components are covered by Remark~\ref{rem-indep}.

\begin{longtable}[]{@{}
  >{\raggedright\arraybackslash}p{(\linewidth - 10\tabcolsep) * \real{0.1379}}
  >{\centering\arraybackslash}p{(\linewidth - 10\tabcolsep) * \real{0.1724}}
  >{\centering\arraybackslash}p{(\linewidth - 10\tabcolsep) * \real{0.1724}}
  >{\centering\arraybackslash}p{(\linewidth - 10\tabcolsep) * \real{0.1724}}
  >{\centering\arraybackslash}p{(\linewidth - 10\tabcolsep) * \real{0.1724}}
  >{\centering\arraybackslash}p{(\linewidth - 10\tabcolsep) * \real{0.1724}}@{}}
\caption{Empirical sizes at the nominal level \(0.05\) for the
hypothesis of uncorrelatedness, \(p=4\),
\(n=400\).}\label{tbl-size}\tabularnewline
\toprule\noalign{}
\begin{minipage}[b]{\linewidth}\raggedright
Model
\end{minipage} & \begin{minipage}[b]{\linewidth}\centering
\(\beta\)
\end{minipage} & \begin{minipage}[b]{\linewidth}\centering
uncorrected
\end{minipage} & \begin{minipage}[b]{\linewidth}\centering
\(\sigma_{1}\)
\end{minipage} & \begin{minipage}[b]{\linewidth}\centering
\(\widehat{\tau}_{\mathrm{rad}}\)
\end{minipage} & \begin{minipage}[b]{\linewidth}\centering
\(\widehat{\tau}\)
\end{minipage} \\
\midrule\noalign{}
\endfirsthead
\toprule\noalign{}
\begin{minipage}[b]{\linewidth}\raggedright
Model
\end{minipage} & \begin{minipage}[b]{\linewidth}\centering
\(\beta\)
\end{minipage} & \begin{minipage}[b]{\linewidth}\centering
uncorrected
\end{minipage} & \begin{minipage}[b]{\linewidth}\centering
\(\sigma_{1}\)
\end{minipage} & \begin{minipage}[b]{\linewidth}\centering
\(\widehat{\tau}_{\mathrm{rad}}\)
\end{minipage} & \begin{minipage}[b]{\linewidth}\centering
\(\widehat{\tau}\)
\end{minipage} \\
\midrule\noalign{}
\endhead
\bottomrule\noalign{}
\endlastfoot
normal & 0.1 & 0.046 & 0.045 & 0.046 & 0.045 \\
\(t_{5}\) & 0.1 & 0.070 & 0.028 & 0.048 & 0.048 \\
\(t_{3}\) & 0.1 & 0.084 & 0.014 & 0.059 & 0.059 \\
contaminated normal & 0.1 & 0.045 & 0.016 & 0.048 & 0.048 \\
power exponential & 0.1 & 0.032 & 0.055 & 0.048 & 0.048 \\
independent \(t_{5}\) & 0.1 & 0.030 & 0.012 & 0.019 & 0.050 \\
independent uniform & 0.1 & 0.087 & 0.151 & 0.126 & 0.051 \\
normal & 0.3 & 0.052 & 0.053 & 0.052 & 0.052 \\
\(t_{5}\) & 0.3 & 0.028 & 0.014 & 0.051 & 0.050 \\
\(t_{3}\) & 0.3 & 0.021 & 0.002 & 0.053 & 0.052 \\
contaminated normal & 0.3 & 0.034 & 0.019 & 0.056 & 0.056 \\
power exponential & 0.3 & 0.064 & 0.096 & 0.056 & 0.054 \\
independent \(t_{5}\) & 0.3 & 0.024 & 0.011 & 0.032 & 0.042 \\
independent uniform & 0.3 & 0.126 & 0.198 & 0.104 & 0.046 \\
\end{longtable}

The correction by \(\sigma_{1}\) makes the test very conservative under
heavy tails and liberal under light tails, in agreement with
Theorem~\ref{thm-tau}. Both estimators of \(\tau(\beta,g)\) give sizes
close to the nominal level for the elliptical models, and only
\(\widehat{\tau}\) does so for independent components. For \(\beta=0\)
the two estimators of \(\tau\) are those of Mardia type and of cross
moments, and the comparison is the one of Martín and Marín (2026); for
instance, with independent \(t_{5}\) components and \(n=400\) the sizes
are \(0.003\) and \(0.039\).

\subsection{Small samples}\label{sec-small}

The asymptotic approximation must also be checked in small samples. We
test equicorrelation with \(n=25\), \(p=7\) and an unknown common
correlation, \(\rho_{0}=0.5\) in the simulation, \(20\) degrees of
freedom, with the same fitting procedure as in Section~\ref{sec-hept}
and \(1000\) replicates, none of which was discarded, so that the Monte
Carlo standard error of a size of \(0.05\) is about \(0.007\).
Table~\ref{tbl-small} gives the empirical sizes for the normal and the
multivariate \(t_{5}\) distributions, together with the mean, under
normality, of the effective sample size
\(n_{\beta}=(\sum_{h}\widetilde{w}_{h})^{2}/\sum_{h}\widetilde{w}_{h}^{2}\);
since \(\tau(\beta,\phi)=1\), under normality the division by the true
value of \(\tau\) is the uncorrected test.

\begin{longtable}[]{@{}
  >{\centering\arraybackslash}p{(\linewidth - 14\tabcolsep) * \real{0.1250}}
  >{\centering\arraybackslash}p{(\linewidth - 14\tabcolsep) * \real{0.1250}}
  >{\centering\arraybackslash}p{(\linewidth - 14\tabcolsep) * \real{0.1250}}
  >{\centering\arraybackslash}p{(\linewidth - 14\tabcolsep) * \real{0.1250}}
  >{\centering\arraybackslash}p{(\linewidth - 14\tabcolsep) * \real{0.1250}}
  >{\centering\arraybackslash}p{(\linewidth - 14\tabcolsep) * \real{0.1250}}
  >{\centering\arraybackslash}p{(\linewidth - 14\tabcolsep) * \real{0.1250}}
  >{\centering\arraybackslash}p{(\linewidth - 14\tabcolsep) * \real{0.1250}}@{}}
\caption{Empirical sizes at the nominal level \(0.05\) for the
hypothesis of equicorrelation, \(n=25\), \(p=7\), \(\rho_{0}=0.5\),
\(20\) degrees of freedom, \(1000\) replicates, and mean effective
sample size under normality.}\label{tbl-small}\tabularnewline
\toprule\noalign{}
\begin{minipage}[b]{\linewidth}\centering
\(\beta\)
\end{minipage} & \begin{minipage}[b]{\linewidth}\centering
\(n_{\beta}\), normal
\end{minipage} & \begin{minipage}[b]{\linewidth}\centering
normal, uncorrected
\end{minipage} & \begin{minipage}[b]{\linewidth}\centering
normal, \(\widehat{\tau}\)
\end{minipage} & \begin{minipage}[b]{\linewidth}\centering
\(t_{5}\), uncorrected
\end{minipage} & \begin{minipage}[b]{\linewidth}\centering
\(t_{5}\), \(\tau(\beta,g)\)
\end{minipage} & \begin{minipage}[b]{\linewidth}\centering
\(t_{5}\), \(\widehat{\tau}\)
\end{minipage} & \begin{minipage}[b]{\linewidth}\centering
\(t_{5}\), \(\widehat{\tau}_{\mathrm{rad}}\)
\end{minipage} \\
\midrule\noalign{}
\endfirsthead
\toprule\noalign{}
\begin{minipage}[b]{\linewidth}\centering
\(\beta\)
\end{minipage} & \begin{minipage}[b]{\linewidth}\centering
\(n_{\beta}\), normal
\end{minipage} & \begin{minipage}[b]{\linewidth}\centering
normal, uncorrected
\end{minipage} & \begin{minipage}[b]{\linewidth}\centering
normal, \(\widehat{\tau}\)
\end{minipage} & \begin{minipage}[b]{\linewidth}\centering
\(t_{5}\), uncorrected
\end{minipage} & \begin{minipage}[b]{\linewidth}\centering
\(t_{5}\), \(\tau(\beta,g)\)
\end{minipage} & \begin{minipage}[b]{\linewidth}\centering
\(t_{5}\), \(\widehat{\tau}\)
\end{minipage} & \begin{minipage}[b]{\linewidth}\centering
\(t_{5}\), \(\widehat{\tau}_{\mathrm{rad}}\)
\end{minipage} \\
\midrule\noalign{}
\endhead
\bottomrule\noalign{}
\endlastfoot
0 & 25.0 & 0.056 & 0.052 & 0.483 & 0.011 & 0.044 & 0.071 \\
0.1 & 24.3 & 0.059 & 0.052 & 0.051 & 0.058 & 0.056 & 0.065 \\
0.2 & 22.4 & 0.053 & 0.055 & 0.012 & 0.064 & 0.051 & 0.054 \\
0.3 & 19.7 & 0.047 & 0.057 & 0.003 & 0.050 & 0.053 & 0.068 \\
0.4 & 16.4 & 0.032 & 0.050 & 0.000 & 0.032 & 0.056 & 0.076 \\
0.5 & 12.3 & 0.017 & 0.053 & 0.000 & 0.014 & 0.075 & 0.108 \\
\end{longtable}

With this sample size the statistic \(\widetilde{R}_{\beta,n}\) is
shrunk as \(\beta\) increases, so that the uncorrected test becomes
conservative for \(\beta\geq0.4\) under normality; under the \(t_{5}\)
distribution, for which \(\tau(\beta,g)\) decreases from \(0.98\) for
\(\beta=0.1\) to \(0.76\) for \(\beta=0.5\), it is conservative from
\(\beta=0.2\). The estimator \(\widehat{\tau}\) is biased downwards, and
the ratio of its mean to \(\tau(\beta,g)\) is nearly the same for both
distributions, \(1.01\), \(1.00\), \(0.95\), \(0.88\) and \(0.75\) under
normality and \(1.02\), \(0.99\), \(0.94\), \(0.86\) and \(0.72\) under
the \(t_{5}\) distribution, for \(\beta=0.1,\ldots,0.5\). This bias
compensates for the shrinkage of the statistic, and for \(\beta\leq0.4\)
the test based on \(\widehat{\tau}\) has sizes between \(0.044\) and
\(0.057\) for both distributions, whereas the division by the true value
\(\tau(\beta,g)\) gives a conservative test for \(\beta\geq0.4\), and,
under normality, the division by the mean of \(\widehat{\tau}\) gives
sizes \(0.017\) and \(0.005\) for \(\beta=0.4\) and \(0.5\). For
\(\beta=0.5\), with an effective sample size of about \(12\) under
normality and \(9\) under the \(t_{5}\) distribution for \(15\)
parameters, the test based on \(\widehat{\tau}\) is liberal under the
\(t_{5}\) distribution, with size \(0.075\); the radial estimator is
more liberal for every \(\beta\).

\subsection{Power and contamination}\label{sec-power}

We compare the corrected tests with \(\beta=0\), \(0.1\) and \(0.3\) and
the test based on Kendall's rank correlations with the structured
weighting of Perreault, Nešlehová and Duchesne (2023), for
equicorrelation with \(n=100\), \(p=5\), \(\rho_{0}=0.5\) and unequal
variances, \(9\) degrees of freedom and \(1000\) replicates, none of
which was discarded, so that the Monte Carlo standard error of a size of
\(0.05\) is about \(0.007\). Under the alternatives the correlation
within the first three variables is \(0.5+\delta\), and the other
correlations are \(0.5\). Besides the normal and the multivariate
\(t_{5}\) distributions, we consider two non-elliptical contaminations
of the normal distribution, in which each observation is replaced, with
probability \(0.05\), by the point \(a(1,-1,1,-1,1)^{\top}\) plus a
normal perturbation with standard deviation \(0.1\), before the change
of scale of the variables, with \(a=4\) and \(a=2\). The squared
Mahalanobis distances of these points under the model are about \(155\)
and \(39\).

\begin{longtable}[]{@{}lccccc@{}}
\caption{Empirical rejection probabilities at the nominal level \(0.05\)
for the hypothesis of equicorrelation, \(n=100\), \(p=5\),
\(\rho_{0}=0.5\), \(9\) degrees of freedom, \(1000\) replicates;
\(\delta=0\) gives the size.}\label{tbl-power}\tabularnewline
\toprule\noalign{}
Model & \(\delta\) & \(\beta=0\) & \(\beta=0.1\) & \(\beta=0.3\) &
Kendall \\
\midrule\noalign{}
\endfirsthead
\toprule\noalign{}
Model & \(\delta\) & \(\beta=0\) & \(\beta=0.1\) & \(\beta=0.3\) &
Kendall \\
\midrule\noalign{}
\endhead
\bottomrule\noalign{}
\endlastfoot
normal & 0 & 0.049 & 0.045 & 0.048 & 0.036 \\
normal & 0.1 & 0.290 & 0.276 & 0.229 & 0.235 \\
normal & 0.2 & 0.941 & 0.927 & 0.845 & 0.891 \\
\(t_{5}\) & 0 & 0.049 & 0.053 & 0.046 & 0.051 \\
\(t_{5}\) & 0.1 & 0.144 & 0.230 & 0.188 & 0.210 \\
\(t_{5}\) & 0.2 & 0.695 & 0.877 & 0.765 & 0.807 \\
contaminated, \(a=4\) & 0 & 0.947 & 0.057 & 0.056 & 0.734 \\
contaminated, \(a=4\) & 0.1 & 0.949 & 0.277 & 0.212 & 0.789 \\
contaminated, \(a=4\) & 0.2 & 0.963 & 0.918 & 0.830 & 0.964 \\
contaminated, \(a=2\) & 0 & 0.886 & 0.420 & 0.033 & 0.721 \\
contaminated, \(a=2\) & 0.1 & 0.893 & 0.521 & 0.206 & 0.780 \\
contaminated, \(a=2\) & 0.2 & 0.967 & 0.926 & 0.836 & 0.970 \\
\end{longtable}

All the tests keep the size under the two elliptical distributions.
Under normality the test with \(\beta=0.1\) loses little power with
respect to the normal theory test and is more powerful than the rank
test; under the \(t_{5}\) distribution it is the most powerful of the
four, with \(0.230\) and \(0.877\) for \(\delta=0.1\) and \(0.2\),
against \(0.144\) and \(0.695\) for the normal theory test with the
kurtosis correction and \(0.210\) and \(0.807\) for the rank test. The
test with \(\beta=0.3\) is about as powerful as the rank test under
normality and slightly less powerful under the \(t_{5}\) distribution,
in agreement with the efficiencies of Section~\ref{sec-kendall}. Under
both contaminations the normal theory test and the rank test lose the
size, with empirical sizes between \(0.72\) and \(0.95\). Kendall's
correlations have bounded influence functions which do not redescend, so
a \(5\%\) fraction of points with alternating signs moves them towards a
pattern which is not equicorrelated. The weights of the minimum density
power divergence estimators redescend, but how fast depends on
\(\beta\): the distant contamination is removed already with
\(\beta=0.1\), with size \(0.057\), whereas for the closer one the
relative weight \(e^{-\beta t/2}\) of the contaminating points is still
about \(0.14\) for \(\beta=0.1\), and the size is \(0.420\); with
\(\beta=0.3\) the sizes are \(0.056\) and \(0.033\), and the power is
close to the one under the uncontaminated normal distribution. The value
\(\beta=0.3\) thus gives protection against the two contaminations
considered at a moderate cost in power under the elliptical models. The
Supplementary Material shows the empirical size of these tests under
contamination, with the null hypothesis true for the uncontaminated
distribution, as a function of the Mahalanobis distance of the
contaminating point, from \(0\) to about \(16\); for every \(\beta>0\)
there is a range of intermediate distances, closer to the centre as
\(\beta\) grows, in which the size is not kept.

\subsection{Efficiency with respect to Kendall's rank
correlations}\label{sec-kendall}

For equicorrelation with an unknown common correlation \(\rho_0\), the
Pitman efficiency of the corrected test with respect to the test based
on Kendall's rank correlations with the structured weighting of
Perreault, Nešlehová and Duchesne (2023) reduces to two numbers, one for
each of the two subspaces of local alternatives which are invariant
under the permutations of the variables. The result, which relies on the
eigenstructure of Proposition 4.1 of Perreault, Nešlehová and Duchesne
(2023), is given in the Supplementary Material, with its proof and a
table for \(p=4\). For \(\rho_0=0\) the two numbers coincide, and under
normality the efficiency is \(\pi^{2}/\{9\,\sigma_{1}(\beta,\phi)\}\).
For \(\beta=0.1\) and \(\rho_{0}=0\) it is \(1.07\), \(1.06\), \(1.05\),
\(1.04\), \(1.03\) and \(0.99\) under normality for \(p=3,4,6,8,12\) and
\(20\), and \(0.99\), \(1.02\), \(1.05\), \(1.07\), \(1.08\) and
\(1.00\) under the multivariate \(t\) distribution with \(5\) degrees of
freedom; it increases slightly with \(\rho_0\). For \(\beta\geq0.3\) the
rank tests are more efficient, or about as efficient when the
correlation is high. With respect to the normal theory test with the
kurtosis correction, the efficiency of the test with \(\beta=0.1\) under
the \(t\) distribution with \(5\) degrees of freedom is between \(2.3\)
and \(2.5\) for these dimensions.

\section{Illustration, the heptathlon results}\label{sec-hept}

The heptathlon data of the 1988 Seoul Olympic Games (Everitt and
Hothorn, 2010), available in the R package HSAUR2 (Hothorn and Everitt,
2025), contain the results of \(n=25\) athletes in \(p=7\) events, with
the running times replaced by their negatives, so that a large value is
a good result in every event. We test equicorrelation with an unknown
common correlation, \(r=(p+1)(p-2)/2=20\) degrees of freedom, with the
restricted estimators obtained by continuation from a robust starting
value; for these data, which have ties and a nearly duplicated pair of
athletes, a meaningful root exists up to \(\beta=0.525\).
Table~\ref{tbl-hept} gives, for each \(\beta\), the estimate of the
common correlation, the effective sample size \(n_{\beta}\) of
Section~\ref{sec-small}, the uncorrected statistic and the statistic
divided by \(\widehat{\tau}\), with their p-values, and, for comparison,
the p-value of the statistic divided by the estimate of
\(\sigma_{1}(\beta,g)/\sigma_{1}(\beta,\phi)\).

\begin{longtable}[]{@{}
  >{\centering\arraybackslash}p{(\linewidth - 16\tabcolsep) * \real{0.1111}}
  >{\centering\arraybackslash}p{(\linewidth - 16\tabcolsep) * \real{0.1111}}
  >{\centering\arraybackslash}p{(\linewidth - 16\tabcolsep) * \real{0.1111}}
  >{\centering\arraybackslash}p{(\linewidth - 16\tabcolsep) * \real{0.1111}}
  >{\centering\arraybackslash}p{(\linewidth - 16\tabcolsep) * \real{0.1111}}
  >{\centering\arraybackslash}p{(\linewidth - 16\tabcolsep) * \real{0.1111}}
  >{\centering\arraybackslash}p{(\linewidth - 16\tabcolsep) * \real{0.1111}}
  >{\centering\arraybackslash}p{(\linewidth - 16\tabcolsep) * \real{0.1111}}
  >{\centering\arraybackslash}p{(\linewidth - 16\tabcolsep) * \real{0.1111}}@{}}
\caption{Equicorrelation of the heptathlon results, \(n=25\), \(p=7\),
\(20\) degrees of freedom. The corrected test-statistic is computed from
the value of \(\widehat{\tau}\) before
rounding.}\label{tbl-hept}\tabularnewline
\toprule\noalign{}
\begin{minipage}[b]{\linewidth}\centering
\(\beta\)
\end{minipage} & \begin{minipage}[b]{\linewidth}\centering
\(\widetilde{\rho}_{\beta}\)
\end{minipage} & \begin{minipage}[b]{\linewidth}\centering
\(n_{\beta}\)
\end{minipage} & \begin{minipage}[b]{\linewidth}\centering
\(\widetilde{R}_{\beta,n}\)
\end{minipage} & \begin{minipage}[b]{\linewidth}\centering
p-value
\end{minipage} & \begin{minipage}[b]{\linewidth}\centering
\(\widehat{\tau}\)
\end{minipage} & \begin{minipage}[b]{\linewidth}\centering
\(\widetilde{R}_{\beta,n}^{\ast}\)
\end{minipage} & \begin{minipage}[b]{\linewidth}\centering
p-value
\end{minipage} & \begin{minipage}[b]{\linewidth}\centering
p-value with \(\sigma_{1}\)
\end{minipage} \\
\midrule\noalign{}
\endfirsthead
\toprule\noalign{}
\begin{minipage}[b]{\linewidth}\centering
\(\beta\)
\end{minipage} & \begin{minipage}[b]{\linewidth}\centering
\(\widetilde{\rho}_{\beta}\)
\end{minipage} & \begin{minipage}[b]{\linewidth}\centering
\(n_{\beta}\)
\end{minipage} & \begin{minipage}[b]{\linewidth}\centering
\(\widetilde{R}_{\beta,n}\)
\end{minipage} & \begin{minipage}[b]{\linewidth}\centering
p-value
\end{minipage} & \begin{minipage}[b]{\linewidth}\centering
\(\widehat{\tau}\)
\end{minipage} & \begin{minipage}[b]{\linewidth}\centering
\(\widetilde{R}_{\beta,n}^{\ast}\)
\end{minipage} & \begin{minipage}[b]{\linewidth}\centering
p-value
\end{minipage} & \begin{minipage}[b]{\linewidth}\centering
p-value with \(\sigma_{1}\)
\end{minipage} \\
\midrule\noalign{}
\endhead
\bottomrule\noalign{}
\endlastfoot
0 & 0.547 & 25.00 & 82.40 & \(<10^{-4}\) & 2.444 & 33.72 & 0.028 &
0.008 \\
0.1 & 0.535 & 23.38 & 47.72 & 0.0005 & 0.968 & 49.32 & 0.0003 &
0.0008 \\
0.2 & 0.525 & 21.65 & 45.66 & 0.0009 & 0.943 & 48.42 & 0.0004 &
0.0014 \\
0.3 & 0.516 & 19.11 & 39.86 & 0.005 & 0.886 & 44.99 & 0.001 & 0.009 \\
0.4 & 0.536 & 14.89 & 27.37 & 0.125 & 0.771 & 35.49 & 0.018 & 0.307 \\
0.5 & 0.556 & 7.52 & 11.40 & 0.935 & 0.477 & 23.90 & 0.247 & 0.999 \\
\end{longtable}

For \(\beta=0\) the kurtosis estimate is large, \(\widehat{\tau}=2.44\),
because of one outlying athlete, and the correction reduces the
statistic from \(82.4\) to \(33.7\). From \(\beta=0.1\) the weight of
that athlete is below \(0.01\), and the estimate of \(\tau\) is smaller
than one and decreases with \(\beta\). This decrease is mainly a
finite-sample effect. In the simulation of Section~\ref{sec-small},
under normality and with the same \(n\) and \(p\), the mean values of
\(\widehat{\tau}\) are \(1.01\), \(1.00\), \(0.95\), \(0.88\) and
\(0.75\) for \(\beta=0.1,\ldots,0.5\), so that the ratios of the values
in Table~\ref{tbl-hept} to these means, computed before rounding, are
\(0.96\), \(0.95\), \(0.93\), \(0.88\) and \(0.64\). As shown in
Table~\ref{tbl-small}, the downward bias of \(\widehat{\tau}\)
compensates for the shrinkage of the statistic in samples of this size,
and dividing \(\widehat{\tau}\) by its mean under normality would make
the test conservative; we therefore use \(\widehat{\tau}\) without
calibration. For the heptathlon data the uncorrected p-value increases
from \(0.0005\) to \(0.125\) at \(\beta=0.4\), where it would not reject
equicorrelation at the usual levels, whereas the corrected p-value stays
between \(0.0003\) and \(0.018\) up to \(\beta=0.4\). The correction by
\(\sigma_{1}\) moves the statistic in the direction opposite to the
correction by \(\widehat{\tau}\) and gives the p-value \(0.31\) at
\(\beta=0.4\). The test based on Kendall's correlations with the
structured weighting gives \(46.4\), with p-value \(0.0007\), in
agreement with the corrected tests. For \(\beta=0.5\) the effective
sample size is \(7.5\) for \(15\) parameters, and the asymptotic
approximation should not be trusted. The estimator
\(\widehat{\tau}_{\mathrm{rad}}\) gives values close to those of
\(\widehat{\tau}\), between \(0.94\) and \(0.95\) for \(\beta=0.1\) and
\(0.2\) and \(0.77\) for \(\beta=0.4\).

The corrected tests, the two estimators of \(\tau(\beta,g)\) and the
test based on Kendall's rank correlations are implemented in the R
package betascoreCorEllip, available at
\url{https://github.com/NMA-NMA-NMA/betascoreCorEllip}, which reproduces
Table~\ref{tbl-hept}.

\section{Discussion}\label{sec-discussion}

The distinction between the two scalars is a consequence of the
redescending weights. The argument of Lemma \ref{lem-proj} only uses the
affine equivariance of the functional and the form (\ref{eq-JKg}) of the
two matrices of the estimating function, which follows from the
spherical symmetry, so we expect the same distinction for score-type
tests built from other affine equivariant M-estimators of scatter with
redescending weights. For Wald-type statistics computed from the minimum
density power divergence estimators, on the contrary, the relevant
constant is \(\sigma_1(\beta,g)\) by Theorem~\ref{thm-sigma1}, so that
the correction depends on the test and not only on the estimator.

Some questions remain open. The first is the choice of \(\beta\).
Choosing the value which minimizes an estimate of
\(\sigma_{1}(\beta,g)\) gave, at \(\rho_0=0\), efficiencies with respect
to the rank test between \(0.95\) for the Cauchy distribution and
\(1.09\) under normality, but the validity of the corrected test with a
data-driven \(\beta\) has not been established. The second is the
departure from ellipticity. For the hypothesis of uncorrelatedness the
estimator based on cross moments remains valid for independent,
identically distributed and symmetric components, whereas for
independent components with different distributions, and for a general
correlation matrix outside the elliptical family, the asymptotic
variance-covariance matrix of the score is not proportional to its
normal value, and a calibration by a weighted chi-square distribution,
as in the identity weighting of Perreault, Nešlehová and Duchesne
(2023), would be needed. A generalized score test with an empirical
estimator of that matrix (Kent, 1982) would be valid beyond ellipticity,
but it requires the estimation of a matrix of order \(r\), with \(r=20\)
for \(n=25\) in Section~\ref{sec-hept}, which is the reason for a scalar
correction. Unlike the tests proposed here, the tests based on Kendall's
rank correlations remain valid under monotone transformations of the
marginal distributions, that is, for meta-elliptical distributions.
Finally, in the simulation with \(n=25\) the ratio of the mean of
\(\widehat{\tau}\) to \(\tau(\beta,g)\) was nearly the same under the
normal and the \(t_{5}\) distributions; an explanation of this behaviour
would justify the use of the uncalibrated estimator in small samples
beyond the cases simulated.

\section*{Appendix}\label{appendix}
\addcontentsline{toc}{section}{Appendix}

The proofs follow the notation of Martín and Almaraz (2026). The
parameter is
\(\boldsymbol{\theta}=(\boldsymbol{\mu}^{\top},\mathrm{vech}^{\top}(\boldsymbol{\Sigma}))^{\top}\),
\(\boldsymbol{G}_{p}\) is the duplication matrix, for which
\(\mathrm{vec}(\boldsymbol{\Sigma})=\boldsymbol{G}_{p}\mathrm{vech}(\boldsymbol{\Sigma})\),
and
\(\boldsymbol{U}_{\beta,n}(\boldsymbol{\theta})=\frac{1}{n}\sum_{h=1}^{n}\boldsymbol{u}_{\beta}(\boldsymbol{X}_{h},\boldsymbol{\theta})\)
is the \(\beta\)-score function. All the matrices are evaluated at the
functional \(\boldsymbol{\theta}_{\beta}(g)\) of
Proposition~\ref{prp-equiv}. Let \[
\begin{gathered}\boldsymbol{\theta}_{\beta}(g)=(\boldsymbol{\mu}_{0}^{\top},\mathrm{vech}^{\top}(\boldsymbol{\Sigma}_{\beta}(g)))^{\top},\qquad\boldsymbol{\Sigma}_{\beta}(g)=\boldsymbol{\Lambda}_{\beta}^{1/2}(g)\boldsymbol{R}_{0}\boldsymbol{\Lambda}_{\beta}^{1/2}(g),\qquad\boldsymbol{\Lambda}_{\beta}(g)=c_{\beta}(g)\boldsymbol{\Lambda}_{0},\\ \boldsymbol{A}=\boldsymbol{G}_{p}^{\top}\left(\boldsymbol{\Sigma}_{\beta}^{-1}(g)\otimes\boldsymbol{\Sigma}_{\beta}^{-1}(g)\right)\boldsymbol{G}_{p},\qquad\boldsymbol{s}=\mathrm{vech}(\boldsymbol{\Sigma}_{\beta}(g)),\\ k_{\beta}(g)=\frac{1}{2(2\pi)^{\frac{\beta p}{2}}\det{}^{\frac{\beta}{2}}(\boldsymbol{\Sigma}_{\beta}(g))},\qquad\boldsymbol{h}(\boldsymbol{M})=\mathrm{vech}\left(\boldsymbol{\Lambda}_{\beta}^{1/2}(g)\boldsymbol{M}\boldsymbol{\Lambda}_{\beta}^{1/2}(g)\right),\end{gathered}
\] for a symmetric matrix \(\boldsymbol{M}\) of order \(p\), so that
\(\boldsymbol{h}(\boldsymbol{R}_{0})=\boldsymbol{s}\),
\(\boldsymbol{s}^{\top}\boldsymbol{A}\boldsymbol{s}=p\) and
\begin{equation}\protect\phantomsection\label{eq-hAh}{
\boldsymbol{h}^{\top}(\boldsymbol{M}_{1})\boldsymbol{A}\boldsymbol{h}(\boldsymbol{M}_{2})=\operatorname{tr}\left(\boldsymbol{R}_{0}^{-1}\boldsymbol{M}_{1}\boldsymbol{R}_{0}^{-1}\boldsymbol{M}_{2}\right).
}\end{equation} With
\(\boldsymbol{z}(\boldsymbol{x})=\boldsymbol{\Lambda}_{\beta}^{-1/2}(g)(\boldsymbol{x}-\boldsymbol{\mu}_{0})\)
and
\(w_{\beta}(\boldsymbol{x})=\exp\{-\frac{\beta}{2}\boldsymbol{z}^{\top}(\boldsymbol{x})\boldsymbol{R}_{0}^{-1}\boldsymbol{z}(\boldsymbol{x})\}\),
the components of
\(\boldsymbol{u}_{\beta}(\boldsymbol{x},\boldsymbol{\theta}_{\beta}(g))\)
which correspond to \(\boldsymbol{\mu}\) and to
\(\mathrm{vech}(\boldsymbol{\Sigma})\) are
\begin{equation}\protect\phantomsection\label{eq-uPsi}{
\begin{gathered}\boldsymbol{u}_{\beta}(\boldsymbol{x},\boldsymbol{\mu}_{0})=2k_{\beta}(g)w_{\beta}(\boldsymbol{x})\boldsymbol{\Sigma}_{\beta}^{-1}(g)(\boldsymbol{x}-\boldsymbol{\mu}_{0}),\qquad\boldsymbol{u}_{\beta}(\boldsymbol{x},\mathrm{vech}(\boldsymbol{\Sigma}_{\beta}(g)))=k_{\beta}(g)\boldsymbol{A}\boldsymbol{h}(\boldsymbol{\Psi}_{\beta}(\boldsymbol{x})),\\ \boldsymbol{\Psi}_{\beta}(\boldsymbol{x})=w_{\beta}(\boldsymbol{x})\boldsymbol{z}(\boldsymbol{x})\boldsymbol{z}^{\top}(\boldsymbol{x})-\left(w_{\beta}(\boldsymbol{x})-\beta(\beta+1)^{-(\frac{p}{2}+1)}\right)\boldsymbol{R}_{0},\end{gathered}
}\end{equation} and \(w_{\beta}(\boldsymbol{X})=w(t)\) with the notation
of (\ref{eq-moments}). We denote by
\(\boldsymbol{J}_{\beta,g}(\boldsymbol{\theta})\) minus the expectation
of the matrix of derivatives of
\(\boldsymbol{u}_{\beta}(\boldsymbol{X},\boldsymbol{\theta})\) with
respect to \(\boldsymbol{\theta}\), and by
\(\boldsymbol{K}_{\beta,g}(\boldsymbol{\theta})\) the
variance-covariance matrix of
\(\boldsymbol{u}_{\beta}(\boldsymbol{X},\boldsymbol{\theta})\), both at
the elliptical distribution and at
\(\boldsymbol{\theta}=\boldsymbol{\theta}_{\beta}(g)\). For \(g=\phi\)
they are the matrices \(\boldsymbol{J}_{\beta}(\boldsymbol{\theta})\)
and \(\boldsymbol{K}_{\beta}(\boldsymbol{\theta})\) of Martín and
Almaraz (2026).

\begin{lemma}[]\protect\hypertarget{lem-JK}{}\label{lem-JK}

The matrices \(\boldsymbol{J}_{\beta,g}(\boldsymbol{\theta})\) and
\(\boldsymbol{K}_{\beta,g}(\boldsymbol{\theta})\) are block diagonal
with respect to \(\boldsymbol{\mu}\) and
\(\mathrm{vech}(\boldsymbol{\Sigma})\),
\(\boldsymbol{J}_{\beta,g}(\boldsymbol{\mu})=2k_{\beta}(g)\lambda_{\mathrm{loc}}(\beta,g)\boldsymbol{\Sigma}_{\beta}^{-1}(g)\)
and \begin{equation}\protect\phantomsection\label{eq-JKg}{
\begin{aligned}\boldsymbol{J}_{\beta,g}(\mathrm{vech}(\boldsymbol{\Sigma}))&=k_{\beta}(g)\left\{a_{J}(\beta,g)\boldsymbol{A}+b_{J}(\beta,g)\boldsymbol{A}\boldsymbol{s}\boldsymbol{s}^{\top}\boldsymbol{A}\right\},\\ \boldsymbol{K}_{\beta,g}(\mathrm{vech}(\boldsymbol{\Sigma}))&=k_{\beta}^{2}(g)\left\{2a_{K}(\beta,g)\boldsymbol{A}+b_{K}(\beta,g)\boldsymbol{A}\boldsymbol{s}\boldsymbol{s}^{\top}\boldsymbol{A}\right\},\end{aligned}
}\end{equation} with \(a_{K}\) and \(a_{J}\) given by (\ref{eq-aKaJ}),
\(b_{J}(\beta,g)=\{\lambda_{\mathrm{sc}}(\beta,g)-a_{J}(\beta,g)\}/p\)
and a constant \(b_{K}(\beta,g)\). Under normality,
\(a_{J}(\beta,\phi)=(1+\beta)^{-(\frac{p}{2}+2)}\),
\(b_{J}(\beta,\phi)=\frac{\beta^{2}}{2}(1+\beta)^{-(\frac{p}{2}+2)}\),
\(2a_{K}(\beta,\phi)=\kappa_{1}(p,\beta)\) and
\(b_{K}(\beta,\phi)=\kappa_{2}(p,\beta)\), the constants of Martín and
Almaraz (2026).

\end{lemma}

Proof. Let
\(\boldsymbol{Y}=\boldsymbol{\Sigma}_{\beta}^{-1/2}(g)(\boldsymbol{X}-\boldsymbol{\mu}_{0})\),
which is spherical with \(\boldsymbol{Y}^{\top}\boldsymbol{Y}=t\), and,
for a symmetric matrix \(\boldsymbol{M}\), let \[
\boldsymbol{H}(\boldsymbol{M})=\boldsymbol{\Sigma}_{\beta}^{-1/2}(g)\boldsymbol{\Lambda}_{\beta}^{1/2}(g)\boldsymbol{M}\boldsymbol{\Lambda}_{\beta}^{1/2}(g)\boldsymbol{\Sigma}_{\beta}^{-1/2}(g).
\] Then
\(\operatorname{tr}\{\boldsymbol{H}(\boldsymbol{M}_{1})\boldsymbol{H}(\boldsymbol{M}_{2})\}=\boldsymbol{h}^{\top}(\boldsymbol{M}_{1})\boldsymbol{A}\boldsymbol{h}(\boldsymbol{M}_{2})\)
and
\(\operatorname{tr}\{\boldsymbol{H}(\boldsymbol{M})\}=\boldsymbol{h}^{\top}(\boldsymbol{M})\boldsymbol{A}\boldsymbol{s}\)
by (\ref{eq-hAh}), and \[
\boldsymbol{h}^{\top}(\boldsymbol{M})\boldsymbol{A}\boldsymbol{h}(\boldsymbol{\Psi}_{\beta}(\boldsymbol{X}))=w(t)\boldsymbol{Y}^{\top}\boldsymbol{H}(\boldsymbol{M})\boldsymbol{Y}-\left(w(t)-\beta(\beta+1)^{-(\frac{p}{2}+1)}\right)\operatorname{tr}\{\boldsymbol{H}(\boldsymbol{M})\}.
\] Since \(\boldsymbol{Y}/\sqrt{t}\) is uniform on the unit sphere and
independent of \(t\), for symmetric matrices \(\boldsymbol{H}_{1}\) and
\(\boldsymbol{H}_{2}\) and every function \(f\) with finite
expectations,
\(\mathrm{E}[f(t)\boldsymbol{Y}^{\top}\boldsymbol{H}_{1}\boldsymbol{Y}]=\mathrm{E}[f(t)t]\operatorname{tr}(\boldsymbol{H}_{1})/p\)
and \[
\mathrm{E}\left[f(t)\boldsymbol{Y}^{\top}\boldsymbol{H}_{1}\boldsymbol{Y}\,\boldsymbol{Y}^{\top}\boldsymbol{H}_{2}\boldsymbol{Y}\right]=\frac{\mathrm{E}[f(t)t^{2}]}{p(p+2)}\left\{2\operatorname{tr}(\boldsymbol{H}_{1}\boldsymbol{H}_{2})+\operatorname{tr}(\boldsymbol{H}_{1})\operatorname{tr}(\boldsymbol{H}_{2})\right\}.
\] In particular
\(\mathrm{E}[\boldsymbol{\Psi}_{\beta}(\boldsymbol{X})]=\boldsymbol{0}_{p\times p}\)
by (\ref{eq-scaleeq}). With \(f=w^{2}\), the covariance of the
expression above for \(\boldsymbol{M}_{1}\) and for
\(\boldsymbol{M}_{2}\) is \[
2a_{K}\boldsymbol{h}^{\top}(\boldsymbol{M}_{1})\boldsymbol{A}\boldsymbol{h}(\boldsymbol{M}_{2})+b_{K}\boldsymbol{h}^{\top}(\boldsymbol{M}_{1})\boldsymbol{A}\boldsymbol{s}\boldsymbol{s}^{\top}\boldsymbol{A}\boldsymbol{h}(\boldsymbol{M}_{2})
\] for a constant \(b_{K}\), which gives the second expression of
(\ref{eq-JKg}) by (\ref{eq-uPsi}), because
\(\boldsymbol{h}(\boldsymbol{M})\) takes every value of
\(\mathbb{R}^{p(p+1)/2}\). For the first one, replace
\(\boldsymbol{\Sigma}_{\beta}(g)\) by
\(\boldsymbol{\Sigma}_{\beta}(g)+\epsilon\boldsymbol{\Lambda}_{\beta}^{1/2}(g)\boldsymbol{M}_{2}\boldsymbol{\Lambda}_{\beta}^{1/2}(g)\)
in the weight and in the last term of
\(\boldsymbol{\Lambda}_{\beta}^{1/2}(g)\boldsymbol{\Psi}_{\beta}(\boldsymbol{X})\boldsymbol{\Lambda}_{\beta}^{1/2}(g)\);
the factor \(k_{\beta}(g)\boldsymbol{A}\) need not be differentiated,
because
\(\mathrm{E}[\boldsymbol{\Psi}_{\beta}(\boldsymbol{X})]=\boldsymbol{0}_{p\times p}\).
With \(\boldsymbol{H}_{i}=\boldsymbol{H}(\boldsymbol{M}_{i})\), the
derivative of the weight at \(\epsilon=0\) is
\(\frac{\beta}{2}w(t)\boldsymbol{Y}^{\top}\boldsymbol{H}_{2}\boldsymbol{Y}\),
and the derivative of the expectation of
\(\boldsymbol{h}^{\top}(\boldsymbol{M}_{1})\boldsymbol{A}\boldsymbol{h}(\boldsymbol{\Psi}_{\beta}(\boldsymbol{X}))\)
is \[
\frac{\beta A_{2}}{2p(p+2)}\left\{2\operatorname{tr}(\boldsymbol{H}_{1}\boldsymbol{H}_{2})+\operatorname{tr}(\boldsymbol{H}_{1})\operatorname{tr}(\boldsymbol{H}_{2})\right\}-\frac{\beta A_{1}}{2p}\operatorname{tr}(\boldsymbol{H}_{1})\operatorname{tr}(\boldsymbol{H}_{2})-\frac{A_{1}}{p}\operatorname{tr}(\boldsymbol{H}_{1}\boldsymbol{H}_{2}),
\] that is,
\(-a_{J}\operatorname{tr}(\boldsymbol{H}_{1}\boldsymbol{H}_{2})-b_{J}\operatorname{tr}(\boldsymbol{H}_{1})\operatorname{tr}(\boldsymbol{H}_{2})\).
The components of \(\boldsymbol{\mu}\) are odd functions of
\(\boldsymbol{X}-\boldsymbol{\mu}_{0}\) and those of
\(\mathrm{vech}(\boldsymbol{\Sigma})\) are even, which gives the block
diagonal form, and the block of \(\boldsymbol{\mu}\) is obtained in the
same way. The values under normality follow from
Corollary~\ref{cor-normal} and from the expressions of
\(\boldsymbol{J}_{\beta}(\boldsymbol{\theta})\) and
\(\boldsymbol{K}_{\beta}(\boldsymbol{\theta})\) of Martín and Almaraz
(2026). The details are given in the Supplementary Material.

\subsection*{\texorpdfstring{Proof of Theorem
\ref{thm-sigma1}}{Proof of Theorem }}\label{proof-of-theorem--thm-sigma1}
\addcontentsline{toc}{subsection}{Proof of Theorem \ref{thm-sigma1}}

By the usual expansion of an M-estimator at a consistent root, the
asymptotic variance-covariance matrix of the estimator of
\(\mathrm{vech}(\boldsymbol{\Sigma})\) is the product of the inverse of
\(\boldsymbol{J}_{\beta,g}(\mathrm{vech}(\boldsymbol{\Sigma}))\),
\(\boldsymbol{K}_{\beta,g}(\mathrm{vech}(\boldsymbol{\Sigma}))\) and the
same inverse, by the block diagonal form of Lemma~\ref{lem-JK} and
\(\lambda_{\mathrm{loc}}(\beta,g)\neq0\). Since
\(\boldsymbol{s}^{\top}\boldsymbol{A}\boldsymbol{s}=p\) and
\(a_{J}+pb_{J}=\lambda_{\mathrm{sc}}\), the Sherman-Morrison formula
gives \[
\boldsymbol{J}_{\beta,g}^{-1}(\mathrm{vech}(\boldsymbol{\Sigma}))=\frac{1}{k_{\beta}(g)a_{J}(\beta,g)}\left\{\boldsymbol{A}^{-1}-\frac{b_{J}(\beta,g)}{\lambda_{\mathrm{sc}}(\beta,g)}\boldsymbol{s}\boldsymbol{s}^{\top}\right\},
\] which exists because \(a_{J}(\beta,g)\) and
\(\lambda_{\mathrm{sc}}(\beta,g)\) are different from zero, and then, by
(\ref{eq-JKg}), \[
\boldsymbol{J}_{\beta,g}^{-1}(\mathrm{vech}(\boldsymbol{\Sigma}))\boldsymbol{K}_{\beta,g}(\mathrm{vech}(\boldsymbol{\Sigma}))\boldsymbol{J}_{\beta,g}^{-1}(\mathrm{vech}(\boldsymbol{\Sigma}))=\frac{2a_{K}(\beta,g)}{a_{J}^{2}(\beta,g)}\boldsymbol{A}^{-1}+\sigma_{2}\boldsymbol{s}\boldsymbol{s}^{\top}
\] for a constant \(\sigma_{2}\). As in Martín and Almaraz (2026),
\(\boldsymbol{A}^{-1}=\boldsymbol{G}_{p}^{+}(\boldsymbol{\Sigma}_{\beta}(g)\otimes\boldsymbol{\Sigma}_{\beta}(g))\boldsymbol{G}_{p}^{+\top}\),
with
\(\boldsymbol{G}_{p}^{+}=(\boldsymbol{G}_{p}^{\top}\boldsymbol{G}_{p})^{-1}\boldsymbol{G}_{p}^{\top}\),
so the asymptotic covariance of the elements \((i,j)\) and \((k,l)\) of
the estimator is
\(\sigma_{1}(\sigma_{ik}\sigma_{jl}+\sigma_{il}\sigma_{jk})+\sigma_{2}\sigma_{ij}\sigma_{kl}\),
with \(\sigma_{ij}\) the elements of \(\boldsymbol{\Sigma}_{\beta}(g)\)
and \(\sigma_{1}=a_{K}(\beta,g)/a_{J}^{2}(\beta,g)\), which is the form
of Lemma 1 of Tyler (1983) and gives (\ref{eq-sigma1}).

\subsection*{\texorpdfstring{Proof of Theorem
\ref{thm-tau}}{Proof of Theorem }}\label{proof-of-theorem--thm-tau}
\addcontentsline{toc}{subsection}{Proof of Theorem \ref{thm-tau}}

As in Martín and Almaraz (2026), let \(\boldsymbol{\eta}\) be the
parameter formed by \(\boldsymbol{\mu}\), the variances and the
correlation coefficients, \(\boldsymbol{\eta}_{(1)}\) the vector of
nuisance parameters, formed by \(\boldsymbol{\mu}\), the variances and,
for the equicorrelation with an unknown common coefficient, this
coefficient, and let the subscripts \(1\) and \(2\) in the blocks of
\(\boldsymbol{J}_{\beta,g}(\boldsymbol{\eta})\),
\(\boldsymbol{K}_{\beta,g}(\boldsymbol{\eta})\) and
\(\boldsymbol{U}_{\beta,n}(\boldsymbol{\eta})\) refer to
\(\boldsymbol{\eta}_{(1)}\) and to the correlation parameters whose
value is fixed by the null hypothesis. Let \(\boldsymbol{N}\) and
\(\boldsymbol{T}\) be the Jacobian matrices of
\(\mathrm{vech}(\boldsymbol{\Sigma})\) with respect to the components of
\(\boldsymbol{\eta}_{(1)}\) other than \(\boldsymbol{\mu}\) and to the
remaining correlation parameters,
\(\boldsymbol{A}_{11}=\boldsymbol{N}^{\top}\boldsymbol{A}\boldsymbol{N}\),
\(\boldsymbol{A}_{21}=\boldsymbol{T}^{\top}\boldsymbol{A}\boldsymbol{N}\)
and
\(\boldsymbol{A}_{\perp}=\boldsymbol{A}-\boldsymbol{A}\boldsymbol{N}\boldsymbol{A}_{11}^{-1}\boldsymbol{N}^{\top}\boldsymbol{A}\).
Every hypothesis on the correlation matrix leaves the variances free, so
that \(\boldsymbol{s}=\boldsymbol{N}\boldsymbol{c}\), with
\(\boldsymbol{c}\) the vector formed by the variances and zeros in the
remaining components. Let \(\widetilde{\boldsymbol{\eta}}_{\beta}\) be
the restricted estimator, for which
\(\boldsymbol{U}_{\beta,n,1}(\widetilde{\boldsymbol{\eta}}_{\beta})=\boldsymbol{0}\),
and \(\boldsymbol{\eta}_{\beta}(g)\) the value of \(\boldsymbol{\eta}\)
which corresponds to \(\boldsymbol{\theta}_{\beta}(g)\). By the lemma on
the short form of the test-statistic of Martín and Almaraz (2026,
Section 2.3), \(\widetilde{R}_{\beta,n}\) is the quadratic form of
\(\sqrt{n}\,\boldsymbol{U}_{\beta,n,2}(\widetilde{\boldsymbol{\eta}}_{\beta})\)
in the inverse of the normal theory matrix
\(\boldsymbol{K}_{\beta,22}(\boldsymbol{\eta})-\boldsymbol{K}_{\beta,21}(\boldsymbol{\eta})\boldsymbol{K}_{\beta,11}^{-1}(\boldsymbol{\eta})\boldsymbol{K}_{\beta,12}(\boldsymbol{\eta})\)
evaluated at \(\widetilde{\boldsymbol{\eta}}_{\beta}\), which converges
in probability, as \(n\rightarrow\infty\), to its value at
\(\boldsymbol{\eta}_{\beta}(g)\). Let \(\boldsymbol{C}_{g}\) be the
asymptotic variance-covariance matrix of
\(\sqrt{n}\,\boldsymbol{U}_{\beta,n,2}(\widetilde{\boldsymbol{\eta}}_{\beta})\)
at the elliptical distribution.

\begin{lemma}[]\protect\hypertarget{lem-proj}{}\label{lem-proj}

For every hypothesis on the correlation matrix,
\(\boldsymbol{J}_{\beta,g,21}(\boldsymbol{\eta})\boldsymbol{J}_{\beta,g,11}^{-1}(\boldsymbol{\eta})\)
does not depend on \(g\) and
\(\boldsymbol{C}_{g}=\tau(\beta,g)\,\boldsymbol{C}_{\phi}\), where
\(\boldsymbol{C}_{\phi}=\boldsymbol{K}_{\beta,22}(\boldsymbol{\eta})-\boldsymbol{K}_{\beta,21}(\boldsymbol{\eta})\boldsymbol{K}_{\beta,11}^{-1}(\boldsymbol{\eta})\boldsymbol{K}_{\beta,12}(\boldsymbol{\eta})\)
is computed with the normal theory matrices at the same parameter.

\end{lemma}

Proof. Let
\(\boldsymbol{M}(\alpha_{1},\alpha_{2})=\alpha_{1}\boldsymbol{A}+\alpha_{2}\boldsymbol{A}\boldsymbol{s}\boldsymbol{s}^{\top}\boldsymbol{A}\),
as in the proofs of Martín and Almaraz (2026). Since
\(\boldsymbol{s}=\boldsymbol{N}\boldsymbol{c}\), \[
\boldsymbol{T}^{\top}\boldsymbol{M}(\alpha_{1},\alpha_{2})\boldsymbol{N}=\alpha_{1}\boldsymbol{A}_{21}+\alpha_{2}\boldsymbol{A}_{21}\boldsymbol{c}\boldsymbol{c}^{\top}\boldsymbol{A}_{11}=\boldsymbol{A}_{21}\boldsymbol{A}_{11}^{-1}\boldsymbol{N}^{\top}\boldsymbol{M}(\alpha_{1},\alpha_{2})\boldsymbol{N},
\] and
\(\boldsymbol{N}^{\top}\boldsymbol{M}(\alpha_{1},\alpha_{2})\boldsymbol{N}=\alpha_{1}\boldsymbol{A}_{11}+\alpha_{2}\boldsymbol{A}_{11}\boldsymbol{c}\boldsymbol{c}^{\top}\boldsymbol{A}_{11}\)
is nonsingular when \(\alpha_{1}\neq0\) and
\(\alpha_{1}+p\alpha_{2}\neq0\), because
\(\boldsymbol{c}^{\top}\boldsymbol{A}_{11}\boldsymbol{c}=\boldsymbol{s}^{\top}\boldsymbol{A}\boldsymbol{s}=p\).
By Lemma~\ref{lem-JK} the blocks of
\(\boldsymbol{J}_{\beta,g}(\boldsymbol{\eta})\) which do not involve
\(\boldsymbol{\mu}\) are of this form with
\((\alpha_{1},\alpha_{2})=k_{\beta}(g)(a_{J},b_{J})\), for which
\(\alpha_{1}+p\alpha_{2}=k_{\beta}(g)\lambda_{\mathrm{sc}}\), the block
of \(\boldsymbol{\mu}\) is nonsingular because
\(\lambda_{\mathrm{loc}}\neq0\), and the cross blocks with
\(\boldsymbol{\mu}\) are zero. Hence
\(\boldsymbol{J}_{\beta,g,21}(\boldsymbol{\eta})\boldsymbol{J}_{\beta,g,11}^{-1}(\boldsymbol{\eta})\)
is formed by a zero block, for \(\boldsymbol{\mu}\), and
\(\boldsymbol{A}_{21}\boldsymbol{A}_{11}^{-1}\), whatever \(g\). A
Taylor expansion of \(\boldsymbol{U}_{\beta,n}\) around
\(\boldsymbol{\eta}_{\beta}(g)\) and
\(\boldsymbol{U}_{\beta,n,1}(\widetilde{\boldsymbol{\eta}}_{\beta})=\boldsymbol{0}\)
then give \begin{equation}\protect\phantomsection\label{eq-projscore}{
\sqrt{n}\,\boldsymbol{U}_{\beta,n,2}(\widetilde{\boldsymbol{\eta}}_{\beta})=\boldsymbol{T}^{\top}\left(\boldsymbol{I}-\boldsymbol{A}\boldsymbol{N}\boldsymbol{A}_{11}^{-1}\boldsymbol{N}^{\top}\right)\sqrt{n}\,\boldsymbol{U}_{\beta,n}(\mathrm{vech}(\boldsymbol{\Sigma}_{\beta}(g)))+R_{n},
}\end{equation} with \(R_{n}\) converging to zero in probability as
\(n\rightarrow\infty\), the same expression as under normality. Since
\((\boldsymbol{I}-\boldsymbol{A}\boldsymbol{N}\boldsymbol{A}_{11}^{-1}\boldsymbol{N}^{\top})\boldsymbol{A}\boldsymbol{s}=\boldsymbol{0}\)
and
\((\boldsymbol{I}-\boldsymbol{A}\boldsymbol{N}\boldsymbol{A}_{11}^{-1}\boldsymbol{N}^{\top})\boldsymbol{A}(\boldsymbol{I}-\boldsymbol{N}\boldsymbol{A}_{11}^{-1}\boldsymbol{N}^{\top}\boldsymbol{A})=\boldsymbol{A}_{\perp}\),
the central limit theorem and (\ref{eq-JKg}) give
\(\boldsymbol{C}_{g}=2k_{\beta}^{2}(g)a_{K}(\beta,g)\boldsymbol{T}^{\top}\boldsymbol{A}_{\perp}\boldsymbol{T}\).
The same computation with \(\phi\) gives
\(\boldsymbol{C}_{\phi}=2k_{\beta}^{2}(g)a_{K}(\beta,\phi)\boldsymbol{T}^{\top}\boldsymbol{A}_{\perp}\boldsymbol{T}\),
which is the matrix of the statement, and the lemma follows with
\(\tau(\beta,g)=a_{K}(\beta,g)/a_{K}(\beta,\phi)\).

By Lemma~\ref{lem-proj},
\(\sqrt{n}\,\boldsymbol{U}_{\beta,n,2}(\widetilde{\boldsymbol{\eta}}_{\beta})\)
converges in distribution, as \(n\rightarrow\infty\), to a normal
distribution with mean zero and variance-covariance matrix
\(\tau(\beta,g)\boldsymbol{C}_{\phi}\), and \(\widetilde{R}_{\beta,n}\)
is its quadratic form in the inverse of a consistent estimator of
\(\boldsymbol{C}_{\phi}\), a nonsingular matrix of order \(r\), which
gives (\ref{eq-tau}).

Under the local alternatives the functional is, by
Proposition~\ref{prp-equiv}, the one of the null hypothesis with
\(\mathrm{vech}(\boldsymbol{\Sigma}_{\beta}(g))\) replaced by
\(\boldsymbol{s}+n^{-1/2}\boldsymbol{h}(\boldsymbol{\Delta})\), so that
the expectation of
\(\sqrt{n}\,\boldsymbol{U}_{\beta,n}(\mathrm{vech}(\boldsymbol{\Sigma}_{\beta}(g)))\)
tends to
\(\boldsymbol{J}_{\beta,g}(\mathrm{vech}(\boldsymbol{\Sigma}))\boldsymbol{h}(\boldsymbol{\Delta})\).
The alternatives are contiguous by the local asymptotic normality
assumed, so (\ref{eq-projscore}) still holds and, by Le Cam's third
lemma,
\(\sqrt{n}\,\boldsymbol{U}_{\beta,n,2}(\widetilde{\boldsymbol{\eta}}_{\beta})\)
converges in distribution to a normal distribution with the same
variance-covariance matrix and mean \[
\boldsymbol{T}^{\top}\left(\boldsymbol{I}-\boldsymbol{A}\boldsymbol{N}\boldsymbol{A}_{11}^{-1}\boldsymbol{N}^{\top}\right)\boldsymbol{J}_{\beta,g}(\mathrm{vech}(\boldsymbol{\Sigma}))\boldsymbol{h}(\boldsymbol{\Delta})=k_{\beta}(g)a_{J}(\beta,g)\boldsymbol{T}^{\top}\boldsymbol{A}_{\perp}\boldsymbol{h}(\boldsymbol{\Delta}).
\] Hence \(\widetilde{R}_{\beta,n}/\tau(\beta,g)\) converges in
distribution to a noncentral chi-square distribution with \(r\) degrees
of freedom and noncentrality parameter \[
\frac{a_{J}^{2}(\beta,g)}{2a_{K}(\beta,g)}\boldsymbol{h}^{\top}(\boldsymbol{\Delta})\boldsymbol{A}_{\perp}\boldsymbol{T}(\boldsymbol{T}^{\top}\boldsymbol{A}_{\perp}\boldsymbol{T})^{-1}\boldsymbol{T}^{\top}\boldsymbol{A}_{\perp}\boldsymbol{h}(\boldsymbol{\Delta})=\frac{1}{2\sigma_{1}(\beta,g)}\operatorname{tr}\left(\left(\boldsymbol{R}_{0}^{-1}\boldsymbol{\Delta}^{\ast}\right)^{2}\right),
\] where \(\boldsymbol{\Delta}^{\ast}\) is the adjusted matrix of Martín
and Almaraz (2026) and the equality is the auxiliary lemma of their
Appendix. Since they obtain
\(\delta_{0}(\phi)=\frac{1}{2}\operatorname{tr}((\boldsymbol{R}_{0}^{-1}\boldsymbol{\Delta}^{\ast})^{2})\),
this is (\ref{eq-ncp}). A detailed version of the proofs of this
appendix is given in the Supplementary Material.

\subsection*{\texorpdfstring{Proof of Corollary
\ref{cor-normal}}{Proof of Corollary }}\label{proof-of-corollary--cor-normal}
\addcontentsline{toc}{subsection}{Proof of Corollary \ref{cor-normal}}

Under normality \(c_{\beta}(\phi)=1\) and \(t\sim\chi_{p}^{2}\), so that
\(\mathrm{E}[e^{-\frac{\alpha}{2}t}t^{k}]=(1+\alpha)^{-(\frac{p}{2}+k)}2^{k}\Gamma(\frac{p}{2}+k)/\Gamma(\frac{p}{2})\),
which gives the three moments with \(\alpha=\beta\) for \(A_{1}\) and
\(A_{2}\) and \(\alpha=2\beta\) for \(B\). Then
\((p+2)A_{1}-\beta A_{2}=p(p+2)(1+\beta)^{-(\frac{p}{2}+2)}\), and
(\ref{eq-signormal}) and \(\tau(\beta,\phi)=1\) follow.

\subsection*{\texorpdfstring{Proof of Theorem
\ref{thm-corrected}}{Proof of Theorem }}\label{proof-of-theorem--thm-corrected}
\addcontentsline{toc}{subsection}{Proof of Theorem \ref{thm-corrected}}

The restricted estimators are consistent for
\(\boldsymbol{\theta}_{\beta}(g)\) under the null hypothesis by
Proposition~\ref{prp-equiv}. The functions \(w^{2}(t)t^{2}\) and
\(w^{2}(t)z_{i}^{2}z_{j}^{2}\) are continuous in the parameter and
bounded for \(\beta>0\), and bounded on a neighbourhood of the parameter
by a multiple of \(1+(\boldsymbol{x}^{\top}\boldsymbol{x})^{2}\) for
\(\beta=0\), so the sample means in (\ref{eq-tauhat}) converge in
probability, as \(n\rightarrow\infty\), to \(B/\{p(p+2)\}\) and to
\(\mathrm{E}[w^{2}Y_{1}^{2}Y_{2}^{2}]\), which coincide by
(\ref{eq-aKaJ}); the limits do not depend on the square root used in the
standardization, because \(\boldsymbol{Y}\) is spherical. Hence both
estimators are consistent, and (\ref{eq-corrected}) follows from
Theorem~\ref{thm-tau} and Slutsky's theorem.

\section*{References}\label{references}
\addcontentsline{toc}{section}{References}

Basu, A., Harris, I. R., Hjort, N. L. and Jones, M. C. (1998). Robust
and efficient estimation by minimising a density power divergence.
\emph{Biometrika}, \textbf{85}, 549--559.

Basu, A., Ghosh, A., Martín, N. and Pardo, L. (2022). A robust
generalization of the Rao test. \emph{Journal of Business \& Economic
Statistics}, \textbf{40}, 868--879.

Chakraborty, S., Basu, A. and Ghosh, A. (2026). A componentwise
estimation procedure for multivariate location and scatter: robustness,
efficiency and scalability. \emph{Journal of Multivariate Analysis},
\textbf{212}, 105546.

Everitt, B. S. and Hothorn, T. (2010). \emph{A Handbook of Statistical
Analyses Using R}, 2nd ed.~Chapman and Hall/CRC, Boca Raton.

Frahm, G. (2009). Asymptotic distributions of robust shape matrices and
scales. \emph{Journal of Multivariate Analysis}, \textbf{100},
1329--1337.

Gómez, E., Gómez-Villegas, M. A. and Marín, J. M. (1998). A multivariate
generalization of the power exponential family of distributions.
\emph{Communications in Statistics -- Theory and Methods}, \textbf{27},
589--600.

Hallin, M. and Paindaveine, D. (2006). Semiparametrically efficient
rank-based inference for shape. I. Optimal rank-based tests for
sphericity. \emph{The Annals of Statistics}, \textbf{34}, 2707--2756.

Hothorn, T. and Everitt, B. S. (2025). \emph{HSAUR2: A Handbook of
Statistical Analyses Using R (2nd Edition)}. R package version 1.1-21.
doi:10.32614/CRAN.package.HSAUR2.

Kent, J. T. (1982). Robust properties of likelihood ratio tests.
\emph{Biometrika}, \textbf{69}, 19--27.

Lehmann, E. L. and Romano, J. P. (2005). \emph{Testing Statistical
Hypotheses}, 3rd ed.~Springer, New York.

Lopuhaä, H. P. (2025). Asymptotics of estimators for structured
covariance matrices. \emph{Journal of Multivariate Analysis},
\textbf{208}, 105443.

Martín, N. and Almaraz, E. (2026). Rao's score tests on correlation
matrices. arXiv:2012.14238.

Martín, N. and Marín, J. M. (2026). Rao's score tests for
uncorrelatedness in high dimension. Submitted.

Muirhead, R. J. and Waternaux, C. M. (1980). Asymptotic distributions in
canonical correlation analysis and other multivariate procedures for
nonnormal populations. \emph{Biometrika}, \textbf{67}, 31--43.

Perreault, S., Nešlehová, J. G. and Duchesne, T. (2023). Hypothesis
tests for structured rank correlation matrices. \emph{Journal of the
American Statistical Association}, \textbf{118}, 2889--2900.

Shapiro, A. and Browne, M. W. (1987). Analysis of covariance structures
under elliptical distributions. \emph{Journal of the American
Statistical Association}, \textbf{82}, 1092--1097.

Shevlyakov, G. L. and Oja, H. (2016). \emph{Robust Correlation. Theory
and Applications}. Wiley, Chichester.

Tyler, D. E. (1983). Robustness and efficiency properties of scatter
matrices. \emph{Biometrika}, \textbf{70}, 411--420.

\clearpage
\setcounter{section}{0}\setcounter{equation}{0}\setcounter{table}{0}\setcounter{figure}{0}\setcounter{theorem}{0}
\makeatletter\newcounter{Slemma}\let\c@lemma\c@Slemma\makeatother
\renewcommand{\thesection}{S\arabic{section}}
\renewcommand{\theequation}{S\arabic{equation}}
\renewcommand{\thetable}{S\arabic{table}}
\renewcommand{\thefigure}{S\arabic{figure}}
\renewcommand{\theproposition}{S\arabic{proposition}}
\renewcommand{\thelemma}{S\arabic{lemma}}
\renewcommand{\theHsection}{S\arabic{section}}
\renewcommand{\theHequation}{S\arabic{equation}}
\renewcommand{\theHtable}{S\arabic{table}}
\renewcommand{\theHfigure}{S\arabic{figure}}
\renewcommand{\theHtheorem}{S\arabic{theorem}}
\providecommand{\theHproposition}{}\renewcommand{\theHproposition}{SP\arabic{proposition}}
\providecommand{\theHlemma}{}\renewcommand{\theHlemma}{SL\arabic{lemma}}
\markboth{N. Mart\'in and J. M. Mar\'in}{Supplementary material}
\begin{center}
{\large\bfseries Supplementary Material for ``Robust Rao's score tests on correlation matrices under elliptical distributions''}\\[6pt]
N. MART\'IN \quad J. M. MAR\'IN
\end{center}

\section{Efficiency with respect to Kendall's rank
correlations}\label{S-sec-kendall}

The numbering of equations, theorems and sections without the prefix S
refers to the paper.

Consider the hypothesis of equicorrelation with an unknown common
correlation,
\(\boldsymbol{R}=(1-\rho)\boldsymbol{I}_{p}+\rho\boldsymbol{1}_{p}\boldsymbol{1}_{p}^{\top}\),
with arbitrary variances, and contiguous alternatives
\(\boldsymbol{R}_{n}=\boldsymbol{R}(\rho_{0})+n^{-1/2}\boldsymbol{\Delta}\),
where \(\boldsymbol{\Delta}\) is symmetric with zero diagonal and
\(\boldsymbol{\delta}=\mathrm{vecl}(\boldsymbol{\Delta})\), the
vector of its \(p(p-1)/2\) elements below the diagonal, is orthogonal to
\(\boldsymbol{1}\). By equation (9) of the paper the
noncentrality parameter of the corrected test of
Theorem~8 of the paper is
\(\boldsymbol{\delta}^{\top}\boldsymbol{\Gamma}_{\perp}^{-}(\rho_{0})\boldsymbol{\delta}/\sigma_{1}(\beta,g)\),
where \(\boldsymbol{\Gamma}(\rho_{0})\) is the asymptotic
variance-covariance matrix of the sample correlations under normality
and \(\boldsymbol{\Gamma}_{\perp}^{-}\) its generalized inverse on the
orthogonal complement of \(\boldsymbol{1}\).

At an elliptical distribution Kendall's rank correlations satisfy
\(\tau_{jk}=(2/\pi)\arcsin\rho_{jk}\), so equicorrelation of
\(\boldsymbol{R}\) is equivalent to equicorrelation of the matrix of
Kendall's correlations, and the local alternative becomes
\(c(\rho_{0})\boldsymbol{\delta}\) with
\(c(\rho_{0})=2\{\pi(1-\rho_{0}^{2})^{1/2}\}^{-1}\). Perreault,
Nešlehová and Duchesne (2023, Proposition 4.1) showed that, under
exchangeability, the variance-covariance matrices of the vector of
Kendall's correlations have only three eigenvalues, with multiplicities
\(1\), \(p-1\) and \(p(p-3)/2\) and eigenvectors which do not depend on
the parameters, and they used this structure to weight their
test-statistics. The test with the structured weighting has
noncentrality parameter
\(c^{2}(\rho_{0})\boldsymbol{\delta}^{\top}\boldsymbol{K}_{\perp}^{-}(g,\rho_{0})\boldsymbol{\delta}\),
where \(\boldsymbol{K}(g,\rho_{0})\) is the asymptotic
variance-covariance matrix of the sample Kendall's correlations, which
depends on \(g\) and is not proportional to
\(\boldsymbol{\Gamma}(\rho_{0})\).

\begin{proposition}[]\protect\hypertarget{S-prp-kendall}{}\label{S-prp-kendall}

Let \(p\geq4\), and let \(\gamma_{i}(\rho_{0})\) and
\(\kappa_{i}(g,\rho_{0})\), \(i=1,2\), be the eigenvalues of
\(\boldsymbol{\Gamma}(\rho_{0})\) and \(\boldsymbol{K}(g,\rho_{0})\) on
the two subspaces of the orthogonal complement of \(\boldsymbol{1}\)
which are invariant under the permutations of the variables, of
dimensions \(p-1\) and \(p(p-3)/2\). Then the Pitman efficiency of the
corrected Rao's \(\beta\)-score test with respect to the test based on
Kendall's correlations in the direction \(\boldsymbol{\delta}\) lies
between \[
\mathrm{ARE}_{i}(\beta,g,\rho_{0})=\frac{\kappa_{i}(g,\rho_{0})}{c^{2}(\rho_{0})\,\gamma_{i}(\rho_{0})\,\sigma_{1}(\beta,g)},\qquad i=1,2,
\] and equals \(\mathrm{ARE}_{i}\) when \(\boldsymbol{\delta}\) lies in
the \(i\)-th subspace. If a symmetric matrix invariant under the
permutations has diagonal elements \(a\), elements \(b\) for pairs with
a common index and \(c\) for disjoint pairs, its two eigenvalues are
\(a+(p-4)b-(p-3)c\) and \(a-2b+c\). For \(\rho_{0}=0\) the two values
coincide, and under normality
\(\mathrm{ARE}=\pi^{2}/\{9\,\sigma_{1}(\beta,\phi)\}\). For \(p=3\)
there is a single subspace and a single value.

\end{proposition}

Under normality the classical asymptotic covariances of the sample
correlations give, for \(\boldsymbol{\Gamma}(\rho_{0})\),
\(a=(1-\rho_{0}^{2})^{2}\),
\(b=\frac{1}{2}\rho_{0}(1-\rho_{0})^{2}(2+3\rho_{0})\) and
\(c=2\rho_{0}^{2}(1-\rho_{0})^{2}\), so that \[
\gamma_{1}(\rho_{0})=(1-\rho_{0})^{2}\left\{1+(p-2)\rho_{0}\left(1-\frac{\rho_{0}}{2}\right)\right\},\qquad\gamma_{2}(\rho_{0})=(1-\rho_{0})^{2},
\] the eigenvalue on \(\boldsymbol{1}\) being
\((1-\rho_{0})^{2}\{1+(p-1)\rho_{0}\}^{2}\), and
\(\mathrm{ARE}_{i}(\beta,g,\rho_{0})=\pi^{2}(1-\rho_{0}^{2})\kappa_{i}(g,\rho_{0})/\{4\gamma_{i}(\rho_{0})\sigma_{1}(\beta,g)\}\),
\(i=1,2\).

The elements of \(\boldsymbol{K}(g,\rho_{0})\) are
\(4\operatorname{Cov}\{h_{jk}(\boldsymbol{X}),h_{lm}(\boldsymbol{X})\}\),
with
\(h_{jk}(\boldsymbol{x})=4F_{jk}(x_{j},x_{k})-2F_{j}(x_{j})-2F_{k}(x_{k})+1\)
and \(F\) the bivariate and univariate distribution functions; under
normality the variance is
\(4\{1/9-(4/\pi^{2})\arcsin^{2}(\rho_{0}/2)\}\). Table~\ref{S-tbl-are}
gives the two efficiencies for \(p=4\).

\begin{longtable}[]{@{}
  >{\raggedright\arraybackslash}p{(\linewidth - 10\tabcolsep) * \real{0.1379}}
  >{\centering\arraybackslash}p{(\linewidth - 10\tabcolsep) * \real{0.1724}}
  >{\centering\arraybackslash}p{(\linewidth - 10\tabcolsep) * \real{0.1724}}
  >{\centering\arraybackslash}p{(\linewidth - 10\tabcolsep) * \real{0.1724}}
  >{\centering\arraybackslash}p{(\linewidth - 10\tabcolsep) * \real{0.1724}}
  >{\centering\arraybackslash}p{(\linewidth - 10\tabcolsep) * \real{0.1724}}@{}}
\caption{Pitman efficiencies \(\mathrm{ARE}_{1}\), \(\mathrm{ARE}_{2}\)
of the corrected Rao's \(\beta\)-score test with respect to the test
based on Kendall's correlations, for equicorrelation with \(p=4\). The
column \(\beta=0\) corresponds to the normal theory test with the
kurtosis correction.}\label{S-tbl-are}\tabularnewline
\toprule\noalign{}
\begin{minipage}[b]{\linewidth}\raggedright
\(g\)
\end{minipage} & \begin{minipage}[b]{\linewidth}\centering
\(\rho_{0}\)
\end{minipage} & \begin{minipage}[b]{\linewidth}\centering
\(\beta=0\)
\end{minipage} & \begin{minipage}[b]{\linewidth}\centering
\(\beta=0.1\)
\end{minipage} & \begin{minipage}[b]{\linewidth}\centering
\(\beta=0.3\)
\end{minipage} & \begin{minipage}[b]{\linewidth}\centering
\(\beta=0.5\)
\end{minipage} \\
\midrule\noalign{}
\endfirsthead
\toprule\noalign{}
\begin{minipage}[b]{\linewidth}\raggedright
\(g\)
\end{minipage} & \begin{minipage}[b]{\linewidth}\centering
\(\rho_{0}\)
\end{minipage} & \begin{minipage}[b]{\linewidth}\centering
\(\beta=0\)
\end{minipage} & \begin{minipage}[b]{\linewidth}\centering
\(\beta=0.1\)
\end{minipage} & \begin{minipage}[b]{\linewidth}\centering
\(\beta=0.3\)
\end{minipage} & \begin{minipage}[b]{\linewidth}\centering
\(\beta=0.5\)
\end{minipage} \\
\midrule\noalign{}
\endhead
\bottomrule\noalign{}
\endlastfoot
normal & 0 & 1.10 & 1.06 & 0.88 & 0.68 \\
normal & 0.3 & 1.12, 1.13 & 1.08, 1.10 & 0.90, 0.91 & 0.70, 0.71 \\
normal & 0.6 & 1.15, 1.17 & 1.12, 1.13 & 0.93, 0.94 & 0.72, 0.73 \\
\(t_{5}\) & 0 & 0.43 & 1.02 & 0.88 & 0.68 \\
\(t_{5}\) & 0.3 & 0.45, 0.46 & 1.05, 1.09 & 0.91, 0.94 & 0.70, 0.72 \\
\(t_{5}\) & 0.6 & 0.48, 0.49 & 1.13, 1.16 & 0.98, 1.01 & 0.75, 0.77 \\
\end{longtable}

For \(\beta=0.1\) the gain with respect to the rank test depends on the
dimension. For \(\rho_{0}=0\) the efficiency, which is then a single
number, is \(1.07\), \(1.06\), \(1.05\), \(1.04\), \(1.03\) and \(0.99\)
under normality for \(p=3,4,6,8,12\) and \(20\); under the multivariate
\(t\) with \(5\) degrees of freedom it is \(0.99\), \(1.02\), \(1.05\),
\(1.07\), \(1.08\) and \(1.00\), and with \(3\) degrees of freedom
\(0.95\), \(1.00\), \(1.06\), \(1.09\), \(1.09\) and \(0.98\). The
efficiency of the rank test at \(\rho_{0}=0\) does not depend on \(p\),
because it only involves bivariate marginal distributions, whereas
\(\sigma_{1}(\beta,\phi)\) increases with \(p\) for \(\beta>0\). With
respect to the normal theory test with the kurtosis correction, the
efficiency of \(\beta=0.1\) under the \(t\) distribution with \(5\)
degrees of freedom is between \(2.3\) and \(2.5\) for these dimensions.

\subsection*{\texorpdfstring{Proof of Proposition
\ref{S-prp-kendall}}{Proof of Proposition }}\label{S-proof-of-proposition--prp-kendall}
\addcontentsline{toc}{subsection}{Proof of Proposition
\ref{S-prp-kendall}}

The eigenstructure is that of Proposition 4.1 of Perreault, Nešlehová
and Duchesne (2023); it is also the decomposition of the Johnson scheme
\(J(p,2)\), whose invariant subspaces are spanned by \(\boldsymbol{1}\),
by the vectors \((a_{j}+a_{k})_{j<k}\) with \(\sum_{j}a_{j}=0\), and by
the orthogonal complement of both, and the eigenvalues follow from those
of the adjacency matrices of the scheme. Under equicorrelation and
ellipticity, \(\boldsymbol{\Gamma}(\rho_{0})\) and
\(\boldsymbol{K}(g,\rho_{0})\) commute with the representation, and the
derivative of \(\tau_{jk}\) with respect to \(\rho_{jk}\) is the same
for all pairs. The noncentrality parameters of the two tests, restricted
to the \(i\)-th subspace, are therefore
\(\boldsymbol{\delta}_{i}^{\top}\boldsymbol{\delta}_{i}/\{\gamma_{i}(\rho_0)\sigma_{1}(\beta,g)\}\)
and
\(c^{2}(\rho_0)\boldsymbol{\delta}_{i}^{\top}\boldsymbol{\delta}_{i}/\kappa_{i}(g,\rho_0)\),
and since both tests have the same degrees of freedom the efficiency is
their ratio. For a general \(\boldsymbol{\delta}\) the ratio of the two
sums lies between the ratios on each subspace. For \(\rho_{0}=0\),
\(\boldsymbol{K}(g,0)\) is a multiple of the identity by the symmetry of
the signs, and under normality the variance of \(\sqrt{n}\) times
Kendall's correlation is \(4/9\), which gives
\(\pi^{2}/\{9\sigma_{1}(\beta,\phi)\}\).

\section{Size against the distance of the
contamination}\label{S-sec-sizedist}

\begin{figure}[!htb]

\centering{

\includegraphics[width=0.75\linewidth,height=\textheight,keepaspectratio]{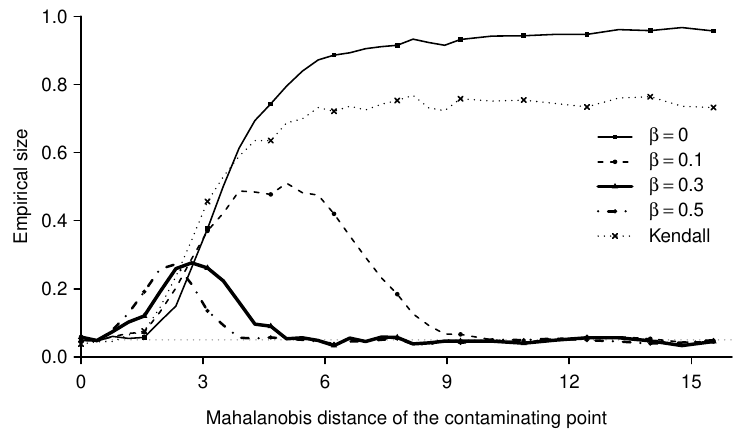}

}

\caption{\label{S-fig-sizedist}Empirical size under contamination, that
is, rejection probability when the uncontaminated distribution satisfies
the null hypothesis, of the corrected tests with \(\beta=0\), \(0.1\),
\(0.3\) and \(0.5\) and of the test based on Kendall's rank
correlations, for equicorrelation with \(n=100\), \(p=5\) and
\(\rho_{0}=0.5\), when a fraction \(0.05\) of the observations is
replaced by the point \(a(1,-1,1,-1,1)^{\top}\) plus a normal
perturbation with standard deviation \(0.1\), as a function of the
Mahalanobis distance of the point, \(d\simeq3.1a\); \(1000\) replicates.
The dotted line is the nominal level \(0.05\).}

\end{figure}

Figure~\ref{S-fig-sizedist} completes Section 5.3 of the
paper. It gives the empirical size of the corrected tests with
\(\beta=0\), \(0.1\) and \(0.3\) and of the test based on Kendall's rank
correlations, with the design of Table 3 and
\(\delta=0\), and of the corrected test with \(\beta=0.5\), which is not
considered in that table and is added to show the effect of a larger
\(\beta\), as a function of the Mahalanobis distance \(d\) of the
contaminating point \(a(1,-1,1,-1,1)^{\top}\) under the model,
\(d^{2}=a^{2}\boldsymbol{v}^{\top}\boldsymbol{R}^{-1}(\rho_{0})\boldsymbol{v}\)
with \(\boldsymbol{v}=(1,-1,1,-1,1)^{\top}\), so that \(d\simeq3.1a\),
for \(a\) from \(0\) to \(5\). The values for \(a=4\) and \(a=2\), that
is, \(d\simeq12.4\) and \(d\simeq6.2\), are those of Table
3. The null hypothesis holds for the uncontaminated
distribution at every value of \(d\), so the figure is not a power
function: it shows how far the contamination, as it moves away from the
centre, takes each test from its nominal level, and the power under the
same contamination is the one of Table 3 with
\(\delta>0\).

Without contamination, \(d=0\), the five sizes are between \(0.038\) and
\(0.061\). The normal theory test and the rank test break down from
\(d\simeq2.3\) and do not recover: from \(d\simeq6.2\) onwards their
sizes are between \(0.89\) and \(0.97\) and between \(0.72\) and
\(0.77\). The tests with \(\beta>0\) break down at intermediate
distances and recover afterwards. With \(\beta=0.1\) the size is about
\(0.5\) for \(d\) between \(3.9\) and \(5.8\) and returns to the nominal
level from \(d\simeq10.1\); with \(\beta=0.3\) the largest size is
\(0.28\), at \(d\simeq2.7\), the size is above \(0.25\) for \(d\)
between \(2.3\) and \(3.1\), and it is \(0.053\) at \(d\simeq5.0\); with
\(\beta=0.5\) the largest size is \(0.27\), at \(d\simeq2.3\), and the
size is \(0.056\) at \(d\simeq3.9\). These features agree with an
approximation of first order in the proportion of contaminating
observations. Under the normal model, by (\ref{S-eq-projscore}) and
(\ref{S-eq-uPsi}), replacing that proportion of the observations by a
point \(\boldsymbol{x}_{0}\) at Mahalanobis distance \(d\) changes the
expectation of
\(\sqrt{n}\,\boldsymbol{U}_{\beta,n,2}(\widetilde{\boldsymbol{\eta}}_{\beta})\),
to first order, by that proportion times
\(\sqrt{n}\,k_{\beta}(\phi)\boldsymbol{T}^{\top}(\boldsymbol{I}-\boldsymbol{A}\boldsymbol{N}\boldsymbol{A}_{11}^{-1}\boldsymbol{N}^{\top})\boldsymbol{A}\boldsymbol{h}(\boldsymbol{\Psi}_{\beta}(\boldsymbol{x}_{0}))\).
The term of \(\boldsymbol{\Psi}_{\beta}(\boldsymbol{x}_{0})\) in
\(\boldsymbol{R}_{0}\) does not contribute, by the first equality of
(\ref{S-eq-perp}), and the other one is \(e^{-\beta d^{2}/2}d^{2}\) times
a matrix which only depends on the direction of the point. With the
variance-covariance matrix \(\boldsymbol{C}_{\phi}\) of
Section~\ref{S-sec-prooftau}, the noncentrality parameter produced by the
contamination is then approximately proportional to \[
nd^{4}e^{-\beta d^{2}}(1+2\beta)^{\frac{p}{2}+2},
\] with a constant which depends neither on \(\beta\) nor on \(d\). For
\(\beta>0\) its maximum in \(d\) is at \(d=(2/\beta)^{1/2}\), that is,
\(4.5\) for \(\beta=0.1\), \(2.6\) for \(\beta=0.3\) and \(2\) for
\(\beta=0.5\), where the largest sizes are observed, and the three
maxima are in the ratios \(2.5\), \(1\) and \(1\), in agreement with the
largest sizes, about \(0.5\), \(0.28\) and \(0.27\). For \(p=5\) the
expression is larger for \(\beta=0.3\) than for \(\beta=0\) when
\(d<2.7\), and for \(\beta=0.5\) when \(d<2.5\), and for very close
contamination the tests with the larger values of \(\beta\) are indeed
the most affected, with sizes \(0.120\) and \(0.259\) for \(\beta=0.3\)
and \(0.191\) and \(0.272\) for \(\beta=0.5\) at \(d\simeq1.6\) and
\(2.3\), against \(0.057\) and \(0.149\) for \(\beta=0\). The reason is
that, at a point near the centre, the weight multiplies the off-diagonal
elements of the estimating function by a factor close to one, whereas
their variance under the model is multiplied by
\((1+2\beta)^{-(\frac{p}{2}+2)}\), which is smaller. The approximation
does not take into account the effect of the contamination on
\(\widehat{\tau}\) nor its effects of higher order, so it describes the
position and the order of the largest sizes, and not the distances from
which the nominal level is recovered. A value of \(\beta\) which removes
distant contamination at a small cost in efficiency thus leaves a range
of intermediate distances where the size is not controlled; as \(\beta\)
grows this range shrinks and moves towards the centre, but the largest
size does not decrease from \(\beta=0.3\) to \(\beta=0.5\).

\section{Detailed proofs}\label{S-sec-proofs}

This section gives detailed versions of the proofs of the Appendix of
the paper, and of the statements made in its Sections
3 and 4 without proof. The
guiding idea is the following. With the notation of Martín and Almaraz
(2026), under normality the matrices
\(\boldsymbol{J}_{\beta}(\mathrm{vech}(\boldsymbol{\Sigma}))\) and
\(\boldsymbol{K}_{\beta}(\mathrm{vech}(\boldsymbol{\Sigma}))\) are of
the form
\(\alpha_{1}\boldsymbol{A}+\alpha_{2}\boldsymbol{A}\boldsymbol{s}\boldsymbol{s}^{\top}\boldsymbol{A}\),
and their results on the Rao's \(\beta\)-score test-statistics are
proved for matrices of this form with arbitrary scalars. At an
elliptical distribution the two matrices keep this form and only the
scalars change. Since \(\boldsymbol{s}\) belongs to the column space of
the Jacobian matrix of the nuisance parameters, the term in
\(\boldsymbol{A}\boldsymbol{s}\boldsymbol{s}^{\top}\boldsymbol{A}\)
never enters the test-statistic, so only the two scalars which multiply
\(\boldsymbol{A}\) matter, \(a_{K}\) for the size and
\(a_{K}/a_{J}^{2}\) for the power.

\subsection{Setting and notation}\label{S-sec-setting}

We use the notation of the Appendix of the paper, which is the one of
Martín and Almaraz (2026). The parameter is
\(\boldsymbol{\theta}=(\boldsymbol{\mu}^{\top},\mathrm{vech}^{\top}(\boldsymbol{\Sigma}))^{\top}\),
\(\boldsymbol{G}_{p}\) is the duplication matrix and
\(\boldsymbol{G}_{p}^{+}=(\boldsymbol{G}_{p}^{\top}\boldsymbol{G}_{p})^{-1}\boldsymbol{G}_{p}^{\top}\).
The functional is
\(\boldsymbol{\theta}_{\beta}(g)=(\boldsymbol{\mu}_{0}^{\top},\mathrm{vech}^{\top}(\boldsymbol{\Sigma}_{\beta}(g)))^{\top}\),
with
\(\boldsymbol{\Sigma}_{\beta}(g)=c_{\beta}(g)\boldsymbol{\Sigma}_{0}=\boldsymbol{\Lambda}_{\beta}^{1/2}(g)\boldsymbol{R}_{0}\boldsymbol{\Lambda}_{\beta}^{1/2}(g)\)
and
\(\boldsymbol{\Lambda}_{\beta}(g)=c_{\beta}(g)\boldsymbol{\Lambda}_{0}\),
and all the matrices are evaluated at it, \[
\begin{gathered}\boldsymbol{A}=\boldsymbol{G}_{p}^{\top}\left(\boldsymbol{\Sigma}_{\beta}^{-1}(g)\otimes\boldsymbol{\Sigma}_{\beta}^{-1}(g)\right)\boldsymbol{G}_{p},\qquad\boldsymbol{s}=\mathrm{vech}(\boldsymbol{\Sigma}_{\beta}(g)),\\ k_{\beta}(g)=\frac{1}{2(2\pi)^{\frac{\beta p}{2}}\det{}^{\frac{\beta}{2}}(\boldsymbol{\Sigma}_{\beta}(g))},\qquad\boldsymbol{h}(\boldsymbol{M})=\mathrm{vech}\left(\boldsymbol{\Lambda}_{\beta}^{1/2}(g)\boldsymbol{M}\boldsymbol{\Lambda}_{\beta}^{1/2}(g)\right),\end{gathered}
\] for a symmetric matrix \(\boldsymbol{M}\) of order \(p\). Since
\(\boldsymbol{G}_{p}\mathrm{vech}(\boldsymbol{H})=\mathrm{vec}(\boldsymbol{H})\)
for a symmetric matrix \(\boldsymbol{H}\), and
\(\boldsymbol{\Lambda}_{\beta}^{1/2}(g)\boldsymbol{\Sigma}_{\beta}^{-1}(g)\boldsymbol{\Lambda}_{\beta}^{1/2}(g)=\boldsymbol{R}_{0}^{-1}\),
\begin{equation}\protect\phantomsection\label{S-eq-hAh}{
\boldsymbol{h}^{\top}(\boldsymbol{M}_{1})\boldsymbol{A}\boldsymbol{h}(\boldsymbol{M}_{2})=\operatorname{tr}\left(\boldsymbol{R}_{0}^{-1}\boldsymbol{M}_{1}\boldsymbol{R}_{0}^{-1}\boldsymbol{M}_{2}\right),
}\end{equation} and, since
\(\boldsymbol{h}(\boldsymbol{R}_{0})=\boldsymbol{s}\),
\(\boldsymbol{h}^{\top}(\boldsymbol{M})\boldsymbol{A}\boldsymbol{s}=\operatorname{tr}(\boldsymbol{R}_{0}^{-1}\boldsymbol{M})\)
and \(\boldsymbol{s}^{\top}\boldsymbol{A}\boldsymbol{s}=p\). The
\(\beta\)-score function is
\(\boldsymbol{U}_{\beta,n}(\boldsymbol{\theta})=\frac{1}{n}\sum_{h=1}^{n}\boldsymbol{u}_{\beta}(\boldsymbol{X}_{h},\boldsymbol{\theta})\),
and at \(\boldsymbol{\theta}_{\beta}(g)\) its components are, by the
expression of the \(\beta\)-score function of Martín and Almaraz (2026,
Section 2.2), \begin{equation}\protect\phantomsection\label{S-eq-uPsi}{
\begin{gathered}\boldsymbol{u}_{\beta}(\boldsymbol{x},\boldsymbol{\mu}_{0})=2k_{\beta}(g)w_{\beta}(\boldsymbol{x})\boldsymbol{\Sigma}_{\beta}^{-1}(g)(\boldsymbol{x}-\boldsymbol{\mu}_{0}),\qquad\boldsymbol{u}_{\beta}(\boldsymbol{x},\mathrm{vech}(\boldsymbol{\Sigma}_{\beta}(g)))=k_{\beta}(g)\boldsymbol{A}\boldsymbol{h}(\boldsymbol{\Psi}_{\beta}(\boldsymbol{x})),\\ \boldsymbol{\Psi}_{\beta}(\boldsymbol{x})=w_{\beta}(\boldsymbol{x})\boldsymbol{z}(\boldsymbol{x})\boldsymbol{z}^{\top}(\boldsymbol{x})-\left(w_{\beta}(\boldsymbol{x})-\beta(\beta+1)^{-(\frac{p}{2}+1)}\right)\boldsymbol{R}_{0},\end{gathered}
}\end{equation} with
\(\boldsymbol{z}(\boldsymbol{x})=\boldsymbol{\Lambda}_{\beta}^{-1/2}(g)(\boldsymbol{x}-\boldsymbol{\mu}_{0})\)
and
\(w_{\beta}(\boldsymbol{x})=\exp\{-\frac{\beta}{2}\boldsymbol{z}^{\top}(\boldsymbol{x})\boldsymbol{R}_{0}^{-1}\boldsymbol{z}(\boldsymbol{x})\}\).
The matrices \(\boldsymbol{J}_{\beta,g}(\boldsymbol{\theta})\) and
\(\boldsymbol{K}_{\beta,g}(\boldsymbol{\theta})\) are minus the
expectation of the matrix of derivatives of
\(\boldsymbol{u}_{\beta}(\boldsymbol{X},\boldsymbol{\theta})\) with
respect to \(\boldsymbol{\theta}\) and the variance-covariance matrix of
\(\boldsymbol{u}_{\beta}(\boldsymbol{X},\boldsymbol{\theta})\), at the
elliptical distribution and at
\(\boldsymbol{\theta}=\boldsymbol{\theta}_{\beta}(g)\).

The vector
\(\boldsymbol{Y}=\boldsymbol{\Sigma}_{\beta}^{-1/2}(g)(\boldsymbol{X}-\boldsymbol{\mu}_{0})\),
with the symmetric square root, is spherical,
\(t=\boldsymbol{Y}^{\top}\boldsymbol{Y}\) is the variable of
(3), \(w_{\beta}(\boldsymbol{X})=w(t)\), and the
moments \(A_{k}\), \(k=0,1,2\), and \(B\) are those of
(3). We also write
\(B_{k}=\mathrm{E}[w^{2}(t)t^{k}]\), \(k=0,1\), and
\(\zeta_{\beta}=\beta(\beta+1)^{-(\frac{p}{2}+1)}\), so that
(4) is \(A_{1}/p=A_{0}-\zeta_{\beta}\). For a
symmetric matrix \(\boldsymbol{M}\) of order \(p\) let \[
\boldsymbol{H}(\boldsymbol{M})=\boldsymbol{\Sigma}_{\beta}^{-1/2}(g)\boldsymbol{\Lambda}_{\beta}^{1/2}(g)\boldsymbol{M}\boldsymbol{\Lambda}_{\beta}^{1/2}(g)\boldsymbol{\Sigma}_{\beta}^{-1/2}(g),
\] which is symmetric, with
\(\operatorname{tr}\{\boldsymbol{H}(\boldsymbol{M}_{1})\boldsymbol{H}(\boldsymbol{M}_{2})\}=\boldsymbol{h}^{\top}(\boldsymbol{M}_{1})\boldsymbol{A}\boldsymbol{h}(\boldsymbol{M}_{2})\)
and
\(\operatorname{tr}\{\boldsymbol{H}(\boldsymbol{M})\}=\boldsymbol{h}^{\top}(\boldsymbol{M})\boldsymbol{A}\boldsymbol{s}\)
by (\ref{S-eq-hAh}). Since \[
\boldsymbol{\Lambda}_{\beta}^{1/2}(g)\boldsymbol{\Psi}_{\beta}(\boldsymbol{X})\boldsymbol{\Lambda}_{\beta}^{1/2}(g)=\boldsymbol{\Sigma}_{\beta}^{1/2}(g)\left\{w(t)\boldsymbol{Y}\boldsymbol{Y}^{\top}-(w(t)-\zeta_{\beta})\boldsymbol{I}_{p}\right\}\boldsymbol{\Sigma}_{\beta}^{1/2}(g),
\] we have \begin{equation}\protect\phantomsection\label{S-eq-hPsi}{
\boldsymbol{h}^{\top}(\boldsymbol{M})\boldsymbol{A}\boldsymbol{h}(\boldsymbol{\Psi}_{\beta}(\boldsymbol{X}))=w(t)\boldsymbol{Y}^{\top}\boldsymbol{H}(\boldsymbol{M})\boldsymbol{Y}-\left(w(t)-\zeta_{\beta}\right)\operatorname{tr}\{\boldsymbol{H}(\boldsymbol{M})\}.
}\end{equation}

For the tests, \(\boldsymbol{\eta}\) is the parameter formed by
\(\boldsymbol{\mu}\), the variances and the correlation coefficients,
\(\boldsymbol{\eta}_{(1)}\) is the vector of nuisance parameters, formed
by \(\boldsymbol{\mu}\), the variances and, for the equicorrelation with
an unknown common coefficient, this coefficient, and the subscripts
\(1\) and \(2\) in the blocks of
\(\boldsymbol{J}_{\beta,g}(\boldsymbol{\eta})\),
\(\boldsymbol{K}_{\beta,g}(\boldsymbol{\eta})\) and
\(\boldsymbol{U}_{\beta,n}(\boldsymbol{\eta})\) refer to
\(\boldsymbol{\eta}_{(1)}\) and to the correlation parameters whose
value is fixed by the null hypothesis. The matrices \(\boldsymbol{N}\)
and \(\boldsymbol{T}\) are the Jacobian matrices of
\(\mathrm{vech}(\boldsymbol{\Sigma})\) with respect to the components of
\(\boldsymbol{\eta}_{(1)}\) other than \(\boldsymbol{\mu}\) and to the
remaining correlation parameters, so that the components of the
\(\beta\)-score function for \(\boldsymbol{\eta}\) other than those of
\(\boldsymbol{\mu}\) are
\(\boldsymbol{N}^{\top}\boldsymbol{U}_{\beta,n}(\mathrm{vech}(\boldsymbol{\Sigma}))\)
and
\(\boldsymbol{U}_{\beta,n,2}(\boldsymbol{\eta})=\boldsymbol{T}^{\top}\boldsymbol{U}_{\beta,n}(\mathrm{vech}(\boldsymbol{\Sigma}))\).
Let
\(\boldsymbol{A}_{11}=\boldsymbol{N}^{\top}\boldsymbol{A}\boldsymbol{N}\),
\(\boldsymbol{A}_{21}=\boldsymbol{T}^{\top}\boldsymbol{A}\boldsymbol{N}\),
\(\boldsymbol{A}_{12}=\boldsymbol{A}_{21}^{\top}\) and
\(\boldsymbol{A}_{\perp}=\boldsymbol{A}-\boldsymbol{A}\boldsymbol{N}\boldsymbol{A}_{11}^{-1}\boldsymbol{N}^{\top}\boldsymbol{A}\).
Three facts of Martín and Almaraz (2026) are used. Since
\(\sigma_{ij}=\rho_{ij}\sigma_{i}\sigma_{j}\) is homogeneous of degree
one in the variances, \(\boldsymbol{s}=\boldsymbol{N}\boldsymbol{c}\),
with \(\boldsymbol{c}\) the vector formed by the variances and zeros in
the remaining components. By their lemma on the short form of the
test-statistic (Section 2.3), \(\widetilde{R}_{\beta,n}\) is the
quadratic form of
\(\sqrt{n}\,\boldsymbol{U}_{\beta,n,2}(\widetilde{\boldsymbol{\eta}}_{\beta})\)
in the inverse of
\(\boldsymbol{K}_{\beta,22}(\boldsymbol{\eta})-\boldsymbol{K}_{\beta,21}(\boldsymbol{\eta})\boldsymbol{K}_{\beta,11}^{-1}(\boldsymbol{\eta})\boldsymbol{K}_{\beta,12}(\boldsymbol{\eta})\)
evaluated at the restricted estimator
\(\widetilde{\boldsymbol{\eta}}_{\beta}\), with the normal theory matrix
\(\boldsymbol{K}_{\beta}(\boldsymbol{\eta})\). By the auxiliary lemma of
their Appendix, for a symmetric matrix \(\boldsymbol{\Delta}\) and its
adjusted matrix \(\boldsymbol{\Delta}^{\ast}\),
\begin{equation}\protect\phantomsection\label{S-eq-adjusted}{
\boldsymbol{h}^{\top}(\boldsymbol{\Delta})\boldsymbol{A}_{\perp}\boldsymbol{T}(\boldsymbol{T}^{\top}\boldsymbol{A}_{\perp}\boldsymbol{T})^{-1}\boldsymbol{T}^{\top}\boldsymbol{A}_{\perp}\boldsymbol{h}(\boldsymbol{\Delta})=\boldsymbol{h}^{\top}(\boldsymbol{\Delta})\boldsymbol{A}_{\perp}\boldsymbol{h}(\boldsymbol{\Delta})=\operatorname{tr}\left(\left(\boldsymbol{R}_{0}^{-1}\boldsymbol{\Delta}^{\ast}\right)^{2}\right).
}\end{equation} These facts are stated there at the true value of the
parameter under normality, and their proofs only use the relations
above, which hold at \(\boldsymbol{\theta}_{\beta}(g)\) because the
correlation matrix of \(\boldsymbol{\Sigma}_{\beta}(g)\) is
\(\boldsymbol{R}_{0}\).

\subsection{Two lemmas}\label{S-sec-lemmas}

\begin{lemma}[]\protect\hypertarget{S-lem-sphere}{}\label{S-lem-sphere}

Let \(\boldsymbol{Y}\) be spherical with a density and
\(t=\boldsymbol{Y}^{\top}\boldsymbol{Y}\). For symmetric matrices
\(\boldsymbol{H}_{1}\) and \(\boldsymbol{H}_{2}\) of order \(p\) and
every function \(f\) for which the expectations are finite, \[
\begin{aligned}\mathrm{E}\left[f(t)\boldsymbol{Y}\boldsymbol{Y}^{\top}\right]&=\frac{\mathrm{E}[f(t)t]}{p}\boldsymbol{I}_{p},\\ \mathrm{E}\left[f(t)\boldsymbol{Y}^{\top}\boldsymbol{H}_{1}\boldsymbol{Y}\,\boldsymbol{Y}^{\top}\boldsymbol{H}_{2}\boldsymbol{Y}\right]&=\frac{\mathrm{E}[f(t)t^{2}]}{p(p+2)}\left\{2\operatorname{tr}(\boldsymbol{H}_{1}\boldsymbol{H}_{2})+\operatorname{tr}(\boldsymbol{H}_{1})\operatorname{tr}(\boldsymbol{H}_{2})\right\},\end{aligned}
\] and the expectation of \(f(t)\) times a product of an odd number of
components of \(\boldsymbol{Y}\) is zero. In particular, for
\(i\neq j\),
\(\mathrm{E}[f(t)Y_{i}^{2}Y_{j}^{2}]=\mathrm{E}[f(t)t^{2}]/\{p(p+2)\}\)
and \(\mathrm{E}[f(t)Y_{i}^{4}]=3\mathrm{E}[f(t)t^{2}]/\{p(p+2)\}\).

\end{lemma}

Proof. Since the distribution has a density, \(t>0\) with probability
one, and \(\boldsymbol{Y}/\sqrt{t}\) is uniform on the unit sphere and
independent of \(t\). Let \(\boldsymbol{Y}_{\phi}\) have the standard
normal distribution in \(\mathbb{R}^{p}\). Then
\(\boldsymbol{Y}_{\phi}/\sqrt{\boldsymbol{Y}_{\phi}^{\top}\boldsymbol{Y}_{\phi}}\)
is uniform on the unit sphere and independent of
\(\boldsymbol{Y}_{\phi}^{\top}\boldsymbol{Y}_{\phi}\sim\chi_{p}^{2}\),
with \(\mathrm{E}[\chi_{p}^{2}]=p\) and
\(\mathrm{E}[(\chi_{p}^{2})^{2}]=p(p+2)\). Taking expectations of
\(Y_{\phi,1}^{2}\), \(Y_{\phi,1}^{4}\) and
\(Y_{\phi,1}^{2}Y_{\phi,2}^{2}\), the moments of the uniform
distribution on the unit sphere of the square of a coordinate, of its
fourth power and of the product of the squares of two coordinates are
\(1/p\), \(3/\{p(p+2)\}\) and \(1/\{p(p+2)\}\), and the moments which
are odd in some coordinate are zero, because the distribution is
invariant under the change of sign of one coordinate. Hence
\(\mathrm{E}[f(t)Y_{i}Y_{j}Y_{k}Y_{l}]=\mathrm{E}[f(t)t^{2}](\delta_{ij}\delta_{kl}+\delta_{ik}\delta_{jl}+\delta_{il}\delta_{jk})/\{p(p+2)\}\),
with \(\delta_{ij}\) equal to one if \(i=j\) and to zero otherwise, and
the second expression follows by multiplying by the elements of
\(\boldsymbol{H}_{1}\) and \(\boldsymbol{H}_{2}\) and adding. The first
one is obtained in the same way.

\begin{lemma}[]\protect\hypertarget{S-lem-structure}{}\label{S-lem-structure}

The matrices \(\boldsymbol{J}_{\beta,g}(\boldsymbol{\theta})\) and
\(\boldsymbol{K}_{\beta,g}(\boldsymbol{\theta})\) are block diagonal
with respect to \(\boldsymbol{\mu}\) and
\(\mathrm{vech}(\boldsymbol{\Sigma})\), with
\begin{equation}\protect\phantomsection\label{S-eq-JK}{
\begin{aligned}\boldsymbol{J}_{\beta,g}(\boldsymbol{\mu})&=2k_{\beta}(g)\lambda_{\mathrm{loc}}(\beta,g)\boldsymbol{\Sigma}_{\beta}^{-1}(g),\\ \boldsymbol{J}_{\beta,g}(\mathrm{vech}(\boldsymbol{\Sigma}))&=k_{\beta}(g)\left\{a_{J}(\beta,g)\boldsymbol{A}+b_{J}(\beta,g)\boldsymbol{A}\boldsymbol{s}\boldsymbol{s}^{\top}\boldsymbol{A}\right\},\\ \boldsymbol{K}_{\beta,g}(\mathrm{vech}(\boldsymbol{\Sigma}))&=k_{\beta}^{2}(g)\left\{2a_{K}(\beta,g)\boldsymbol{A}+b_{K}(\beta,g)\boldsymbol{A}\boldsymbol{s}\boldsymbol{s}^{\top}\boldsymbol{A}\right\},\end{aligned}
}\end{equation} where \(a_{K}\) and \(a_{J}\) are those of
(5), \(\lambda_{\mathrm{loc}}\) and
\(\lambda_{\mathrm{sc}}\) are those of (6), and \[
\begin{aligned}b_{J}(\beta,g)&=\frac{\beta\{(p+2)A_{1}-A_{2}\}}{2p(p+2)}=\frac{\lambda_{\mathrm{sc}}(\beta,g)-a_{J}(\beta,g)}{p},\\ b_{K}(\beta,g)&=a_{K}(\beta,g)-\frac{2(B_{1}-\zeta_{\beta}A_{1})}{p}+B_{0}-2\zeta_{\beta}A_{0}+\zeta_{\beta}^{2}.\end{aligned}
\] This is Lemma 10 of the paper. Under normality,
\(2k_{\beta}(\phi)\lambda_{\mathrm{loc}}(\beta,\phi)\),
\(k_{\beta}(\phi)a_{J}(\beta,\phi)\),
\(k_{\beta}(\phi)b_{J}(\beta,\phi)\), \(2a_{K}(\beta,\phi)\) and
\(b_{K}(\beta,\phi)\) are the constants of the matrices
\(\boldsymbol{J}_{\beta}(\boldsymbol{\theta})\) and
\(\boldsymbol{K}_{\beta}(\boldsymbol{\theta})\) of Martín and Almaraz
(2026, Section 2.2), the last two being \(\kappa_{1}(p,\beta)\) and
\(\kappa_{2}(p,\beta)\).

\end{lemma}

Proof. The component of \(\boldsymbol{\mu}\) in (\ref{S-eq-uPsi}) is an
odd function of \(\boldsymbol{x}-\boldsymbol{\mu}_{0}\) and the one of
\(\mathrm{vech}(\boldsymbol{\Sigma})\) is even, and
\(\boldsymbol{X}-\boldsymbol{\mu}_{0}\) and
\(\boldsymbol{\mu}_{0}-\boldsymbol{X}\) have the same distribution, so
the two components are uncorrelated. The same holds at
\((\boldsymbol{\mu}_{0},\boldsymbol{\Sigma})\) for every
\(\boldsymbol{\Sigma}\), so the expectation of the component of
\(\boldsymbol{\mu}\) is zero for every \(\boldsymbol{\Sigma}\) and its
derivative with respect to \(\mathrm{vech}(\boldsymbol{\Sigma})\) is
zero; and the expectation of the component of
\(\mathrm{vech}(\boldsymbol{\Sigma})\) at
\((\boldsymbol{\mu},\boldsymbol{\Sigma}_{\beta}(g))\) is an even
function of \(\boldsymbol{\mu}-\boldsymbol{\mu}_{0}\), so its derivative
with respect to \(\boldsymbol{\mu}\) at \(\boldsymbol{\mu}_{0}\) is
zero. This gives the block diagonal form.

For the block of \(\boldsymbol{\mu}\), the matrix of derivatives of
\(w_{\beta}(\boldsymbol{x})(\boldsymbol{x}-\boldsymbol{\mu})\) with
respect to \(\boldsymbol{\mu}\), with the weight evaluated at
\(\boldsymbol{\mu}\), is at \(\boldsymbol{\mu}_{0}\) equal to
\(\beta w_{\beta}(\boldsymbol{x})(\boldsymbol{x}-\boldsymbol{\mu}_{0})(\boldsymbol{x}-\boldsymbol{\mu}_{0})^{\top}\boldsymbol{\Sigma}_{\beta}^{-1}(g)-w_{\beta}(\boldsymbol{x})\boldsymbol{I}_{p}\).
By Lemma~\ref{S-lem-sphere},
\(\mathrm{E}[w(t)(\boldsymbol{X}-\boldsymbol{\mu}_{0})(\boldsymbol{X}-\boldsymbol{\mu}_{0})^{\top}]=(A_{1}/p)\boldsymbol{\Sigma}_{\beta}(g)\),
so the expectation is
\((\beta A_{1}/p-A_{0})\boldsymbol{I}_{p}=-\lambda_{\mathrm{loc}}\boldsymbol{I}_{p}\),
and
\(\boldsymbol{J}_{\beta,g}(\boldsymbol{\mu})=2k_{\beta}(g)\lambda_{\mathrm{loc}}\boldsymbol{\Sigma}_{\beta}^{-1}(g)\).

For \(\boldsymbol{K}_{\beta,g}(\mathrm{vech}(\boldsymbol{\Sigma}))\),
let \(\boldsymbol{M}_{1}\) and \(\boldsymbol{M}_{2}\) be symmetric
matrices, \(\boldsymbol{H}_{i}=\boldsymbol{H}(\boldsymbol{M}_{i})\) and
\(Q_{i}=\boldsymbol{Y}^{\top}\boldsymbol{H}_{i}\boldsymbol{Y}\),
\(i=1,2\). By (\ref{S-eq-hPsi}) and Lemma~\ref{S-lem-sphere}, the
expectation of
\(\boldsymbol{h}^{\top}(\boldsymbol{M}_{i})\boldsymbol{A}\boldsymbol{h}(\boldsymbol{\Psi}_{\beta}(\boldsymbol{X}))\)
is
\(\{A_{1}/p-A_{0}+\zeta_{\beta}\}\operatorname{tr}(\boldsymbol{H}_{i})=0\),
so that
\(\mathrm{E}[\boldsymbol{\Psi}_{\beta}(\boldsymbol{X})]=\boldsymbol{0}_{p\times p}\),
and the covariance of the two of them is \[
\begin{aligned}&\mathrm{E}\left[w^{2}(t)Q_{1}Q_{2}\right]-\operatorname{tr}(\boldsymbol{H}_{1})\mathrm{E}\left[w(t)(w(t)-\zeta_{\beta})Q_{2}\right]-\operatorname{tr}(\boldsymbol{H}_{2})\mathrm{E}\left[w(t)(w(t)-\zeta_{\beta})Q_{1}\right]\\ &\qquad+\operatorname{tr}(\boldsymbol{H}_{1})\operatorname{tr}(\boldsymbol{H}_{2})\mathrm{E}\left[(w(t)-\zeta_{\beta})^{2}\right]=2a_{K}\operatorname{tr}(\boldsymbol{H}_{1}\boldsymbol{H}_{2})+b_{K}\operatorname{tr}(\boldsymbol{H}_{1})\operatorname{tr}(\boldsymbol{H}_{2}),\end{aligned}
\] because
\(\mathrm{E}[w^{2}(t)Q_{1}Q_{2}]=a_{K}\{2\operatorname{tr}(\boldsymbol{H}_{1}\boldsymbol{H}_{2})+\operatorname{tr}(\boldsymbol{H}_{1})\operatorname{tr}(\boldsymbol{H}_{2})\}\)
and
\(\mathrm{E}[w(t)(w(t)-\zeta_{\beta})Q_{i}]=(B_{1}-\zeta_{\beta}A_{1})\operatorname{tr}(\boldsymbol{H}_{i})/p\).
By the properties of \(\boldsymbol{H}(\boldsymbol{M})\), this covariance
is
\(\boldsymbol{h}^{\top}(\boldsymbol{M}_{1})\{2a_{K}\boldsymbol{A}+b_{K}\boldsymbol{A}\boldsymbol{s}\boldsymbol{s}^{\top}\boldsymbol{A}\}\boldsymbol{h}(\boldsymbol{M}_{2})\).
On the other hand, by (\ref{S-eq-uPsi}) it is
\(k_{\beta}^{-2}(g)\boldsymbol{h}^{\top}(\boldsymbol{M}_{1})\boldsymbol{K}_{\beta,g}(\mathrm{vech}(\boldsymbol{\Sigma}))\boldsymbol{h}(\boldsymbol{M}_{2})\),
and \(\boldsymbol{h}(\boldsymbol{M})\) takes every value of
\(\mathbb{R}^{p(p+1)/2}\), which gives the third expression of
(\ref{S-eq-JK}).

For \(\boldsymbol{J}_{\beta,g}(\mathrm{vech}(\boldsymbol{\Sigma}))\), at
a parameter \((\boldsymbol{\mu}_{0},\boldsymbol{\Sigma})\) the component
of \(\mathrm{vech}(\boldsymbol{\Sigma})\) of the \(\beta\)-score
function is, by the same expression of Martín and Almaraz (2026), the
product of a factor which depends only on \(\boldsymbol{\Sigma}\), equal
to \(k_{\beta}(g)\boldsymbol{A}\) at \(\boldsymbol{\Sigma}_{\beta}(g)\),
and
\(\mathrm{vech}(\boldsymbol{S}_{\beta}(\boldsymbol{x};\boldsymbol{\Sigma}))\),
with \[
\begin{gathered}\boldsymbol{S}_{\beta}(\boldsymbol{x};\boldsymbol{\Sigma})=W_{\beta}(\boldsymbol{x};\boldsymbol{\Sigma})(\boldsymbol{x}-\boldsymbol{\mu}_{0})(\boldsymbol{x}-\boldsymbol{\mu}_{0})^{\top}-\left(W_{\beta}(\boldsymbol{x};\boldsymbol{\Sigma})-\zeta_{\beta}\right)\boldsymbol{\Sigma},\\ W_{\beta}(\boldsymbol{x};\boldsymbol{\Sigma})=e^{-\frac{\beta}{2}(\boldsymbol{x}-\boldsymbol{\mu}_{0})^{\top}\boldsymbol{\Sigma}^{-1}(\boldsymbol{x}-\boldsymbol{\mu}_{0})},\end{gathered}
\] so that
\(\mathrm{vech}(\boldsymbol{S}_{\beta}(\boldsymbol{x};\boldsymbol{\Sigma}_{\beta}(g)))=\boldsymbol{h}(\boldsymbol{\Psi}_{\beta}(\boldsymbol{x}))\).
Since
\(\mathrm{E}[\boldsymbol{\Psi}_{\beta}(\boldsymbol{X})]=\boldsymbol{0}_{p\times p}\),
the derivative of the first factor does not contribute to the
expectation of the derivative. Let
\(\boldsymbol{\Sigma}_{\epsilon}=\boldsymbol{\Sigma}_{\beta}(g)+\epsilon\boldsymbol{\Lambda}_{\beta}^{1/2}(g)\boldsymbol{M}_{2}\boldsymbol{\Lambda}_{\beta}^{1/2}(g)\),
so that
\(\mathrm{vech}(\boldsymbol{\Sigma}_{\epsilon})=\boldsymbol{s}+\epsilon\boldsymbol{h}(\boldsymbol{M}_{2})\)
and
\(\boldsymbol{\Sigma}_{\beta}^{-1/2}(g)\boldsymbol{\Sigma}_{\epsilon}\boldsymbol{\Sigma}_{\beta}^{-1/2}(g)=\boldsymbol{I}_{p}+\epsilon\boldsymbol{H}_{2}\).
Then \[
\begin{aligned}&\boldsymbol{h}^{\top}(\boldsymbol{M}_{1})\boldsymbol{A}\,\mathrm{vech}(\boldsymbol{S}_{\beta}(\boldsymbol{X};\boldsymbol{\Sigma}_{\epsilon}))\\ &\qquad=W_{\beta}(\boldsymbol{X};\boldsymbol{\Sigma}_{\epsilon})Q_{1}-\left(W_{\beta}(\boldsymbol{X};\boldsymbol{\Sigma}_{\epsilon})-\zeta_{\beta}\right)\left\{\operatorname{tr}(\boldsymbol{H}_{1})+\epsilon\operatorname{tr}(\boldsymbol{H}_{1}\boldsymbol{H}_{2})\right\},\end{aligned}
\] and, since the derivative of \(\boldsymbol{\Sigma}_{\epsilon}^{-1}\)
at \(\epsilon=0\) is
\(-\boldsymbol{\Sigma}_{\beta}^{-1/2}(g)\boldsymbol{H}_{2}\boldsymbol{\Sigma}_{\beta}^{-1/2}(g)\),
the derivative of
\(W_{\beta}(\boldsymbol{X};\boldsymbol{\Sigma}_{\epsilon})\) at
\(\epsilon=0\) is \(\frac{\beta}{2}w(t)Q_{2}\). The derivative at
\(\epsilon=0\) of the expression above is therefore
\(\frac{\beta}{2}w(t)Q_{1}Q_{2}-\frac{\beta}{2}w(t)Q_{2}\operatorname{tr}(\boldsymbol{H}_{1})-(w(t)-\zeta_{\beta})\operatorname{tr}(\boldsymbol{H}_{1}\boldsymbol{H}_{2})\),
and by Lemma~\ref{S-lem-sphere} and \(A_{0}-\zeta_{\beta}=A_{1}/p\) its
expectation is \[
\begin{aligned}&\left\{\frac{\beta A_{2}}{p(p+2)}-\frac{A_{1}}{p}\right\}\operatorname{tr}(\boldsymbol{H}_{1}\boldsymbol{H}_{2})+\frac{\beta}{2}\left\{\frac{A_{2}}{p(p+2)}-\frac{A_{1}}{p}\right\}\operatorname{tr}(\boldsymbol{H}_{1})\operatorname{tr}(\boldsymbol{H}_{2})\\ &\qquad=-a_{J}\operatorname{tr}(\boldsymbol{H}_{1}\boldsymbol{H}_{2})-b_{J}\operatorname{tr}(\boldsymbol{H}_{1})\operatorname{tr}(\boldsymbol{H}_{2}).\end{aligned}
\] Hence
\(\boldsymbol{h}^{\top}(\boldsymbol{M}_{1})\boldsymbol{J}_{\beta,g}(\mathrm{vech}(\boldsymbol{\Sigma}))\boldsymbol{h}(\boldsymbol{M}_{2})=k_{\beta}(g)\boldsymbol{h}^{\top}(\boldsymbol{M}_{1})\{a_{J}\boldsymbol{A}+b_{J}\boldsymbol{A}\boldsymbol{s}\boldsymbol{s}^{\top}\boldsymbol{A}\}\boldsymbol{h}(\boldsymbol{M}_{2})\)
for all \(\boldsymbol{M}_{1}\) and \(\boldsymbol{M}_{2}\), which is the
second expression of (\ref{S-eq-JK}), and
\(a_{J}+pb_{J}=\lambda_{\mathrm{sc}}\) by (6). Under
normality, with the moments of Section~\ref{S-sec-normalmoments},
\(b_{J}(\beta,\phi)=\frac{\beta^{2}}{2}(1+\beta)^{-(\frac{p}{2}+2)}\)
and \[
b_{K}(\beta,\phi)=4\beta^{2}(1+2\beta)^{-(\frac{p}{2}+2)}-\beta^{2}(1+\beta)^{-(p+2)}=\kappa_{2}(p,\beta),
\] and the expressions of (\ref{S-eq-JK}) are those of Martín and Almaraz
(2026).

\subsection{\texorpdfstring{Proof of Proposition
1}{Proof of Proposition }}\label{S-sec-proofprop}

Write \(H_{\beta}(F;\boldsymbol{\mu},\boldsymbol{\Sigma})\) for
(1) at the distribution \(F\). For \(\boldsymbol{L}\)
nonsingular and \(\boldsymbol{b}\in\mathbb{R}^{p}\), the quadratic form
satisfies
\(\{\boldsymbol{L}(\boldsymbol{x}-\boldsymbol{\mu})\}^{\top}(\boldsymbol{L}\boldsymbol{\Sigma}\boldsymbol{L}^{\top})^{-1}\boldsymbol{L}(\boldsymbol{x}-\boldsymbol{\mu})=(\boldsymbol{x}-\boldsymbol{\mu})^{\top}\boldsymbol{\Sigma}^{-1}(\boldsymbol{x}-\boldsymbol{\mu})\),
and
\(\det{}^{-\beta/2}(\boldsymbol{L}\boldsymbol{\Sigma}\boldsymbol{L}^{\top})=\left\vert \det(\boldsymbol{L})\right\vert ^{-\beta}\det{}^{-\beta/2}(\boldsymbol{\Sigma})\).
Hence, for \(\beta>0\), \[
H_{\beta}(F_{\boldsymbol{L}\boldsymbol{X}+\boldsymbol{b}};\boldsymbol{L}\boldsymbol{\mu}+\boldsymbol{b},\boldsymbol{L}\boldsymbol{\Sigma}\boldsymbol{L}^{\top})=\left\vert \det(\boldsymbol{L})\right\vert ^{-\beta}H_{\beta}(F_{\boldsymbol{X}};\boldsymbol{\mu},\boldsymbol{\Sigma}),
\] and for \(\beta=0\) the two sides differ by the additive constant
\(\log\left\vert \det(\boldsymbol{L})\right\vert\). In both cases
\((\boldsymbol{\mu}^{\ast},\boldsymbol{\Sigma}^{\ast})\) minimizes at
\(F_{\boldsymbol{X}}\) if and only if
\((\boldsymbol{L}\boldsymbol{\mu}^{\ast}+\boldsymbol{b},\boldsymbol{L}\boldsymbol{\Sigma}^{\ast}\boldsymbol{L}^{\top})\)
minimizes at \(F_{\boldsymbol{L}\boldsymbol{X}+\boldsymbol{b}}\), which
is the affine equivariance.

With \(\boldsymbol{L}=\boldsymbol{\Sigma}_{0}^{-1/2}\) and
\(\boldsymbol{b}=-\boldsymbol{\Sigma}_{0}^{-1/2}\boldsymbol{\mu}_{0}\)
the vector
\(\boldsymbol{Y}_{0}=\boldsymbol{L}\boldsymbol{X}+\boldsymbol{b}\) is
spherical. Let \((\boldsymbol{\mu}^{\ast},\boldsymbol{\Sigma}^{\ast})\)
be its minimizer, which is unique by assumption. For every orthogonal
\(\boldsymbol{Q}\), \(\boldsymbol{Q}\boldsymbol{Y}_{0}\) has the
distribution of \(\boldsymbol{Y}_{0}\), so
\((\boldsymbol{Q}\boldsymbol{\mu}^{\ast},\boldsymbol{Q}\boldsymbol{\Sigma}^{\ast}\boldsymbol{Q}^{\top})\)
is also a minimizer and, by the uniqueness,
\(\boldsymbol{Q}\boldsymbol{\mu}^{\ast}=\boldsymbol{\mu}^{\ast}\) and
\(\boldsymbol{Q}\boldsymbol{\Sigma}^{\ast}\boldsymbol{Q}^{\top}=\boldsymbol{\Sigma}^{\ast}\).
With \(\boldsymbol{Q}=-\boldsymbol{I}_{p}\),
\(\boldsymbol{\mu}^{\ast}=\boldsymbol{0}_{p}\); the diagonal matrices of
signs make \(\boldsymbol{\Sigma}^{\ast}\) diagonal and the permutation
matrices make its diagonal constant, so
\(\boldsymbol{\Sigma}^{\ast}=c\boldsymbol{I}_{p}\). Without the
uniqueness the argument only shows that the set of minimizers is
invariant under the orthogonal transformations.

For \(\beta>0\), the objective function evaluated at
\(\boldsymbol{\mu}=\boldsymbol{0}_{p}\) and
\(\boldsymbol{\Sigma}=c\boldsymbol{I}_{p}\), \(c>0\), is, up to the
factor \((2\pi)^{-\beta p/2}\), \[
h(c)=c^{-\frac{p\beta}{2}}\left[(\beta+1)^{-\frac{p}{2}}-\left(1+\frac{1}{\beta}\right)\mathrm{E}\left[e^{-\frac{\beta s}{2c}}\right]\right],
\] with \(s=\boldsymbol{Y}_{0}^{\top}\boldsymbol{Y}_{0}\). As \(c\)
tends to zero the term in brackets tends to \((\beta+1)^{-p/2}>0\) and
\(h(c)\) tends to infinity; as \(c\) tends to infinity it tends to
\((\beta+1)^{-p/2}-1-\beta^{-1}<0\) and \(h(c)\) tends to zero through
negative values. Hence \(h\) attains a negative minimum, at a point
where \(h^{\prime}(c)=0\); multiplying this equation by
\(c^{\frac{p\beta}{2}+1}\) and dividing by \((\beta+1)/2\) gives
(4) with \(t=s/c\). For \(\beta=0\) the minimizer is
the mean vector and the variance-covariance matrix, which exist when the
second moments are finite, and \(c=\mathrm{E}[s]/p\). Undoing the
transformation, the minimizer is
\((\boldsymbol{\mu}_{0},c\boldsymbol{\Sigma}_{0})\), whose correlation
matrix is \(\boldsymbol{R}_{0}\).

\subsection{\texorpdfstring{Proof of Theorem
4}{Proof of Theorem }}\label{S-sec-proofsigma}

Let \(\widehat{\boldsymbol{\theta}}_{\beta}\) be the estimator of the
statement. By the usual expansion of an M-estimator, valid for a
consistent root when \(\boldsymbol{J}_{\beta,g}(\boldsymbol{\theta})\)
is nonsingular, \[
\sqrt{n}\left(\widehat{\boldsymbol{\theta}}_{\beta}-\boldsymbol{\theta}_{\beta}(g)\right)=\boldsymbol{J}_{\beta,g}^{-1}(\boldsymbol{\theta})\sqrt{n}\,\boldsymbol{U}_{\beta,n}(\boldsymbol{\theta}_{\beta}(g))+R_{n},
\] with \(R_{n}\) converging to zero in probability as
\(n\rightarrow\infty\), so the asymptotic variance-covariance matrix of
the estimator is
\(\boldsymbol{J}_{\beta,g}^{-1}(\boldsymbol{\theta})\boldsymbol{K}_{\beta,g}(\boldsymbol{\theta})\boldsymbol{J}_{\beta,g}^{-1}(\boldsymbol{\theta})\).
By Lemma~\ref{S-lem-structure} the two matrices are block diagonal, the
block of \(\boldsymbol{\mu}\) of
\(\boldsymbol{J}_{\beta,g}(\boldsymbol{\theta})\) is nonsingular because
\(\lambda_{\mathrm{loc}}\neq0\), and it suffices to consider the block
of \(\mathrm{vech}(\boldsymbol{\Sigma})\). Since
\(\boldsymbol{s}^{\top}\boldsymbol{A}\boldsymbol{s}=p\) and
\(a_{J}+pb_{J}=\lambda_{\mathrm{sc}}\), the Sherman-Morrison formula,
used in the same way by Martín and Almaraz (2026) for the inverse of
\(\boldsymbol{K}_{\beta}(\mathrm{vech}(\boldsymbol{\Sigma}))\), gives \[
\boldsymbol{J}_{\beta,g}^{-1}(\mathrm{vech}(\boldsymbol{\Sigma}))=\frac{1}{k_{\beta}(g)a_{J}(\beta,g)}\left\{\boldsymbol{A}^{-1}-\frac{b_{J}(\beta,g)}{\lambda_{\mathrm{sc}}(\beta,g)}\boldsymbol{s}\boldsymbol{s}^{\top}\right\},
\] which exists because \(a_{J}\neq0\) and
\(\lambda_{\mathrm{sc}}\neq0\), as is checked by multiplying by
\(k_{\beta}(g)\{a_{J}\boldsymbol{A}+b_{J}\boldsymbol{A}\boldsymbol{s}\boldsymbol{s}^{\top}\boldsymbol{A}\}\).
Multiplying the three matrices, with
\(\boldsymbol{A}^{-1}\boldsymbol{A}\boldsymbol{s}=\boldsymbol{s}\), \[
\boldsymbol{J}_{\beta,g}^{-1}(\mathrm{vech}(\boldsymbol{\Sigma}))\boldsymbol{K}_{\beta,g}(\mathrm{vech}(\boldsymbol{\Sigma}))\boldsymbol{J}_{\beta,g}^{-1}(\mathrm{vech}(\boldsymbol{\Sigma}))=\frac{2a_{K}(\beta,g)}{a_{J}^{2}(\beta,g)}\boldsymbol{A}^{-1}+\sigma_{2}\boldsymbol{s}\boldsymbol{s}^{\top}
\] for a constant \(\sigma_{2}\), the factors \(k_{\beta}(g)\)
cancelling. Now
\(\boldsymbol{A}^{-1}=\boldsymbol{G}_{p}^{+}(\boldsymbol{\Sigma}_{\beta}(g)\otimes\boldsymbol{\Sigma}_{\beta}(g))\boldsymbol{G}_{p}^{+\top}\),
and \(\boldsymbol{G}_{p}^{+}\mathrm{vec}(\boldsymbol{F})\) is the
\(\mathrm{vech}\) of \((\boldsymbol{F}+\boldsymbol{F}^{\top})/2\) for
every square matrix \(\boldsymbol{F}\), so the element of
\(\boldsymbol{A}^{-1}\) which corresponds to \(\sigma_{ij}\) and
\(\sigma_{kl}\) is
\(\frac{1}{2}(\sigma_{ik}\sigma_{jl}+\sigma_{il}\sigma_{jk})\), with
\(\sigma_{ij}\) the elements of \(\boldsymbol{\Sigma}_{\beta}(g)\).
Therefore the asymptotic covariance of the elements \((i,j)\) and
\((k,l)\) of the estimator of the scatter matrix is \[
\sigma_{1}(\sigma_{ik}\sigma_{jl}+\sigma_{il}\sigma_{jk})+\sigma_{2}\sigma_{ij}\sigma_{kl},\qquad\sigma_{1}=\frac{a_{K}(\beta,g)}{a_{J}^{2}(\beta,g)},
\] which is the form of Lemma 1 of Tyler (1983). The constant
\(\sigma_{2}\) does not affect the functions of the scatter matrix which
are invariant under a common change of scale.

\subsection{\texorpdfstring{Proof of Theorem 5 and
Lemma
11}{Proof of Theorem  and Lemma }}\label{S-sec-prooftau}

The statement holds for every null hypothesis on the scatter matrix for
which the location and the variances are nuisance parameters, so that
\(\boldsymbol{s}=\boldsymbol{N}\boldsymbol{c}\); every hypothesis on the
correlation matrix with arbitrary variances is of this kind. Let
\(\boldsymbol{M}(\alpha_{1},\alpha_{2})=\alpha_{1}\boldsymbol{A}+\alpha_{2}\boldsymbol{A}\boldsymbol{s}\boldsymbol{s}^{\top}\boldsymbol{A}\),
as in the proofs of Martín and Almaraz (2026). Since
\(\boldsymbol{A}\boldsymbol{s}=\boldsymbol{A}\boldsymbol{N}\boldsymbol{c}\),
\begin{equation}\protect\phantomsection\label{S-eq-M12}{
\begin{aligned}\boldsymbol{N}^{\top}\boldsymbol{M}(\alpha_{1},\alpha_{2})\boldsymbol{N}&=\alpha_{1}\boldsymbol{A}_{11}+\alpha_{2}\boldsymbol{A}_{11}\boldsymbol{c}\boldsymbol{c}^{\top}\boldsymbol{A}_{11},\\ \boldsymbol{T}^{\top}\boldsymbol{M}(\alpha_{1},\alpha_{2})\boldsymbol{N}&=\alpha_{1}\boldsymbol{A}_{21}+\alpha_{2}\boldsymbol{A}_{21}\boldsymbol{c}\boldsymbol{c}^{\top}\boldsymbol{A}_{11}=\boldsymbol{A}_{21}\boldsymbol{A}_{11}^{-1}\boldsymbol{N}^{\top}\boldsymbol{M}(\alpha_{1},\alpha_{2})\boldsymbol{N},\end{aligned}
}\end{equation} and the first matrix is nonsingular if and only if
\(\alpha_{1}\neq0\) and \(\alpha_{1}+p\alpha_{2}\neq0\), because
\(\boldsymbol{A}_{11}\) is positive definite and
\(\boldsymbol{c}^{\top}\boldsymbol{A}_{11}\boldsymbol{c}=\boldsymbol{s}^{\top}\boldsymbol{A}\boldsymbol{s}=p\).
By Lemma~\ref{S-lem-structure}, the blocks of
\(\boldsymbol{J}_{\beta,g}(\boldsymbol{\eta})\) which do not involve
\(\boldsymbol{\mu}\) are
\(\boldsymbol{N}^{\top}\boldsymbol{M}(\alpha_{1},\alpha_{2})\boldsymbol{N}\),
\(\boldsymbol{T}^{\top}\boldsymbol{M}(\alpha_{1},\alpha_{2})\boldsymbol{N}\)
and
\(\boldsymbol{T}^{\top}\boldsymbol{M}(\alpha_{1},\alpha_{2})\boldsymbol{T}\)
with \((\alpha_{1},\alpha_{2})=k_{\beta}(g)(a_{J},b_{J})\), for which
\(\alpha_{1}+p\alpha_{2}=k_{\beta}(g)\lambda_{\mathrm{sc}}\); the block
of \(\boldsymbol{\mu}\) is
\(2k_{\beta}(g)\lambda_{\mathrm{loc}}\boldsymbol{\Sigma}_{\beta}^{-1}(g)\)
and the cross blocks with \(\boldsymbol{\mu}\) are zero. Therefore, when
\(a_{J}\), \(\lambda_{\mathrm{loc}}\) and \(\lambda_{\mathrm{sc}}\) are
different from zero, \(\boldsymbol{J}_{\beta,g,11}(\boldsymbol{\eta})\)
is nonsingular and
\begin{equation}\protect\phantomsection\label{S-eq-J21}{
\boldsymbol{J}_{\beta,g,21}(\boldsymbol{\eta})\boldsymbol{J}_{\beta,g,11}^{-1}(\boldsymbol{\eta})=\left(\boldsymbol{0},\boldsymbol{A}_{21}\boldsymbol{A}_{11}^{-1}\right),
}\end{equation} the zero block corresponding to \(\boldsymbol{\mu}\).
This matrix does not depend on \(g\), and it is the one obtained under
normality in the proof of the lemma on the short form of Martín and
Almaraz (2026), which is the first statement of Lemma
11.

Let \(\widetilde{\boldsymbol{\eta}}_{\beta}\) be the restricted
estimator, with nuisance part
\(\widetilde{\boldsymbol{\eta}}_{(1),\beta}\), and
\(\boldsymbol{\eta}_{\beta}(g)\) the value of \(\boldsymbol{\eta}\)
which corresponds to \(\boldsymbol{\theta}_{\beta}(g)\), with nuisance
part \(\boldsymbol{\eta}_{(1),\beta}(g)\); it satisfies the null
hypothesis by Proposition 1. A Taylor expansion of
the two blocks of \(\boldsymbol{U}_{\beta,n}(\boldsymbol{\eta})\) around
\(\boldsymbol{\eta}_{\beta}(g)\), in which only the nuisance parameters
change, gives \[
\begin{aligned}\boldsymbol{0}=\sqrt{n}\,\boldsymbol{U}_{\beta,n,1}(\widetilde{\boldsymbol{\eta}}_{\beta})&=\sqrt{n}\,\boldsymbol{U}_{\beta,n,1}(\boldsymbol{\eta}_{\beta}(g))-\boldsymbol{J}_{\beta,g,11}(\boldsymbol{\eta})\sqrt{n}\left(\widetilde{\boldsymbol{\eta}}_{(1),\beta}-\boldsymbol{\eta}_{(1),\beta}(g)\right)+R_{n,1},\\ \sqrt{n}\,\boldsymbol{U}_{\beta,n,2}(\widetilde{\boldsymbol{\eta}}_{\beta})&=\sqrt{n}\,\boldsymbol{U}_{\beta,n,2}(\boldsymbol{\eta}_{\beta}(g))-\boldsymbol{J}_{\beta,g,21}(\boldsymbol{\eta})\sqrt{n}\left(\widetilde{\boldsymbol{\eta}}_{(1),\beta}-\boldsymbol{\eta}_{(1),\beta}(g)\right)+R_{n,2},\end{aligned}
\] with \(R_{n,1}\) and \(R_{n,2}\) converging to zero in probability as
\(n\rightarrow\infty\). Solving the first equation, replacing in the
second one and using (\ref{S-eq-J21}),
\begin{equation}\protect\phantomsection\label{S-eq-projscore}{
\sqrt{n}\,\boldsymbol{U}_{\beta,n,2}(\widetilde{\boldsymbol{\eta}}_{\beta})=\boldsymbol{T}^{\top}\left(\boldsymbol{I}-\boldsymbol{A}\boldsymbol{N}\boldsymbol{A}_{11}^{-1}\boldsymbol{N}^{\top}\right)\sqrt{n}\,\boldsymbol{U}_{\beta,n}(\mathrm{vech}(\boldsymbol{\Sigma}_{\beta}(g)))+R_{n},
}\end{equation} with \(R_{n}\) converging to zero in probability as
\(n\rightarrow\infty\), which is the expression obtained under normality
by Martín and Almaraz (2026) in the proof of their theorem on the
contiguous alternatives. The matrix
\(\boldsymbol{I}-\boldsymbol{A}\boldsymbol{N}\boldsymbol{A}_{11}^{-1}\boldsymbol{N}^{\top}\)
satisfies \begin{equation}\protect\phantomsection\label{S-eq-perp}{
\left(\boldsymbol{I}-\boldsymbol{A}\boldsymbol{N}\boldsymbol{A}_{11}^{-1}\boldsymbol{N}^{\top}\right)\boldsymbol{A}\boldsymbol{s}=\boldsymbol{0},\qquad\left(\boldsymbol{I}-\boldsymbol{A}\boldsymbol{N}\boldsymbol{A}_{11}^{-1}\boldsymbol{N}^{\top}\right)\boldsymbol{A}\left(\boldsymbol{I}-\boldsymbol{N}\boldsymbol{A}_{11}^{-1}\boldsymbol{N}^{\top}\boldsymbol{A}\right)=\boldsymbol{A}_{\perp},
}\end{equation} the first equality because
\(\boldsymbol{A}\boldsymbol{s}=\boldsymbol{A}\boldsymbol{N}\boldsymbol{c}\).
By the central limit theorem,
\(\sqrt{n}\,\boldsymbol{U}_{\beta,n}(\mathrm{vech}(\boldsymbol{\Sigma}_{\beta}(g)))\)
converges in distribution, as \(n\rightarrow\infty\), to a normal
distribution with mean zero and variance-covariance matrix
\(\boldsymbol{K}_{\beta,g}(\mathrm{vech}(\boldsymbol{\Sigma}))\), so by
(\ref{S-eq-projscore}), (\ref{S-eq-JK}) and (\ref{S-eq-perp}),
\(\sqrt{n}\,\boldsymbol{U}_{\beta,n,2}(\widetilde{\boldsymbol{\eta}}_{\beta})\)
converges in distribution to a normal distribution with mean zero and
variance-covariance matrix \[
\boldsymbol{C}_{g}=2k_{\beta}^{2}(g)a_{K}(\beta,g)\boldsymbol{T}^{\top}\boldsymbol{A}_{\perp}\boldsymbol{T}.
\] The same computation with the normal theory matrices at
\(\boldsymbol{\theta}_{\beta}(g)\), which are those of (\ref{S-eq-JK})
with the constants of \(\phi\) and the same \(k_{\beta}(g)\),
\(\boldsymbol{A}\) and \(\boldsymbol{s}\), gives
\(\boldsymbol{C}_{\phi}=2k_{\beta}^{2}(g)a_{K}(\beta,\phi)\boldsymbol{T}^{\top}\boldsymbol{A}_{\perp}\boldsymbol{T}\),
and by (\ref{S-eq-M12}) this matrix is
\(\boldsymbol{K}_{\beta,22}(\boldsymbol{\eta})-\boldsymbol{K}_{\beta,21}(\boldsymbol{\eta})\boldsymbol{K}_{\beta,11}^{-1}(\boldsymbol{\eta})\boldsymbol{K}_{\beta,12}(\boldsymbol{\eta})\)
at \(\boldsymbol{\eta}_{\beta}(g)\). Hence
\(\boldsymbol{C}_{g}=\tau(\beta,g)\boldsymbol{C}_{\phi}\) with
\(\tau(\beta,g)=a_{K}(\beta,g)/a_{K}(\beta,\phi)\), which is the second
statement of Lemma 11.

The test-statistic \(\widetilde{R}_{\beta,n}\) is the quadratic form of
\(\sqrt{n}\,\boldsymbol{U}_{\beta,n,2}(\widetilde{\boldsymbol{\eta}}_{\beta})\)
in the inverse of the normal theory matrix
\(\boldsymbol{K}_{\beta,22}(\boldsymbol{\eta})-\boldsymbol{K}_{\beta,21}(\boldsymbol{\eta})\boldsymbol{K}_{\beta,11}^{-1}(\boldsymbol{\eta})\boldsymbol{K}_{\beta,12}(\boldsymbol{\eta})\)
evaluated at \(\widetilde{\boldsymbol{\eta}}_{\beta}\), which converges
in probability to \(\boldsymbol{C}_{\phi}\) because the restricted
estimator is consistent for \(\boldsymbol{\eta}_{\beta}(g)\) and the
matrix is continuous in the parameter. The matrix
\(\boldsymbol{T}^{\top}\boldsymbol{A}_{\perp}\boldsymbol{T}\) is
nonsingular of order \(r\), so \(\widetilde{R}_{\beta,n}\) converges in
distribution to \(\tau(\beta,g)\chi_{r}^{2}\), which proves
(8).

Under the local alternatives the scatter matrix is
\(\boldsymbol{\Lambda}_{0}^{1/2}(\boldsymbol{R}_{0}+n^{-1/2}\boldsymbol{\Delta})\boldsymbol{\Lambda}_{0}^{1/2}\),
with the same \(g\), so by Proposition 1 the
functional of the scatter matrix is
\(\boldsymbol{\Lambda}_{\beta}^{1/2}(g)(\boldsymbol{R}_{0}+n^{-1/2}\boldsymbol{\Delta})\boldsymbol{\Lambda}_{\beta}^{1/2}(g)\),
whose \(\mathrm{vech}\) is
\(\boldsymbol{s}+n^{-1/2}\boldsymbol{h}(\boldsymbol{\Delta})\), and the
expectation of the \(\beta\)-score function at this value is zero. A
Taylor expansion around it then gives that the expectation of
\(\sqrt{n}\,\boldsymbol{U}_{\beta,n}(\mathrm{vech}(\boldsymbol{\Sigma}_{\beta}(g)))\)
tends to
\(\boldsymbol{J}_{\beta,g}(\mathrm{vech}(\boldsymbol{\Sigma}))\boldsymbol{h}(\boldsymbol{\Delta})\).
In Le Cam's third lemma the mean of the limit is the limit of the
covariance between
\(\sqrt{n}\,\boldsymbol{U}_{\beta,n}(\mathrm{vech}(\boldsymbol{\Sigma}_{\beta}(g)))\)
and the logarithm of the likelihood ratio, which coincides with this
limit of the expectations because, by Proposition 1,
the expectation of the \(\beta\)-score function at the functional is
zero along the elliptical model with \(g\) fixed. Under the local
asymptotic normality assumed, the alternatives are contiguous to the
null hypothesis, so (\ref{S-eq-projscore}) still holds, and Le Cam's third
lemma gives that
\(\sqrt{n}\,\boldsymbol{U}_{\beta,n,2}(\widetilde{\boldsymbol{\eta}}_{\beta})\)
converges in distribution to a normal distribution with the
variance-covariance matrix \(\boldsymbol{C}_{g}\) of the null hypothesis
and, by (\ref{S-eq-JK}) and (\ref{S-eq-perp}), mean \[
\boldsymbol{T}^{\top}\left(\boldsymbol{I}-\boldsymbol{A}\boldsymbol{N}\boldsymbol{A}_{11}^{-1}\boldsymbol{N}^{\top}\right)\boldsymbol{J}_{\beta,g}(\mathrm{vech}(\boldsymbol{\Sigma}))\boldsymbol{h}(\boldsymbol{\Delta})=k_{\beta}(g)a_{J}(\beta,g)\boldsymbol{T}^{\top}\boldsymbol{A}_{\perp}\boldsymbol{h}(\boldsymbol{\Delta});
\] for \(\beta>0\) the \(\beta\)-score function is bounded and the same
limit can be obtained directly from the central limit theorem for
triangular arrays. Hence \(\widetilde{R}_{\beta,n}/\tau(\beta,g)\)
converges in distribution to a noncentral chi-square distribution with
\(r\) degrees of freedom and, by (\ref{S-eq-adjusted}), noncentrality
parameter \begin{equation}\protect\phantomsection\label{S-eq-ncpexplicit}{
\begin{aligned}\delta_{\beta}(g)&=\frac{k_{\beta}^{2}(g)a_{J}^{2}(\beta,g)}{2k_{\beta}^{2}(g)a_{K}(\beta,g)}\boldsymbol{h}^{\top}(\boldsymbol{\Delta})\boldsymbol{A}_{\perp}\boldsymbol{T}(\boldsymbol{T}^{\top}\boldsymbol{A}_{\perp}\boldsymbol{T})^{-1}\boldsymbol{T}^{\top}\boldsymbol{A}_{\perp}\boldsymbol{h}(\boldsymbol{\Delta})\\ &=\frac{1}{2\sigma_{1}(\beta,g)}\operatorname{tr}\left(\left(\boldsymbol{R}_{0}^{-1}\boldsymbol{\Delta}^{\ast}\right)^{2}\right),\end{aligned}
}\end{equation} where \(\boldsymbol{\Delta}^{\ast}\) is the adjusted
matrix of Martín and Almaraz (2026). For \(\beta=0\) and \(g=\phi\),
\(\sigma_{1}=1\) and
\(\delta_{0}(\phi)=\frac{1}{2}\operatorname{tr}((\boldsymbol{R}_{0}^{-1}\boldsymbol{\Delta}^{\ast})^{2})\),
which gives (9). For the hypothesis of uncorrelatedness
\(\boldsymbol{\Delta}^{\ast}=\boldsymbol{\Delta}\) and
\(\delta_{0}(\phi)=\sum_{i<j}\Delta_{ij}^{2}\), the classical value; and
with \(g=\phi\), (\ref{S-eq-ncpexplicit}) gives
\(\delta_{\beta}(\phi)/\delta_{0}(\phi)=1/\sigma_{1}(\beta,\phi)=\mathrm{ARE}(\beta,p)\),
the asymptotic relative efficiency of Martín and Almaraz (2026).

\subsection{\texorpdfstring{The moments under normality and Corollary
7}{The moments under normality and Corollary }}\label{S-sec-normalmoments}

Under normality \(c_{\beta}(\phi)=1\) and \(t\sim\chi_{p}^{2}\), so
that, for \(\alpha\geq0\), \[
\mathrm{E}\left[e^{-\frac{\alpha}{2}t}t^{k}\right]=2^{k}\frac{\Gamma(\frac{p}{2}+k)}{\Gamma(\frac{p}{2})}(1+\alpha)^{-(\frac{p}{2}+k)},
\] with \(2\Gamma(\frac{p}{2}+1)/\Gamma(\frac{p}{2})=p\) and
\(4\Gamma(\frac{p}{2}+2)/\Gamma(\frac{p}{2})=p(p+2)\). This gives
\(A_{0}\), \(A_{1}\) and \(A_{2}\) with \(\alpha=\beta\) and \(B\) with
\(\alpha=2\beta\), and from them Corollary 6 and the
values of \(\lambda_{\mathrm{loc}}(\beta,\phi)\), \(a_{J}(\beta,\phi)\)
and \(\lambda_{\mathrm{sc}}(\beta,\phi)\). For Corollary
7, with \(\beta=0\) equation (4)
is \(\mathrm{E}[t]=p\), so \(\mathrm{E}[Y_{1}^{2}]=1\); defining
\(\kappa\) by \(\mathrm{E}[Y_{1}^{4}]=3(1+\kappa)\),
Lemma~\ref{S-lem-sphere} gives \(\mathrm{E}[t^{2}]=p(p+2)(1+\kappa)\), and
with \(A_{1}=p\) and \(A_{2}=B=\mathrm{E}[t^{2}]\) both scalars equal
\(1+\kappa\).

\subsection{\texorpdfstring{The correction by \(\sigma_{1}\) and the
Student
distributions}{The correction by \textbackslash sigma\_\{1\} and the Student distributions}}\label{S-sec-student}

\begin{proposition}[]\protect\hypertarget{S-prp-sigma1corr}{}\label{S-prp-sigma1corr}

Under the conditions of Theorem 5, if
\(\widehat{\sigma}_{1}\) converges in probability, as
\(n\rightarrow\infty\), to \(\sigma_{1}(\beta,g)\), then under the null
hypothesis
\(\widetilde{R}_{\beta,n}\sigma_{1}(\beta,\phi)/\widehat{\sigma}_{1}\)
converges in distribution to
\(\{a_{J}(\beta,g)/a_{J}(\beta,\phi)\}^{2}\chi_{r}^{2}\).

\end{proposition}

Proof. By the relation between the two scalars given after Theorem
5,
\(\tau(\beta,g)\sigma_{1}(\beta,\phi)/\sigma_{1}(\beta,g)=\{a_{J}(\beta,g)/a_{J}(\beta,\phi)\}^{2}\),
and the result follows from (8) and Slutsky's theorem.

\begin{proposition}[]\protect\hypertarget{S-prp-student}{}\label{S-prp-student}

Let \(g\) be the radial density of the multivariate \(t\) distribution
with \(\nu>2\) degrees of freedom. For \(\beta\) small enough, equation
(4) has a unique root \(c_{\beta}(g)\) in a
neighbourhood of \(c_{0}=\nu/(\nu-2)\), and \(c_{\beta}(g)\) tends to
\(c_{0}\) as \(\beta\) tends to zero. Along this root, if \(\nu>4\),
\(\tau(\beta,g)\) and \(\sigma_{1}(\beta,g)/\sigma_{1}(\beta,\phi)\)
tend to \(1+2/(\nu-4)\), and if \(2<\nu\leq4\) they tend to infinity.
Consequently \(\tau(\beta,g)>1\) for every \(\beta>0\) small enough.

\end{proposition}

Proof. Here \(s=\nu\chi_{p}^{2}/\chi_{\nu}^{2}\) with independent
chi-square variables, and \(\mathrm{E}[s]=p\nu/(\nu-2)\). Let \[
F(c,\beta)=\frac{1}{p}\mathrm{E}\left[e^{-\frac{\beta s}{2c}}\frac{s}{c}\right]-\mathrm{E}\left[e^{-\frac{\beta s}{2c}}\right]+\beta(\beta+1)^{-(\frac{p}{2}+1)},
\] so that (4) is \(F(c,\beta)=0\). By dominated
convergence, with the bound \(s/c+2\), \(F\) is jointly continuous for
\(c>0\) and \(0\leq\beta\leq1\), and \(F(c,0)=c_{0}/c-1\). Its
derivative with respect to \(c\) is also jointly continuous, because
\(\beta s^{2}e^{-\beta s/(2c)}\leq2cs/e\), and at \((c_{0},0)\) it
equals \(-1/c_{0}<0\). Hence, for every \(\omega>0\) small enough there
is \(\beta_{1}>0\) such that, for \(\beta<\beta_{1}\),
\(F(\,\cdot\,,\beta)\) is strictly decreasing on
\([c_{0}-\omega,c_{0}+\omega]\), positive at the left end and negative
at the right end, which gives the unique root and its limit. With
\(t=s/c_{\beta}(g)\leq s/(c_{0}-\omega)\), dominated convergence gives
that \(A_{1}\) tends to \(\mathrm{E}[s]/c_{0}=p\) and, since
\(\beta t^{2}e^{-\beta t/2}\leq2t/e\), that \(\beta A_{2}\) tends to
zero. By Fatou's lemma the lower limit of \(B\) is at least
\(\mathrm{E}[s^{2}]/c_{0}^{2}\), with equality by dominated convergence
if \(\nu>4\). Since
\(\mathrm{E}[(\chi_{\nu}^{2})^{-2}]=\{(\nu-2)(\nu-4)\}^{-1}\) for
\(\nu>4\) and is infinite otherwise,
\(\mathrm{E}[s^{2}]/c_{0}^{2}=p(p+2)\{1+2/(\nu-4)\}\) for \(\nu>4\) and
is infinite for \(\nu\leq4\). The limits follow from
(7) and (8), with
\(\sigma_{1}(\beta,\phi)\) tending to one.

The first part of Proposition~\ref{S-prp-student} and the direction of the
correction by \(\sigma_{1}\) for small \(\beta\) hold beyond the Student
distributions.

\begin{proposition}[]\protect\hypertarget{S-prp-smallbeta}{}\label{S-prp-smallbeta}

Let \(g\) be a radial density with \(\mathrm{E}[s]<\infty\), and let
\(c_{\beta}(g)\) be the root of (4) which tends to
\(c_{0}=\mathrm{E}[s]/p\) as \(\beta\) tends to zero, which exists and
is unique in a neighbourhood of \(c_{0}\) for \(\beta\) small enough. If
\(\mathrm{E}[s^{2}]<\infty\), with kurtosis parameter \(\kappa\), then
\[
\frac{a_{J}(\beta,g)}{a_{J}(\beta,\phi)}=1-\kappa\beta+R_{1}(\beta),\qquad\frac{\sigma_{1}(\beta,g)/\sigma_{1}(\beta,\phi)}{\tau(\beta,g)}=1+2\kappa\beta+R_{2}(\beta),
\] where \(R_{1}(\beta)/\beta\) and \(R_{2}(\beta)/\beta\) tend to zero
as \(\beta\) tends to zero, and \(\tau(\beta,g)\) tends to \(1+\kappa\).
If \(\mathrm{E}[s^{2}]=\infty\), then
\(a_{J}(\beta,g)<a_{J}(\beta,\phi)\) for every \(\beta>0\) small enough.
Consequently, by Proposition~\ref{S-prp-sigma1corr}, for \(\beta>0\) small
enough the test corrected by \(\sigma_{1}\) is conservative when
\(\kappa>0\) or the fourth moments are infinite, in particular for every
multivariate \(t\) distribution with \(\nu>2\) degrees of freedom, and
liberal when \(\kappa<0\), as for the power exponential distributions
with lighter tails than the normal ones.

\end{proposition}

Proof. The existence and uniqueness of the root follow from the first
part of the proof of Proposition~\ref{S-prp-student}, which only uses
\(\mathrm{E}[s]<\infty\), with \(c_{0}=\mathrm{E}[s]/p\). Let
\(t=s/c_{\beta}(g)\), so that \(t\leq s/(c_{0}-\omega)\) for \(\beta\)
small enough, and let \(R(\beta)\) denote any function such that
\(R(\beta)/\beta\) tends to zero as \(\beta\) tends to zero. Since
\(0\leq e^{-x}-1+x\leq x\min\{1,x/2\}\) for \(x\geq0\), the quotient
\((e^{-\beta t/2}-1+\beta t/2)/\beta\) is bounded by \(t/2\) and tends
to zero, and dominated convergence gives
\(A_{0}=1-\frac{\beta}{2}\mathrm{E}[t]+R(\beta)\). Since
\(\mathrm{E}[t]=pc_{0}/c_{\beta}(g)\) tends to \(p\),
\(A_{0}=1-\frac{\beta p}{2}+R(\beta)\), and by (4),
with \(\zeta_{\beta}=\beta+R(\beta)\), \[
\frac{A_{1}}{p}=A_{0}-\zeta_{\beta}=1-\beta\left(\frac{p}{2}+1\right)+R(\beta).
\] By (5),
\(a_{J}(\beta,g)=A_{1}/p-\beta A_{2}/\{p(p+2)\}\). If
\(\mathrm{E}[s^{2}]<\infty\), by dominated convergence \(A_{2}\) and
\(B\) tend to \(\mathrm{E}[s^{2}]/c_{0}^{2}=p(p+2)(1+\kappa)\), as in
Corollary 7, so that \(\tau(\beta,g)\) tends to
\(1+\kappa\) and \[
a_{J}(\beta,g)=1-\beta\left(\frac{p}{2}+2+\kappa\right)+R(\beta),
\] and since
\(a_{J}(\beta,\phi)=(1+\beta)^{-(\frac{p}{2}+2)}=1-\beta(\frac{p}{2}+2)+R(\beta)\),
the ratio is \(1-\kappa\beta+R(\beta)\). The second expression follows
from the relation between the two scalars given after Theorem
5, by which the quotient is
\(\{a_{J}(\beta,\phi)/a_{J}(\beta,g)\}^{2}\). If
\(\mathrm{E}[s^{2}]=\infty\), \(A_{2}\) tends to infinity by Fatou's
lemma, so that \(\{1-a_{J}(\beta,g)\}/\beta\) tends to infinity, whereas
\(\{1-a_{J}(\beta,\phi)\}/\beta\) tends to \(\frac{p}{2}+2\), which
gives the inequality.

The result agrees with Table 1 of the paper. For the
power exponential distribution, with \(\kappa<0\), the uncorrected test
is conservative for \(\beta=0.1\), with size \(0.032\), because
\(\tau(\beta,g)\) is close to \(1+\kappa<1\), and the test corrected by
\(\sigma_{1}\) is liberal, with sizes \(0.055\) and \(0.096\); for the
Student distributions it is the opposite.

For Figure 1 of the paper the moments are computed
by one-dimensional numerical integration. For the multivariate \(t\)
distribution with \(\nu\) degrees of freedom, \(s/p\) has the \(F\)
distribution with \(p\) and \(\nu\) degrees of freedom, so that, with
\(f_{p,\nu}\) its density, \[
\mathrm{E}[h(s)]=\int_{0}^{\infty}h(s)\,\frac{1}{p}f_{p,\nu}\left(\frac{s}{p}\right)ds
\] for every function \(h\) with finite expectation. For each \(\beta\),
equation (4) is solved in \(c_{\beta}(g)\) with
\(t=s/c_{\beta}(g)\), and then \(A_{1}\), \(A_{2}\) and \(B\) give
\(\tau(\beta,g)\) by (8) and
\(\sigma_{1}(\beta,g)/\sigma_{1}(\beta,\phi)=\tau(\beta,g)\{a_{J}(\beta,\phi)/a_{J}(\beta,g)\}^{2}\),
with \(a_{J}(\beta,\phi)=(1+\beta)^{-(\frac{p}{2}+2)}\). The values of
\(\beta\) at which \(\tau(\beta,g)=1\) are given in
Table~\ref{S-tbl-cross}.

\begin{longtable}[]{@{}ccccc@{}}
\caption{Values of \(\beta\) at which \(\tau(\beta,g)=1\) for the
multivariate \(t\) distribution with \(\nu\) degrees of
freedom.}\label{S-tbl-cross}\tabularnewline
\toprule\noalign{}
\(p\) & \(\nu=3\) & \(\nu=5\) & \(\nu=8\) & \(\nu=20\) \\
\midrule\noalign{}
\endfirsthead
\toprule\noalign{}
\(p\) & \(\nu=3\) & \(\nu=5\) & \(\nu=8\) & \(\nu=20\) \\
\midrule\noalign{}
\endhead
\bottomrule\noalign{}
\endlastfoot
2 & 0.222 & 0.241 & 0.255 & 0.272 \\
4 & 0.133 & 0.146 & 0.157 & 0.170 \\
7 & 0.083 & 0.092 & 0.099 & 0.109 \\
20 & 0.032 & 0.035 & 0.038 & 0.043 \\
\end{longtable}

The largest value of \(a_{J}(\beta,g)/a_{J}(\beta,\phi)\) over the
values of \(\beta\) of the figure,
\(\beta=0.01,0.02,\ldots,0.1,0.12,\ldots,0.6\), is between \(0.959\) and
\(0.999\) in the sixteen cases; by Proposition~\ref{S-prp-smallbeta} the
ratio tends to one as \(\beta\) tends to zero, slowly when
\(\mathrm{E}[s^{2}]\) is infinite, as for \(\nu\leq4\). The statements
on \(\tau(\beta,g)\) refer to \(\beta\leq0.6\); for \(p=20\),
\(\tau(\beta,g)\) is larger than one again for \(\beta\) larger than
about \(0.7\).

\subsection{\texorpdfstring{Proof of Theorem 8,
invariance and independent
components}{Proof of Theorem , invariance and independent components}}\label{S-sec-proofcorrected}

The consistency of the two estimators of (11) follows
from a uniform law of large numbers. If
\(\widetilde{\boldsymbol{\theta}}\) converges in probability to
\(\boldsymbol{\theta}^{\circ}\),
\(f(\boldsymbol{x},\boldsymbol{\theta})\) is continuous in
\(\boldsymbol{\theta}\) for every \(\boldsymbol{x}\) and
\(\mathrm{E}[\sup_{\boldsymbol{\theta}\in\mathcal{N}}\vert f(\boldsymbol{X},\boldsymbol{\theta})\vert]<\infty\)
on a neighbourhood \(\mathcal{N}\) of \(\boldsymbol{\theta}^{\circ}\),
then
\(\frac{1}{n}\sum_{h=1}^{n}f(\boldsymbol{X}_{h},\widetilde{\boldsymbol{\theta}})\)
converges in probability, as \(n\rightarrow\infty\), to
\(\mathrm{E}[f(\boldsymbol{X},\boldsymbol{\theta}^{\circ})]\). The
functions \(f_{1}=w^{2}(t)t^{2}\) and
\(f_{2}=w^{2}(t)\sum_{i\neq j}z_{i}^{2}z_{j}^{2}\) depend continuously
on the parameter through the standardized vector. For \(\beta>0\) they
are bounded, since
\(f_{2}\leq f_{1}\leq\sup_{u\geq0}u^{2}e^{-\beta u}\); for \(\beta=0\)
they are bounded on \(\mathcal{N}\) by a multiple of
\(1+(\boldsymbol{x}^{\top}\boldsymbol{x})^{2}\), which is integrable
when the fourth moments are finite. The restricted estimators converge
to the functional under the null hypothesis and, by contiguity, under
the local alternatives. By Lemma~\ref{S-lem-sphere} the limits are \(B\)
and \(p(p-1)B/\{p(p+2)\}\); the standardized vector with the symmetric
square root of the correlation matrix is an orthogonal transformation of
\(\boldsymbol{Y}\), which is spherical, so the limit does not depend on
the square root. Multiplying by the constants of (11),
both estimators converge to \(\tau(\beta,g)\), and
(12) follows from Theorem 5 and
Slutsky's theorem; under the local alternatives the limit of
\(\widetilde{R}_{\beta,n}/\widehat{\tau}\) is the noncentral chi-square
distribution of Theorem 5.

\begin{proposition}[]\protect\hypertarget{S-prp-invariance}{}\label{S-prp-invariance}

Let
\(\widetilde{\boldsymbol{Z}}_{h}=\widetilde{\boldsymbol{P}}_{\beta}^{-1/2}\widetilde{\boldsymbol{\Lambda}}_{\beta}^{-1/2}(\boldsymbol{X}_{h}-\widetilde{\boldsymbol{\mu}}_{\beta})\)
as in Section 4 of the paper, and let
\(\boldsymbol{X}\mapsto\boldsymbol{D}\boldsymbol{B}\boldsymbol{X}+\boldsymbol{b}\),
with \(\boldsymbol{D}\) diagonal and nonsingular and \(\boldsymbol{B}\)
a permutation matrix, be a transformation which leaves the null
hypothesis invariant, and assume that the restricted estimators are
equivariant under it, as they are when the starting value of the root
search is equivariant. Then \(\widetilde{\boldsymbol{Z}}_{h}\) is
transformed into
\(\boldsymbol{S}\boldsymbol{B}\widetilde{\boldsymbol{Z}}_{h}\), with
\(\boldsymbol{S}\) the diagonal matrix of the signs of
\(\boldsymbol{D}\), and \(\widehat{\tau}\),
\(\widehat{\tau}_{\mathrm{rad}}\), the weights \(\widetilde{w}_{h}\) and
the corrected test-statistic are invariant. The changes of location and
the positive changes of scale leave every hypothesis on the correlation
matrix invariant; the permutations of the variables leave invariant the
hypotheses of uncorrelatedness and of equicorrelation, and the changes
of sign of a nonempty proper subset of the variables leave invariant the
hypothesis of uncorrelatedness but not, in general, the other two.

\end{proposition}

Proof. Write \(\boldsymbol{D}=\boldsymbol{S}\vert\boldsymbol{D}\vert\),
with \(\vert\boldsymbol{D}\vert\) the matrix of the absolute values. The
scale part is transformed into
\(\vert\boldsymbol{D}\vert\boldsymbol{B}\widetilde{\boldsymbol{\Lambda}}_{\beta}^{1/2}\boldsymbol{B}^{\top}\),
which is diagonal, and the correlation part into
\(\boldsymbol{S}\boldsymbol{B}\widetilde{\boldsymbol{P}}_{\beta}\boldsymbol{B}^{\top}\boldsymbol{S}\),
whose inverse symmetric square root is
\(\boldsymbol{S}\boldsymbol{B}\widetilde{\boldsymbol{P}}_{\beta}^{-1/2}\boldsymbol{B}^{\top}\boldsymbol{S}\)
because \(\boldsymbol{S}\boldsymbol{B}\) is orthogonal. Since the
diagonal matrices commute and
\(\vert\boldsymbol{D}\vert^{-1}\boldsymbol{D}=\boldsymbol{S}\), the
transformed standardized vector is \[
\boldsymbol{S}\boldsymbol{B}\widetilde{\boldsymbol{P}}_{\beta}^{-1/2}\boldsymbol{B}^{\top}\boldsymbol{S}\;\boldsymbol{B}\widetilde{\boldsymbol{\Lambda}}_{\beta}^{-1/2}\boldsymbol{B}^{\top}\boldsymbol{S}\;\boldsymbol{B}(\boldsymbol{X}_{h}-\widetilde{\boldsymbol{\mu}}_{\beta})=\boldsymbol{S}\boldsymbol{B}\widetilde{\boldsymbol{P}}_{\beta}^{-1/2}\widetilde{\boldsymbol{\Lambda}}_{\beta}^{-1/2}(\boldsymbol{X}_{h}-\widetilde{\boldsymbol{\mu}}_{\beta})=\boldsymbol{S}\boldsymbol{B}\widetilde{\boldsymbol{Z}}_{h},
\] and a permutation with changes of sign leaves \(\widetilde{t}_{h}\),
\(\widetilde{w}_{h}\) and
\(\sum_{i\neq j}\widetilde{Z}_{hi}^{2}\widetilde{Z}_{hj}^{2}\)
unchanged. With the symmetric square root of
\(\widetilde{\boldsymbol{\Sigma}}_{\beta}\) the same computation gives
\(\boldsymbol{Q}\widetilde{\boldsymbol{Z}}_{h}\) with
\(\boldsymbol{Q}=(\boldsymbol{D}\widetilde{\boldsymbol{\Sigma}}_{\beta}\boldsymbol{D})^{-1/2}\boldsymbol{D}\widetilde{\boldsymbol{\Sigma}}_{\beta}^{1/2}\),
which is orthogonal but in general not a permutation with changes of
sign, and \(\sum_{i\neq j}\widetilde{Z}_{hi}^{2}\widetilde{Z}_{hj}^{2}\)
is not invariant under general orthogonal transformations.

\begin{proposition}[]\protect\hypertarget{S-prp-indep}{}\label{S-prp-indep}

Let \(\boldsymbol{R}_{0}=\boldsymbol{I}_{p}\) and let \(\boldsymbol{X}\)
have independent components \(X_{i}=\mu_{i}+\lambda_{i}^{1/2}V_{i}\),
with \(V_{1},\ldots,V_{p}\) identically distributed and symmetric about
zero. Let \(\boldsymbol{Z}\) be the standardized vector,
\(w=e^{-\frac{\beta}{2}\boldsymbol{Z}^{\top}\boldsymbol{Z}}\) and
\(\tau_{\mathrm{ind}}=(1+2\beta)^{\frac{p}{2}+2}\mathrm{E}[w^{2}Z_{1}^{2}Z_{2}^{2}]\).
Assume that the minimizer of (1) is unique and that
the block \(\boldsymbol{J}_{11}\) of the matrix of derivatives of the
expectation of the estimating function at this distribution, the one of
the nuisance parameters \(\boldsymbol{\mu}\) and the variances, is
nonsingular. Then, under the null hypothesis and as
\(n\rightarrow\infty\), \(\widetilde{R}_{\beta,n}\) converges in
distribution to \(\tau_{\mathrm{ind}}\chi_{r}^{2}\), \(\widehat{\tau}\)
converges in probability to \(\tau_{\mathrm{ind}}\), and \[
\widehat{\tau}_{\mathrm{rad}}\underset{n\rightarrow\infty}{\overset{P}{\longrightarrow}}\tau_{\mathrm{ind}}\,\frac{p-1+\rho_{w}}{p+2},\qquad\rho_{w}=\frac{\mathrm{E}[w^{2}Z_{1}^{4}]}{\mathrm{E}[w^{2}Z_{1}^{2}Z_{2}^{2}]},
\] so that \(\widehat{\tau}_{\mathrm{rad}}\) is consistent for
\(\tau_{\mathrm{ind}}\) if and only if \(\rho_{w}=3\), the value of the
spherical distributions.

\end{proposition}

Proof. The distribution of the vector of the \(V_{i}\) is invariant
under the permutations and the changes of sign of the coordinates, so by
the uniqueness the functional is of the form
\((\boldsymbol{\mu},c\boldsymbol{\Lambda})\), its correlation matrix is
\(\boldsymbol{I}_{p}\), and the distribution of the standardized vector
\(\boldsymbol{Z}=(c\boldsymbol{\Lambda})^{-1/2}(\boldsymbol{X}-\boldsymbol{\mu})\)
has the same invariance. We use the notation of
Section~\ref{S-sec-setting} with \(\boldsymbol{R}_{0}=\boldsymbol{I}_{p}\)
and the functional \((\boldsymbol{\mu},c\boldsymbol{\Lambda})\), so that
\(\boldsymbol{z}(\boldsymbol{X})=\boldsymbol{Z}\) and
\(\boldsymbol{\Psi}_{\beta}(\boldsymbol{X})=w\boldsymbol{Z}\boldsymbol{Z}^{\top}-(w-\zeta_{\beta})\boldsymbol{I}_{p}\).
The column of \(\boldsymbol{T}\) which corresponds to \(\rho_{ij}\) is
\(\boldsymbol{h}(\boldsymbol{e}_{i}\boldsymbol{e}_{j}^{\top}+\boldsymbol{e}_{j}\boldsymbol{e}_{i}^{\top})\)
and the one of \(\boldsymbol{N}\) which corresponds to the variance of
\(X_{j}\) is proportional to
\(\boldsymbol{h}(\boldsymbol{e}_{j}\boldsymbol{e}_{j}^{\top})\), with
\(\boldsymbol{e}_{j}\) the \(j\)-th unit vector. By (\ref{S-eq-uPsi}) and
(\ref{S-eq-hAh}), the components of
\(\boldsymbol{u}_{\beta}(\boldsymbol{X},\boldsymbol{\eta})\) at the
functional are therefore \(2k_{\beta}wZ_{i}Z_{j}\) for \(\rho_{ij}\), a
multiple of \(wZ_{j}^{2}-w+\zeta_{\beta}\) for the variance of \(X_{j}\)
and a multiple of \(wZ_{j}\) for \(\mu_{j}\), with \(k_{\beta}\) the
constant of Section~\ref{S-sec-setting} at the functional. The changes of
sign of one coordinate make the components of the correlation parameters
uncorrelated with each other and with those of the nuisance parameters,
and make the derivatives of their expectations with respect to the
nuisance parameters equal to zero; the permutations make their variances
equal. Hence the block \(\boldsymbol{J}_{21}\) of the matrix of
derivatives at this distribution is zero, so that, as in
(\ref{S-eq-projscore}),
\(\sqrt{n}\,\boldsymbol{U}_{\beta,n,2}(\widetilde{\boldsymbol{\eta}}_{\beta})=\sqrt{n}\,\boldsymbol{U}_{\beta,n,2}(\boldsymbol{\eta})+R_{n}\)
at the functional, with \(R_{n}\) converging to zero in probability as
\(n\rightarrow\infty\), and its asymptotic variance-covariance matrix is
\(4k_{\beta}^{2}\mathrm{E}[w^{2}Z_{1}^{2}Z_{2}^{2}]\boldsymbol{I}_{r}\).
Under normality \(\boldsymbol{A}_{21}=\boldsymbol{0}\) and
\(\boldsymbol{T}^{\top}\boldsymbol{A}\boldsymbol{T}=2\boldsymbol{I}_{r}\)
by (\ref{S-eq-hAh}), so the matrix of the test-statistic is the inverse of
\(2k_{\beta}^{2}a_{K}(\beta,\phi)\boldsymbol{T}^{\top}\boldsymbol{A}_{\perp}\boldsymbol{T}=4k_{\beta}^{2}(1+2\beta)^{-(\frac{p}{2}+2)}\boldsymbol{I}_{r}\).
This gives the first statement; the second follows from the uniform law
of large numbers above, and the third from
\(\mathrm{E}[w^{2}t^{2}]=p\,\mathrm{E}[w^{2}Z_{1}^{4}]+p(p-1)\mathrm{E}[w^{2}Z_{1}^{2}Z_{2}^{2}]\).

In Table 1 of the paper, for independent components
with the \(t\) distribution with \(5\) degrees of freedom the estimator
\(\widehat{\tau}_{\mathrm{rad}}\) gives a conservative test, and for
uniform components a liberal one, which correspond to \(\rho_{w}>3\) and
\(\rho_{w}<3\).

\section*{References}\label{S-references}
\addcontentsline{toc}{section}{References}

Martín, N. and Almaraz, E. (2026). Rao's score tests on correlation
matrices. arXiv:2012.14238.

Perreault, S., Nešlehová, J. G. and Duchesne, T. (2023). Hypothesis
tests for structured rank correlation matrices. \emph{Journal of the
American Statistical Association}, \textbf{118}, 2889--2900.

Tyler, D. E. (1983). Robustness and efficiency properties of scatter
matrices. \emph{Biometrika}, \textbf{70}, 411--420.

\end{document}